\documentclass{siamart171218}
\usepackage[utf8]{inputenc}
\usepackage{amssymb}
\usepackage{enumitem}
\usepackage{multirow}   
\usepackage{caption}    
\usepackage{multirow}
\usepackage{amssymb}
\usepackage{mathrsfs}
\usepackage{amsfonts}
\usepackage{graphicx}
\usepackage{subfigure}
\usepackage{xcolor}
\usepackage{boondox-cal}
\usepackage{txfonts}
\usepackage{dsfont}
\usepackage{txfonts}
\usepackage{amssymb}
\usepackage{amsmath}
\usepackage{booktabs}
\usepackage[english]{babel}
\usepackage{microtype}
\usepackage{amsmath,amssymb}
\usepackage{mathrsfs,color}
\usepackage{pifont}
\usepackage[misc]{ifsym}
\usepackage{chngcntr}
\usepackage{amsmath,amssymb}
\usepackage[numbers,sort&compress]{natbib}
\counterwithout{figure}{section}
\counterwithout{table}{section}
\numberwithin{theorem}{section}

\def\theequation{\arabic{section}.\arabic{equation}}
\numberwithin{equation}{section}

\usepackage[a4paper, left=2.5cm, right=2.5cm, top=3cm, bottom=3cm]{geometry}

\newcommand{\TheTitle}{
	Uniform-in-time error estimates for the original \(L2\) compact scheme on a logarithmic mesh for the Caputo--Hadamard extended Fisher--Kolmogorov equation}

\title{{\TheTitle}\thanks{The work was partially supported by the National Natural Science Foundation of China (No. 12461069), the Guangxi Natural Science Foundation (No. 2026GXNSFFA00640002), the Science and Technology Project of Guangxi (No. GuikeAD21220114), and the Natural Science Foundation of Guangdong Province of China (No. 2025A1515012121).}}

\author{
	Siyuan Chen\textsuperscript{1}\thanks{SiyuanChen@stu.gxnu.edu.cn
	}
	\and
	Hengfei Ding\textsuperscript{1,2,3}\thanks{Corresponding author: dinghf05@163.com
}}

\begin{document}
	\maketitle
	\noindent
	\vspace{0.2cm}
	{\centering
		{\footnotesize
			\noindent
			\textsuperscript{1}School of Mathematics and Statistics,
			Guangxi Normal University, Guilin 541006, China
			
			\vspace{0.1cm}
			
			\noindent
			\textsuperscript{2} The Center for Applied
			Mathematics of Guangxi (GXNU), Guilin 541006, China
			
			\vspace{0.1cm}
			
			\noindent
			\textsuperscript{3}
			Guangxi Colleges and Universities Key Laboratory of
			Mathematical Model and Application (GXNU),
			Guilin 541006, China
		}
		\par}
	
	\vspace{0.2cm}
	
	\noindent\hrulefill
	
	\begin{abstract}
		This paper develops a uniform-in-time error analysis for a nonuniform \(L2\) compact difference scheme for the Caputo--Hadamard extended Fisher--Kolmogorov equation with an initial weak singularity. The scheme combines an \(L1\) starting step, the original \(L2\) discretization on a logarithmic graded mesh, and a fourth-order compact spatial approximation. The main difficulty is that higher-order temporal interpolation destroys the monotonicity of the leading convolution coefficients, which prevents direct application of standard \(L1\)-type energy arguments to the original \(L2\) operator. To overcome this difficulty, we establish a weighted coercivity estimate for the original \(L2\) convolution operator without modifying its coefficients. Specifically, we prove the positivity of the discrete complementary weights and their quantitative adjacent-level comparison, and we then combine these properties with local kernel bounds to control the negative contributions arising from local nonmonotonicity. Building on these estimates, we treat the first five time levels separately and combine weighted residual estimates with an absorption argument over successive logarithmic intervals to obtain a discrete \(L^2\) error bound of \(O(N^{-3\alpha}+h^4)\) for \(0<\alpha\le\alpha_{\mathrm c}=(35-\sqrt{1137})/2\approx0.640285\), where \(N\) and \(h\) denote the temporal and spatial mesh parameters. Under the stated regularity and spatial consistency assumptions, this bound is uniform in time for sufficiently large \(N\). Moreover, the scheme is uniquely solvable under an explicit sufficient step-size condition, and its modified discrete energy is nonincreasing from the second time level onward for the source-free problem under suitable mesh conditions. Finally, numerical experiments confirm the predicted convergence orders and modified energy dissipation. To the best of our knowledge, this is the first uniform-in-time convergence analysis of the original \(L2\) compact scheme for this equation.
	\end{abstract}
	
	
	\noindent\hrulefill
	\section{Introduction}

	The extended Fisher--Kolmogorov (EFK) equation is a fourth-order
	nonlinear reaction--diffusion model in which fourth-order spatial
	smoothing competes with second-order diffusion and a cubic reaction
	term. It arises in the study of phase transitions and spatial
	patterns~\cite{PeletierTroy1997} and has served as a standard model
	for pattern formation and bistable dynamics. In many transport and relaxation
	processes, however, the evolution at a given time depends on earlier
	states. Replacing the integer-order time derivative by a fractional
	derivative provides a natural way to incorporate such memory effects.
	Along this line, Veeresha et al.~\cite{VeereshaPrakashaSingh2020}
	constructed approximate analytical solutions to the Atangana--Baleanu
	EFK equation, while Liu and Ji~\cite{LiuJi2024} developed a meshless
	method for its three-dimensional time-fractional counterpart. These
	studies show the relevance of fractional EFK models, but the choice
	of the fractional operator also determines the structure of the
	memory and the appropriate time scale for the analysis. The
	Caputo--Hadamard derivative~\cite{JaradAbdeljawadBaleanu2012} is
	distinguished by its logarithmic kernel
	\([\log(t/s)]^{-\alpha}\), which depends on the time ratio \(t/s\)
	rather than on the elapsed time \(t-s\). This ratio-based memory is
	well suited to scale-invariant processes and makes logarithmic time a
	natural variable. Accordingly, we consider the following periodic
	initial-boundary value problem for the Caputo--Hadamard EFK equation:
	\begin{alignat}{2}
		&{}_{\mathrm{CH}}D_{a,t}^{\alpha}u
		+\gamma u_{xxxx}-u_{xx}-u+u^3
		=0,\quad
		x\in\mathbb R,\quad a<t\le T,
		\label{Equation:1.1}\\
		&u(x+L,t)
		=u(x,t),\quad
		x\in\mathbb R,\quad a<t\le T,
		\label{Equation:1.2}\\
		&u(x,a)
		=u_0(x),\quad
		x\in\mathbb R.
		\label{Equation:1.3}
	\end{alignat}
	Here $T>a>0$, $\gamma>0$, $L>0$, $0<\alpha<1$, and $u_0$ is
	real valued and $L$-periodic. For a sufficiently regular function,
	the Caputo--Hadamard derivative
	\cite{JaradAbdeljawadBaleanu2012} is defined by
	\begin{equation}\label{Equation:1.4}
		{}_{\mathrm{CH}}D_{a,t}^{\alpha}u(x,t)
		=\frac{1}{\Gamma(1-\alpha)}
		\int_a^t\left(\log\frac{t}{s}\right)^{-\alpha}
		\delta_su(x,s)\,\frac{\mathrm{d}s}{s},
		\quad \delta_s=s\partial_s.
	\end{equation}

	One central difficulty in the numerical solution of this problem is
	the limited regularity of the solution at the initial time. In the
	logarithmic variable \(y=\log(t/a)\), an initial singularity generated
	by the order-\(\alpha\) derivative appears as a fractional power of
	\(y\) at \(y=0\), so ordinary derivatives with respect to \(y\) can
	blow up near the initial time even when the data are smooth in
	physical time. This initial layer is intrinsic to the continuous
	problem and directly affects the attainable order of time
	discretizations. Numerical methods for Caputo--Hadamard problems
	therefore require careful treatment of this singularity.
	Gohar, Li, and Li~\cite{GoharLiLi2020} analyzed finite difference
	methods for Caputo--Hadamard fractional differential equations, and
	Fan, Li, and Li~\cite{FanLiLi2022} constructed higher-order
	approximation formulas on uniform partitions in both the physical and
	logarithmic time variables. These contributions provide a useful
	foundation for time discretization, but they also leave open the
	question of how the initial layer affects high-order error bounds for
	nonlinear partial differential equations.

	The loss of order caused by an initial singularity has been
	analyzed thoroughly for Caputo subdiffusion problems, and this
	theory provides the appropriate benchmark. Jin, Lazarov, and
	Zhou~\cite{JinLazarovZhou2016} analyzed the uniform-mesh \(L1\)
	method with nonsmooth data, and Kopteva~\cite{Kopteva2019L1} further
	analyzed the \(L1\) method on both uniform and graded meshes for a
	fractional-derivative problem in two and three dimensions. These
	studies show that, under an initial weak singularity of order
	\(\alpha\), the maximum-in-time error of the \(L1\) method on a
	uniform mesh is generally
	\(O(N^{-\alpha})\), whereas an error of order \(N^{-(2-\alpha)}\) is
	attainable for sufficiently smooth solutions. This contrast
	indicates that the initial layer alone can determine the observable
	convergence rate, regardless of the formal order of the
	discretization. A natural remedy is to concentrate time nodes near
	the initial time. Following this idea, Kopteva~\cite{Kopteva2019L1}
	used graded temporal meshes \(t_n=T(n/N)^r\), where
	\(n=0,1,\ldots,N\) and \(r\ge1\). For this class of meshes, the
	\(L1\) error is bounded by a constant multiple of
	\(N^{-\min\{r\alpha,2-\alpha\}}\), and the choice
	\(r\ge(2-\alpha)/\alpha\) recovers the smooth-solution order
	\(2-\alpha\). Graded meshes have thus become a standard tool for
	resolving the initial singularity without refining the entire
	computational domain.

	For Caputo--Hadamard problems, the corresponding mesh refinement is
	naturally performed in logarithmic time. Green, Liu, and
	Yan~\cite{GreenLiuYan2021} studied two logarithmic meshes, namely
	\(\log(t_n/a)=\log(T/a)(n/N)^r\) and
	\(\log(t_n/a)=\log(T/a)n(n+1)/[N(N+1)]\). They analyzed a
	predictor--corrector method on the first mesh and rectangular and
	trapezoidal quadrature methods on the second, and identified mesh
	conditions under which the optimal orders are attained under weak
	smoothness assumptions. Building on this insight, nonuniform
	logarithmic grids have been incorporated into schemes for specific
	Caputo--Hadamard partial differential equations. Wang, Ou, and
	Vong~\cite{WangOuVong2022} constructed a second-order scheme with
	nonuniform time grids for Caputo--Hadamard fractional
	subdiffusion equations. Wang and Sun~\cite{WangSun2023} combined a
	logarithmic nonuniform \(L1\) approximation with the local
	discontinuous Galerkin method for the nonlinear Allen--Cahn equation.
	More recently, Liu, Cao, Lyu, and Ye~\cite{LiuCaoLyuYe2026}
	investigated a high-order \(L2\)-type scheme on nonuniform time grids
	for Caputo--Hadamard reaction--subdiffusion equations, while Chen
	and Ding~\cite{ChenDing2026} developed a compact difference scheme
	with an \(L1\) temporal approximation for Caputo--Hadamard
	reaction--diffusion equations. These works show the effectiveness of
	logarithmic grids, but higher-order schemes for nonlinear
	Caputo--Hadamard equations remain comparatively less developed, and
	their long-time error propagation requires a more detailed kernel
	analysis.

	Mesh grading controls the distribution of time nodes, while the
	time-stepping formula determines both the attainable accuracy and
	the algebraic structure available for stability analysis. Besides
	the \(L1\) method, whose sharp nonuniform error estimate for linear
	reaction--subdiffusion equations was established by Liao, Li, and
	Zhang~\cite{LiaoLiZhang2018}, several higher-order approximations
	have been proposed. Alikhanov~\cite{Alikhanov2015} introduced the
	\(L2\)--\(1_{\sigma}\) formula and constructed second-order schemes
	on uniform meshes, and Liao, McLean, and
	Zhang~\cite{LiaoMcLeanZhang2021} analyzed the nonuniform
	counterpart through an error convolution structure. Gao, Sun, and
	Zhang~\cite{GaoSunZhang2014} constructed the \(L1\)--\(2\)
	approximation and applied it to subdiffusion problems on bounded and
	unbounded domains. These higher-order formulas raise the temporal
	order only when sufficient solution regularity is available, and
	their analyses must treat local truncation and accumulated history
	errors in a consistent manner. Among them, the \(L2\) method is
	especially relevant to the present work. Alikhanov and
	Huang~\cite{AlikhanovHuang2021} proved temporal convergence of order
	\(3-\alpha\) for high-order \(L2\)-type schemes on uniform meshes
	under suitable smoothness assumptions. To accommodate the initial
	weak singularity, Kopteva~\cite{Kopteva2021} used
	inverse-monotonicity arguments to establish sharp pointwise-in-time
	error estimates for \(L2\)-type methods on quasi-graded meshes, and
	extended the analysis to semilinear subdiffusion equations in
	\cite{Kopteva2025}. From the energy viewpoint, Quan and
	Wu~\cite{QuanWu2023} established \(H^1\)-stability and convergence by
	proving positive semidefiniteness of the bilinear form formed by the
	\(L2\) operator and successive time increments under explicit
	step-ratio conditions.

	Beyond pointwise consistency, the long-time propagation of errors
	requires an appropriate energy or convolution structure. Discrete
	gradient structures for variable-step fractional methods
	\cite{LiaoLiuLyu2023,LiaoLiuZhao2025} provide a systematic route to
	modified energy estimates, while discrete complementary kernels and
	fractional Gr\"onwall inequalities \cite{LiaoMcLeanZhang2019} are
	effective tools for controlling accumulated history terms. These
	results supply powerful stability and convergence techniques, but
	they do not automatically cover the original \(L2\)
	discretization considered here. Higher-order temporal interpolation
	produces longer stencils and changes the convolution structure, so
	the monotonicity of the \(L1\) kernels is not inherited by the
	original \(L2\) coefficients. In particular, the first subdiagonal
	coefficient can change sign, which prevents direct
	application of \(L1\)-type energy estimates. Existing discrete
	gradient formulas for the fractional BDF2 method use auxiliary kernels to restore the
	required structure, whereas an analysis of the original \(L2\)
	operator requires a direct estimate of its action in the energy
	inner product. This distinction is essential if the original
	coefficients are to be retained rather than replaced by a modified
	scheme.

	Motivated by these observations, this paper develops a
	uniform-in-time error theory for the original \(L2\) compact
	discretization of the Caputo--Hadamard EFK equation. The temporal
	discretization uses the \(L1\) formula at the first time level and
	the original \(L2\) formula at subsequent levels on the
	nonuniform logarithmic mesh. A fourth-order compact difference
	approximation is used in space.  The main contributions
	are summarized as follows.

	\begin{enumerate}

		\item \textbf{Weighted coercivity for the original \(L2\)
			operator.}
		For the time levels from the sixth onward, we establish the
		positivity of the discrete complementary weights and derive a
		quantitative comparison between adjacent levels. Together with the
		local kernel estimates, these
		properties yield a weighted coercivity estimate for the original \(L2\) convolution operator. The estimate controls the
		negative contributions
		arising from local nonmonotonicity without modifying the
		original coefficients.

		\item \textbf{Uniform-in-time error estimate for weakly singular
			solutions.}
		We estimate the starting errors and their subsequent history
		contributions separately, and combine weighted residual
		estimates with an absorption argument on successive logarithmic
		intervals. This yields
		\[
		\max_{1\le n\le N}\|U^n-u^n\|_h
		\le C\left(N^{-3\alpha}+h^4\right)
		\]
		for \(0<\alpha\le\alpha_{\mathrm c}\), where
		\(\alpha_{\mathrm c}=(35-\sqrt{1137})/2\approx0.640285\) is the
		smaller positive root of \(\alpha^2-35\alpha+22=0\). The estimate
		holds under the stated temporal regularity and spatial
		consistency assumptions for sufficiently large \(N\), with \(C\)
		independent of \(N\) and \(h\). Here \(U^n=(U_i^n)\) and
		\(u^n=(u(x_i,t_n))\) denote the numerical and analytical grid
		functions at time \(t_n\),
		\(\|v\|_h^2=h\sum_{i=0}^{M-1}|v_i|^2\), \(N\) is the number of
		time steps, \(M\) is the number of spatial subintervals, and
		\(h=L/M\). Since
		\(\alpha_{\mathrm c}<3/4\), the factor \(3\alpha\) is active
		throughout this range, which reflects the combined effect of the
		initial-step scale of order \(N^{-3}\) and the order-\(\alpha\)
		initial singularity.

		\item \textbf{Well-posedness and modified energy stability.}
		We prove that the fully discrete scheme is uniquely solvable
		under an explicit sufficient step-size condition. In particular,
		the current-level convolution coefficient remains at least one at
		every level under an explicit bound on the largest logarithmic
		time step. For the source-free
		problem, the modified discrete energy is nonincreasing from the
		second time level onward under the prescribed step-ratio and
		step-size conditions.

	\end{enumerate}

	To the best of our knowledge, this is the first uniform-in-time
	convergence analysis of the original \(L2\) compact scheme for
	the Caputo--Hadamard EFK equation.

	The remainder of the paper is organized as follows. Section~\ref{sec2}
	establishes the regularity estimates in logarithmic time. Section~\ref{sec3} constructs the logarithmic \(L2\)
	approximation and analyzes its consistency. The fully discrete
	compact scheme is constructed in Section~\ref{sec4}, and its unique
	solvability, modified energy stability, and convergence are analyzed
	in Section~\ref{sec5}. Section~\ref{sec6} reports numerical experiments, Section~\ref{sec7}
	concludes the paper, and Section~\ref{sec8} supplies the proof of the
	auxiliary kernel comparisons and the exact rational certificates.

	\section{Regularity and logarithmic weak singularity of the Caputo--Hadamard EFK equation}
	\label{sec2}
	
	The present section investigates the temporal regularity of the exact
	solution to problem \eqref{Equation:1.1}--\eqref{Equation:1.3}.
	Our aim is to characterize its logarithmic weak singularity near the
	initial time and to establish higher-order regularity estimates with
	respect to the logarithmic time variable. These estimates will be used in the truncation-error analysis of
	the \(L2\) approximation and in the global convergence analysis of
	Section~\ref{sec5}.
	
	To describe this weak singularity on the natural time scale, let
	\(\Omega=(0,L)\) and \(Y:=\log(T/a)\). Introducing the logarithmic time variable
	\(y=\log(t/a)\), so that \(t=ae^y\) and
	\(0\leq y\leq Y\), we define
	\(U(x,y):=u(x,ae^y)\) for
	\((x,y)\in\Omega\times[0,Y]\).
	For convenience, we write
	\(\delta_t:=t\partial_t\) and
	\(\mathscr L v:=\gamma v_{xxxx}-v_{xx}-v\).
	Then the Caputo--Hadamard EFK equation
	\eqref{Equation:1.1} can be rewritten as
	\({}_{\mathrm{CH}}D_{a,t}^{\alpha}u+\mathscr L u+u^3=0\).
	Here and below, \({}_C D_y^\alpha\) denotes the Caputo derivative,
	which for a sufficiently smooth function \(w\) is defined by
	\[
	{}_C D_y^\alpha w(y)
	:=\frac{1}{\Gamma(1-\alpha)}
	\int_0^y(y-\eta)^{-\alpha}w'(\eta)\,\mathrm{d}\eta,
	\quad 0<\alpha<1.
	\]
	For each integer \(m\ge0\), \(H_{\mathrm{per}}^m(\Omega)\) denotes
	the subspace of \(H^m(\Omega)\) consisting of \(L\)-periodic
	functions, equipped with the \(H^m(\Omega)\)-norm.
	
	To relate the original and logarithmic formulations precisely, we
	first record how the change of variables acts on the
	Caputo--Hadamard derivative and on the differentiated solution. The
	identities below provide the bridge between the original problem and
	its logarithmic-time formulation.

	\begin{lemma}\label{Lemma:2.1}
		Let \(u=u(x,t)\) be sufficiently smooth on
		\(\Omega\times[a,T]\). Under the above logarithmic time
		transformation, one has
		\({}_{\mathrm{CH}}D_{a,t}^{\alpha}u(x,t)
		={}_{\mathrm{C}}D_y^\alpha U(x,y)\) for \(0<\alpha<1\).
		Moreover, for \(\ell=1,2,3\),
		\(\partial_y^\ell U(x,y)=\delta_t^\ell u(x,t)\)
		with \(t=ae^y\).
	\end{lemma}
	
	\begin{proof}
		The first identity follows by substituting \(\eta=\log(s/a)\) in
		\eqref{Equation:1.4}, using \(\mathrm{d}s/s=\mathrm{d}\eta\),
		\(\log(t/s)=y-\eta\), and
		\(\partial_\eta U(x,\eta)=\delta_su(x,s)\). The second identity
		follows from the chain rule for \(t=ae^y\), applied successively
		for \(\ell=1,2,3\).
	\end{proof}
	
	By Lemma~\ref{Lemma:2.1}, problem
	\eqref{Equation:1.1}--\eqref{Equation:1.3}
	is transformed into
	\({}_{\mathrm{C}}D_y^\alpha U+\mathscr L U+U^3=0\)
	for \((x,y)\in\Omega\times(0,Y]\),
	subject to the periodic boundary condition
	\(U(x+L,y)=U(x,y)\) for
	\((x,y)\in\Omega\times(0,Y]\)
	and the initial condition \(U(x,0)=u_0(x)\)
	for \(x\in\Omega\).
	Thus the singular behavior of the original solution near $t=a$ is
	reflected by a loss of regularity at \(y=0\) in the logarithmic
	variable.
	
	To invert the Caputo derivative in this transformed setting, we
	recall the left-sided Riemann--Liouville fractional integral. For
	$\rho>0$ and an integrable function $g$, this integral of order
	$\rho$ is defined by
	\begin{equation}\label{Equation:2.1}
		\bigl({}_{0}I_y^\rho g\bigr)(y)
		:=
		\frac{1}{\Gamma(\rho)}
		\int_0^y
		(y-\eta)^{\rho-1}g(\eta)\,\mathrm{d}\eta,
		\quad 0\le y\le Y.
	\end{equation}
	When \(g\) takes values in a Banach space, the integral is
	understood in the Bochner sense.
	For later use, define
	\(G(y):=-(\mathscr L U(\cdot,y)+U^3(\cdot,y))\).
	The transformed equation then takes the form
	\({}_{\mathrm{C}}D_y^\alpha U(\cdot,y)=G(y)\) for \(0<y\le Y\).
	
	For \(0<\alpha<1\), the definition of the Caputo derivative and the
	semigroup property of the Riemann--Liouville fractional integrals yield
	\[
	{}_{0}I_y^\alpha
	\bigl({}_{\mathrm{C}}D_y^\alpha U\bigr)(y)
	=
	{}_{0}I_y^\alpha
	{}_{0}I_y^{1-\alpha}\partial_yU(\cdot,y)
	=
	{}_{0}I_y^1\partial_yU(\cdot,y)
	=
	U(\cdot,y)-U(\cdot,0).
	\]
	Using the initial condition \(U(\cdot,0)=u_0\),
	we obtain
	\begin{equation}\label{Equation:2.2}
		U(\cdot,y)
		=
		u_0+\bigl({}_{0}I_y^\alpha G\bigr)(y)
		=
		u_0+\frac{1}{\Gamma(\alpha)}
		\int_0^y
		(y-\eta)^{\alpha-1}G(\eta)\,\mathrm{d}\eta.
	\end{equation}

	The integral representation \eqref{Equation:2.2} separates the
	initial datum from the history term and provides the starting point
	for the regularity analysis. It shows that the local behavior near
	\(y=0\) is controlled by \(y^\alpha G(0)\), while higher time
	derivatives involve weighted bounds on \(y^k\partial_y^kG\). The
	following theorem makes these observations quantitative and also
	records the higher-order spatial regularity implied by the elliptic
	structure of the equation.

	\begin{theorem}\label{Theorem:2.2}
		Let \(0<\alpha<1\) and \(X=H_{\mathrm{per}}^4(\Omega)\), equipped
		with the \(H^4(\Omega)\)-norm. Let \(U\) be the transformed solution
		of \eqref{Equation:1.1}--\eqref{Equation:1.3}, satisfying the integral equation
		\eqref{Equation:2.2} in \(L^2(\Omega)\). Assume that \(u_0\in X\) and
		\(G\in C([0,Y];X)\cap C^3((0,Y];X)\), with
		\(\sup_{0<y\le Y} y^k\|\partial_y^k G(y)\|_X<\infty\)
		for \(k=1,2,3\).
		Then there is a constant \(C_u>0\), independent of \(x\) and \(t\),
		such that
		\begin{equation}\label{Equation:2.3}
			|\partial_x^k u(x,t)|\le C_u,
			\quad x\in\Omega,\quad a\le t\le T,\quad k=0,1,2,3,4,
		\end{equation}
		and
		\begin{equation}\label{Equation:2.4}
			|\delta_t^\ell u(x,t)|
			\le C_u\left(1+\left(\log\frac{t}{a}\right)^{\alpha-\ell}\right),
			\quad x\in\Omega,\quad a<t\le T,\quad \ell=1,2,3.
		\end{equation}
		Moreover, the solution satisfies the uniform spatial bound
		\begin{equation}\label{Equation:2.5}
			\sup_{0\le y\le Y}\|U(\cdot,y)\|_{H^8(\Omega)}\le C_u.
		\end{equation}
	\end{theorem}
	
	\begin{proof}
		In this proof, \(C\) denotes a positive constant that may change
		from one estimate to the next. It depends only on \(\alpha\),
		\(\gamma\), \(L\), \(Y\), \(\|u_0\|_X\), and the bounds on \(G\)
		in the statement.
		
		To begin with, we estimate the time derivatives. Setting \(\eta=ys\) in
		\eqref{Equation:2.2} gives
		\[
		U(\cdot,y)-u_0
		=\frac{y^\alpha}{\Gamma(\alpha)}
		\int_0^1(1-s)^{\alpha-1}G(ys)\,\mathrm{d}s,
		\quad 0<y\le Y.
		\]
		The integral is \(X\)-valued. Since \(G\) is continuous on
		\([0,Y]\) in \(X\) and \(\int_0^1(1-s)^{\alpha-1}\,\mathrm{d}s=1/\alpha\),
		\begin{equation}\label{Equation:2.6}
			\|U(\cdot,y)-u_0\|_X
			\le \frac{\sup_{0\le\eta\le Y}\|G(\eta)\|_X}{\Gamma(1+\alpha)}
			\,y^\alpha,
			\quad 0\le y\le Y.
		\end{equation}
		In particular, \(U\) is bounded in \(X\) on \([0,Y]\).
		The integral representation and dominated convergence give
		continuity of \(U(\cdot,y)\) in \(X\) for positive \(y\), and \eqref{Equation:2.6}
		gives continuity at \(y=0\).
		
		Moreover, the same representation identifies the leading-order
		behavior of the solution near the initial time.
		Indeed, by the continuity of \(G\) at \(y=0\),
		we have
		\begin{align*}
			\left\|U(\cdot,y)-u_0-
			\frac{y^\alpha}{\Gamma(1+\alpha)}G(0)\right\|_X
			\leq
			\frac{y^\alpha}{\Gamma(1+\alpha)}
			\sup_{0\leq\eta\leq y}
			\|G(\eta)-G(0)\|_X
			=o(y^\alpha),
			\quad y\to0^+.
		\end{align*}
		Consequently, whenever \(G(0)\neq0\),
		the leading-order increment of the solution
		is proportional to \(y^\alpha\) in \(X\).
		
		The next step is to estimate the higher-order time derivatives.
		For \(0<s<1\) and \(k=1,2,3\), the chain rule and the weighted
		bounds on \(G\) give
		\(\|\partial_y^k[G(ys)]\|_X
		=s^k\|(\partial_y^kG)(ys)\|_X
		\leq Cs^k(ys)^{-k}=Cy^{-k}\).
		The same estimate with \(k=0\) follows from the boundedness of \(G\).
		On any interval \([\varepsilon,Y]\) with \(0<\varepsilon<Y\),
		the norm of each differentiated integrand is bounded by
		\(C\varepsilon^{-k}(1-s)^{\alpha-1}\), which is integrable in \(s\).
		This justifies differentiation under the integral up to order three,
		with left derivatives at \(y=Y\). By the product rule,
		\[
		\partial_y^\ell U(\cdot,y)
		=\frac{1}{\Gamma(\alpha)}
		\sum_{k=0}^{\ell}\binom{\ell}{k}
		\left(\partial_y^{\ell-k}y^\alpha\right)
		\int_0^1(1-s)^{\alpha-1}s^k
		\bigl(\partial_y^kG\bigr)(ys)\,\mathrm{d}s,
		\quad \ell=1,2,3.
		\]
		Each integral has \(X\)-norm at most \(Cy^{-k}\), and
		\(\bigl|\partial_y^{\ell-k}y^\alpha\bigr|\le C y^{\alpha-\ell+k}\).
		Consequently,
		\begin{equation}\label{Equation:2.7}
			\|\partial_y^\ell U(\cdot,y)\|_X
			\le C y^{\alpha-\ell},
			\quad 0<y\le Y,\quad \ell=1,2,3.
		\end{equation}
		For \(t>a\), the chain rule used in Lemma~\ref{Lemma:2.1}
		gives \(\delta_t^\ell u(\cdot,t)=\partial_y^\ell U(\cdot,y)\)
		at \(y=\log(t/a)\). The embedding \(H^1(\Omega)\hookrightarrow
		L^\infty(\Omega)\) and \eqref{Equation:2.7} then give \eqref{Equation:2.4}.
		
		To obtain the spatial bounds in \eqref{Equation:2.3} and
		\eqref{Equation:2.5}, we next exploit the elliptic structure of
		the transformed equation. The definition of \(G\) gives
		\((\gamma\partial_x^4-\partial_x^2+I)U(\cdot,y)=f_y\)
		with \(f_y:=-G(y)+2U(\cdot,y)-U(\cdot,y)^3\).
		This identity holds in \(L^2(\Omega)\) for \(0<y\le Y\).
		Since \(U\) and \(G\) are continuous in \(X\), the identity extends to
		\(y=0\), where \(f_0=-G(0)+2u_0-u_0^3\in X\).
		By the multiplication estimate in \(X=H_{\mathrm{per}}^{4}(\Omega)\),
		\[
		\|f_y\|_X
		\le \|G(y)\|_X + 2\|U(\cdot,y)\|_X
		+ C\|U(\cdot,y)\|_X^3
		\le C,\quad 0\le y\le Y.
		\]
		
		The improved spatial regularity is most transparent in Fourier
		variables. Let \(\xi_m=2\pi m/L\), \(m\in\mathbb Z\). Taking the
		Fourier coefficient of the spatial equation at frequency \(\xi_m\)
		gives
		\((1+\xi_m^2+\gamma\xi_m^4)\widehat U_m(y)
		=\widehat{f_y}_m\).
		Since \(\gamma>0\), we obtain
		\(1+\xi_m^2+\gamma\xi_m^4
		\ge \min\{1/2,\gamma\}(1+\xi_m^2)^2\).
		Indeed, for \(\gamma\ge1/2\), the difference between the left-hand
		side and \(\frac12(1+\xi_m^2)^2\) equals
		\(\frac12+(\gamma-\frac12)\xi_m^4\). For \(0<\gamma<1/2\), the
		difference from \(\gamma(1+\xi_m^2)^2\) equals
		\((1-\gamma)+(1-2\gamma)\xi_m^2\). Both differences are
		nonnegative.
		Squaring the resulting bound on \(\widehat U_m(y)\) and summing over
		all \(m\) gives
		\[
		\sum_{m\in\mathbb Z}(1+\xi_m^2)^8|\widehat U_m(y)|^2
		\le C\sum_{m\in\mathbb Z}(1+\xi_m^2)^4|\widehat{f_y}_m|^2
		\le C\|f_y\|_X^2.
		\]
		Thus \(U(\cdot,y)\in H_{\mathrm{per}}^8(\Omega)\) and
		\(\|U(\cdot,y)\|_{H^8(\Omega)}\le C\|f_y\|_X\).
		Taking the supremum over \(0\le y\le Y\) proves
		\eqref{Equation:2.5}.
		
		Finally, by \(H^1(\Omega)\hookrightarrow L^\infty(\Omega)\), for
		\(k=0,1,2,3,4\),
		\[
		\|\partial_x^k U(\cdot,y)\|_{L^\infty(\Omega)}
		\le C\|\partial_x^k U(\cdot,y)\|_{H^1(\Omega)}
		\le C\|U(\cdot,y)\|_{H^8(\Omega)}
		\le C.
		\]
		Since \(u(x,t)=U(x,\log(t/a))\), this proves \eqref{Equation:2.3}.
	\end{proof}
	
	Theorem~\ref{Theorem:2.2} supplies the temporal and spatial regularity
	bounds required in the subsequent error analysis.
	
	\section{Logarithmic L2 approximation}
	\label{sec3}
	
	This section develops a logarithmic \(L2\) approximation to the
	Caputo--Hadamard fractional derivative for the EFK equation. The
	construction proceeds in three steps. It starts with the nonuniform
	temporal mesh that resolves the weak singularity near \(t=a\), then
	defines the discrete approximation and its convolution coefficients, and
	finally derives a consistency estimate that makes the initial-layer
	behavior explicit. The resulting operator will serve as the temporal
	discretization in Section~\ref{sec4}.
	
	\subsection{Logarithmic nonuniform temporal mesh}
	\label{sec3.1}
	To resolve the initial weak singularity, we use a nonuniform mesh in
	time and a uniform mesh in space. In logarithmic time we partition
	\([\log a,\log T]\) into \(N\) subintervals
	with nodes
	\(\log a=\log t_0<\log t_1<\cdots<\log t_N=\log T\)
	defined by
	\[
	\log t_k
	=
	\log a+
		\frac{k(4k^2+12k+11)}{N(4N^2+12N+11)}(\log T-\log a).
	\]
	Equivalently, the interval $[a,T]$ is divided into $N$ subintervals
	with $a=t_0<t_1<\cdots<t_N=T$ and
	\(t_k=a(T/a)^{\mu_k}\) for \(k=0,1,\ldots,N\),
	where
	\(\mu_k=\frac{k(4k^2+12k+11)}
	{N(4N^2+12N+11)}\). Since \(\mu_0=0\), \(\mu_N=1\), and
	\(\{\mu_k\}\) is strictly increasing, these nodes define a valid
	temporal mesh. The logarithmic temporal step is
	\[
	\tau_k =\log t_k-\log t_{k-1}
	=\frac{3(2k+1)^2\left(\log T-\log a\right)}{N(4N^2+12N+11)},
	\quad k=1,2,\ldots,N.
	\]
	
	\subsection{L2 approximation of the Caputo--Hadamard fractional derivative}
	\label{sec3.2}
	
	Using the temporal mesh above, we construct the associated \(L2\)
	approximation to the Caputo--Hadamard fractional derivative. For
	simplicity, we write \(u^n=u(t_n)\) for \(0\leq n\leq N\) and start
	from the equivalent representation \eqref{Equation:1.4}. This
	representation shows that the natural interpolation variable is
	$\log s$ rather than physical time $s$.

	At the first time level \(n=1\), the derivative on \([t_0,t_1]\)
	uses linear interpolation in \(\log s\). For $n=1$, we take
	\begin{equation*}
		\Pi_{1,1}u(s)
		=
		\frac{\log s-\log t_1}{\log t_0-\log t_1}u^0
		+
		\frac{\log s-\log t_0}{\log t_1-\log t_0}u^1,
		\quad s\in[t_0,t_1].
	\end{equation*}
	At higher levels \(n\ge2\), the approximation is based on piecewise
	quadratic Lagrange interpolation in \(\log s\). On each interval
	$[t_{j-1},t_j]$ with $1\le j\le n-1$, the interpolant in \(\log s\)
	is given by
	\begin{equation}\label{Equation:3.1}
		\begin{aligned}
			\Pi_{2,j}u(s)
			={}&
			\frac{(\log s-\log t_j)(\log s-\log t_{j+1})}{(\log t_{j-1}-\log t_j)(\log t_{j-1}-\log t_{j+1})}u^{j-1}
			+
			\frac{(\log s-\log t_{j-1})(\log s-\log t_{j+1})}{(\log t_j-\log t_{j-1})(\log t_j-\log t_{j+1})}u^j\\
			&+
			\frac{(\log s-\log t_{j-1})(\log s-\log t_j)}{(\log t_{j+1}-\log t_{j-1})(\log t_{j+1}-\log t_j)}u^{j+1},
			\quad s\in[t_{j-1},t_j].
		\end{aligned}
	\end{equation}
	Using \(\tau_j=\log t_j-\log t_{j-1}\),
	we rewrite \eqref{Equation:3.1} as
	\begin{equation}\label{Equation:3.2}
		\begin{aligned}
			\Pi_{2,j}u(s)
			={}&
			\frac{(\log s-\log t_j)(\log s-\log t_{j+1})}{\tau_j(\tau_j+\tau_{j+1})}u^{j-1}-
			\frac{(\log s-\log t_{j-1})(\log s-\log t_{j+1})}{\tau_j\tau_{j+1}}u^j\\
			&+
			\frac{(\log s-\log t_{j-1})(\log s-\log t_j)}{\tau_{j+1}(\tau_j+\tau_{j+1})}u^{j+1},
			\quad s\in[t_{j-1},t_j].
		\end{aligned}
	\end{equation}
	On the final interval \([t_{n-1},t_n]\), no additional interpolation
	node is introduced. We use the same quadratic polynomial
	\(\Pi_{2,n-1}u(s)\), determined by \(t_{n-2}\), \(t_{n-1}\), and
	\(t_n\), on this final interval as well.
	
	Based on the above interpolation, the L2 approximation to the Caputo--Hadamard fractional derivative is defined as follows. For $n=1$, define
	\begin{equation*}
		\bigl({}_{\mathrm{CH}}D_{a,\tau}^\alpha u\bigr)^1
		=
		\frac{1}{\Gamma(1-\alpha)}
		\int_a^{t_1}
		\left(\log\frac{t_1}{s}\right)^{-\alpha}
		\delta_s\Pi_{1,1}u(s)\,\frac{\mathrm{d}s}{s}.
	\end{equation*}
	A direct calculation gives
	\begin{equation}\label{Equation:3.3}
		\bigl({}_{\mathrm{CH}}D_{a,\tau}^\alpha u\bigr)^1
		=
		\frac{u^1-u^0}{\Gamma(2-\alpha)\tau_1^\alpha}.
	\end{equation}
	
	For $n\ge2$, we define
	\begin{equation*}
		\bigl({}_{\mathrm{CH}}D_{a,\tau}^\alpha u\bigr)^n
		=
		\frac{1}{\Gamma(1-\alpha)}
		\left[
		\sum_{j=1}^{n-1}
		\int_{t_{j-1}}^{t_j}
		\left(\log\frac{t_n}{s}\right)^{-\alpha}
		\delta_s\Pi_{2,j}u(s)\,\frac{\mathrm{d}s}{s}
		+
		\int_{t_{n-1}}^{t_n}
		\left(\log\frac{t_n}{s}\right)^{-\alpha}
		\delta_s\Pi_{2,n-1}u(s)\,\frac{\mathrm{d}s}{s}
		\right].
	\end{equation*}
	
	By differentiating \eqref{Equation:3.2} with respect to $\log s$, one obtains
	\begin{equation}\label{Equation:3.4}
		\bigl({}_{\mathrm{CH}}D_{a,\tau}^\alpha u\bigr)^n
		=
		\frac{1}{\Gamma(1-\alpha)}
		\left[
		\sum_{j=1}^{n-1}\Bigl(a_j^{(n)}u^{j-1}+b_j^{(n)}u^j+c_j^{(n)}u^{j+1}\Bigr)
		+
		a_n^{(n)}u^{n-2}+b_n^{(n)}u^{n-1}+c_n^{(n)}u^n
		\right],
		\quad n\ge2,
	\end{equation}
	where, for \(1\leq j\leq n-1\),
	\begin{equation*}
		\begin{aligned}
			a_j^{(n)}
			&=
			\int_{t_{j-1}}^{t_j}
			\frac{2\log s-\log t_j-\log t_{j+1}}{\tau_j(\tau_j+\tau_{j+1})}
			\left(\log\frac{t_n}{s}\right)^{-\alpha}\frac{\mathrm{d}s}{s},\\[1ex]
			b_j^{(n)}
			&=
			-\int_{t_{j-1}}^{t_j}
			\frac{2\log s-\log t_{j-1}-\log t_{j+1}}{\tau_j\tau_{j+1}}
			\left(\log\frac{t_n}{s}\right)^{-\alpha}\frac{\mathrm{d}s}{s},\quad
			c_j^{(n)}
			=
			\int_{t_{j-1}}^{t_j}
			\frac{2\log s-\log t_{j-1}-\log t_j}{\tau_{j+1}(\tau_j+\tau_{j+1})}
			\left(\log\frac{t_n}{s}\right)^{-\alpha}\frac{\mathrm{d}s}{s}.
		\end{aligned}
	\end{equation*}
	For $j=n$,
	\begin{equation*}
		\begin{aligned}
			a_n^{(n)}
			&=
			\int_{t_{n-1}}^{t_n}
			\frac{2\log s-\log t_{n-1}-\log t_n}{\tau_{n-1}(\tau_{n-1}+\tau_n)}
			\left(\log\frac{t_n}{s}\right)^{-\alpha}\frac{\mathrm{d}s}{s},\\[1ex]
			b_n^{(n)}
			&=
			-\int_{t_{n-1}}^{t_n}
			\frac{2\log s-\log t_{n-2}-\log t_n}{\tau_{n-1}\tau_n}
			\left(\log\frac{t_n}{s}\right)^{-\alpha}\frac{\mathrm{d}s}{s},\quad
			c_n^{(n)}
			=
			\int_{t_{n-1}}^{t_n}
			\frac{2\log s-\log t_{n-2}-\log t_{n-1}}{\tau_n(\tau_{n-1}+\tau_n)}
			\left(\log\frac{t_n}{s}\right)^{-\alpha}\frac{\mathrm{d}s}{s}.
		\end{aligned}
	\end{equation*}
	
	Since the three Lagrange basis functions of each
	quadratic interpolant sum to one, their derivatives
	with respect to \(\log s\) sum to zero. Hence,
	\begin{equation}\label{Equation:3.5}
		a_j^{(n)}+b_j^{(n)}+c_j^{(n)}=0,
		\quad 1\le j\le n.
	\end{equation}
	By \eqref{Equation:3.5}, it suffices to determine
	\(a_j^{(n)}\) and \(c_j^{(n)}\), since
	\(b_j^{(n)}=-a_j^{(n)}-c_j^{(n)}\)
	for \(1\leq j\leq n\).
	Direct integration gives, for \(1\leq j\leq n-1\),
	\begin{equation}\label{Equation:3.6}
		\begin{aligned}
			a_j^{(n)}
			={}&
			\frac{\tau_{j+1}}{(1-\alpha)\tau_j(\tau_j+\tau_{j+1})}
			\left(\log\frac{t_n}{t_j}\right)^{1-\alpha}
			-
			\frac{2\tau_j+\tau_{j+1}}{(1-\alpha)\tau_j(\tau_j+\tau_{j+1})}
			\left(\log\frac{t_n}{t_{j-1}}\right)^{1-\alpha}\\
			&\quad
			+
			\frac{2}{(2-\alpha)(1-\alpha)\tau_j(\tau_j+\tau_{j+1})}
			\left[
			\left(\log\frac{t_n}{t_{j-1}}\right)^{2-\alpha}
			-
			\left(\log\frac{t_n}{t_j}\right)^{2-\alpha}
			\right],\\[1.2ex]
			c_j^{(n)}
			={}&
			\frac{1}{(1-\alpha)\tau_{j+1}(\tau_j+\tau_{j+1})}
			\left[
			-\tau_j\left(
			\left(\log\frac{t_n}{t_{j-1}}\right)^{1-\alpha}
			+
			\left(\log\frac{t_n}{t_j}\right)^{1-\alpha}
			\right)
			+
			\frac{2}{2-\alpha}
			\left(
			\left(\log\frac{t_n}{t_{j-1}}\right)^{2-\alpha}
			-
			\left(\log\frac{t_n}{t_j}\right)^{2-\alpha}
			\right)
			\right].\\[1.2ex]
		\end{aligned}
	\end{equation}
	For \(j=n\), we obtain
	\begin{equation}\label{Equation:3.7}
		\begin{aligned}
			a_n^{(n)}
			=
			\frac{\alpha\,\tau_n^{2-\alpha}}
			{(2-\alpha)(1-\alpha)\tau_{n-1}
				(\tau_{n-1}+\tau_n)},\quad
			c_n^{(n)}
			=
			\frac{1}{(1-\alpha)\tau_n^\alpha}
			+
			\frac{\alpha\,\tau_n^{1-\alpha}}
			{(2-\alpha)(1-\alpha)(\tau_{n-1}+\tau_n)}.
		\end{aligned}
	\end{equation}
	Next, we rewrite the above discrete operator in an incremental form. Let
	\(\nabla_\tau u^k:=u^k-u^{k-1}\) for \(k\ge1\).
	Then, from \eqref{Equation:3.3}, we obtain
	\(\bigl({}_{\mathrm{CH}}D_{a,\tau}^\alpha u\bigr)^1
	=\nabla_\tau u^1/[\Gamma(2-\alpha)\tau_1^\alpha]\).
	For $n\ge2$, using \eqref{Equation:3.5} and \eqref{Equation:3.4}, we obtain
	\begin{equation}\label{Equation:3.8}
		\bigl({}_{\mathrm{CH}}D_{a,\tau}^\alpha u\bigr)^n
		=
		\frac{1}{\Gamma(1-\alpha)}
		\left[
		\bigl(c_{n-1}^{(n)}+c_n^{(n)}\bigr)\nabla_\tau u^n
		-a_n^{(n)}\nabla_\tau u^{n-1}
		-a_1^{(n)}\nabla_\tau u^1
		+\sum_{j=2}^{n-1}d_j^{(n)}\nabla_\tau u^j
		\right],
	\end{equation}
	where \( d_j^{(n)} = c_{j-1}^{(n)} - a_j^{(n)} \) for \( 2 \le j \le n-1 \).
	
	Combining \eqref{Equation:3.3} and
	\eqref{Equation:3.8}, we obtain the discrete
	convolution representation
	\begin{equation}\label{Equation:3.9}
		\bigl({}_{\mathrm{CH}}D_{a,\tau}^\alpha u\bigr)^n
		=
		\sum_{k=1}^{n}A_{n-k}^{(n)}\nabla_{\tau}u^k,
		\quad n\ge1.
	\end{equation}
	Here the discrete convolution kernels $A_{n-k}^{(n)}$ are defined by
	\begin{equation}\label{Equation:3.10}
		A_0^{(1)}=\frac{1}{\Gamma(2-\alpha)\tau_1^\alpha},
		\quad
		A_1^{(2)}=-\frac{a_1^{(2)}+a_2^{(2)}}{\Gamma(1-\alpha)},
		\quad
		A_0^{(2)}=\frac{c_1^{(2)}+c_2^{(2)}}{\Gamma(1-\alpha)}.
	\end{equation}
	
	Collecting the coefficients of the backward differences in
	\eqref{Equation:3.8} requires particular attention to the additional term
	\(-a_n^{(n)}\nabla_\tau u^{n-1}\), which must be included in the coefficient of
	\(\nabla_\tau u^{n-1}\). Since this contribution belongs to the
	same difference, for $n\ge3$ the kernels
	$A_{n-k}^{(n)}$ are given by
	\begin{equation}\label{Equation:3.11}
		A_{n-k}^{(n)}
		=
		\begin{cases}
			-\dfrac{a_1^{(n)}}{\Gamma(1-\alpha)}, & k=1,\\[1.2ex]
			\dfrac{c_{k-1}^{(n)}-a_k^{(n)}}{\Gamma(1-\alpha)}, & 2\le k\le n-2,\\[1.2ex]
			\dfrac{c_{n-2}^{(n)}-a_{n-1}^{(n)}-a_n^{(n)}}{\Gamma(1-\alpha)}, & k=n-1,\\[1.2ex]
			\dfrac{c_{n-1}^{(n)}+c_n^{(n)}}{\Gamma(1-\alpha)}, & k=n.
		\end{cases}
	\end{equation}

	\subsection{Error estimate for the logarithmic L2 approximation}
	
	The accuracy of the logarithmic \(L2\) operator is quantified by
	the following consistency estimate. Since the initial singularity
	dominates at early levels, the bound is stated in terms of the
	level index \(n\) and is valid from level three onward.

	\begin{theorem}\label{Theorem:3.1}
		Let \(0<\alpha<1\) and \(u\in C([a,T])\cap C^3((a,T])\).
		Assume that \(u\) satisfies the logarithmic regularity bounds
		in \eqref{Equation:2.4} for \(\ell=1,3\).
		On the logarithmic mesh of Section~\ref{sec3.1}, define the consistency error by
		\(R^n={}_{\mathrm{CH}}D_{a,t}^{\alpha}u(t_n)
		-\left({}_{\mathrm{CH}}D_{a,\tau}^{\alpha}u\right)^n\).
		Then there exists a constant \(C_*>0\), independent of \(n\) and \(N\),
		such that
		\[
		|R^n|
		\le C_* n^{-\min\{3\alpha,\,3-\alpha\}},
		\quad 3\le n\le N.
		\]
	\end{theorem}
	
	\begin{proof}
		Fix \(3\le n\le N\). Here \(C\) is a positive constant independent
		of \(n\) and \(N\). Its value may change from one estimate to the next.
		By the mesh formulas in Section~\ref{sec3.1}, for \(1\le k\le N\),
		\begin{equation}\label{Equation:3.12}
			\begin{aligned}
				\frac{4\log(T/a)}{27}\left(\frac{k}{N}\right)^3
				\le \log\frac{t_k}{a}
				\le \frac{27\log(T/a)}{4}\left(\frac{k}{N}\right)^3,\quad
				\frac{4\log(T/a)}{9}\frac{k^2}{N^3}
				\le \tau_k
				\le \frac{27\log(T/a)}{4}\frac{k^2}{N^3}.
			\end{aligned}
		\end{equation}
		
		To separate the sources of error, let
		\(\chi_j(s)=u(s)-(\Pi_{2,j}u)(s)\), where \(\Pi_{2,j}u\) is the
		quadratic interpolant in the logarithmic variable at
		\(t_{j-1},t_j,t_{j+1}\). Subtracting the integral form of the L2
		approximation from the Caputo--Hadamard derivative gives
		\(R^n=R_{\mathrm{st}}^n+R_{\mathrm{his}}^n+R_{\mathrm{loc}}^n\), where
		\begin{equation}\label{Equation:3.13}
			\begin{aligned}
				R_{\mathrm{st}}^n
				&=\frac{1}{\Gamma(1-\alpha)}
				\int_a^{t_1}\left(\log\frac{t_n}{s}\right)^{-\alpha}
				\delta_s\chi_1(s)\,\frac{\mathrm{d}s}{s},\\
				R_{\mathrm{his}}^n
				&=\frac{1}{\Gamma(1-\alpha)}
				\sum_{j=2}^{n-2}\int_{t_{j-1}}^{t_j}
				\left(\log\frac{t_n}{s}\right)^{-\alpha}
				\delta_s\chi_j(s)\,\frac{\mathrm{d}s}{s},\quad
				R_{\mathrm{loc}}^n
				=\frac{1}{\Gamma(1-\alpha)}
				\int_{t_{n-2}}^{t_n}\left(\log\frac{t_n}{s}\right)^{-\alpha}
				\delta_s\chi_{n-1}(s)\,\frac{\mathrm{d}s}{s}.
			\end{aligned}
		\end{equation}
		The last two intervals use the same interpolant \(\Pi_{2,n-1}u\).
		For \(n=3\), the history sum is empty.
		
		The starting contribution is controlled first. Integrating
		\eqref{Equation:2.4} with \(\ell=1\) from \(a\) to \(s\) gives
		\begin{equation}\label{Equation:3.14}
			|u(s)-u(a)|
			\le\int_a^s|\delta_\xi u(\xi)|\,\frac{\mathrm{d}\xi}{\xi}
			\le C\left[\log\frac{s}{a}
			+\frac{1}{\alpha}\left(\log\frac{s}{a}\right)^\alpha\right]
			\le C\left(\log\frac{s}{a}\right)^\alpha .
		\end{equation}
		The integral at \(a\) is finite because \(\alpha>0\), and the
		last bound uses \(0\le\log(s/a)\le\log(T/a)\).
		The first three logarithmic nodes relative to \(a\) are
		\(0,\tau_1,(34/9)\tau_1\). For their Lagrange basis functions
		\(\ell_0,\ell_1,\ell_2\), the identity \(\sum_{i=0}^2\ell_i=1\) gives
		\[
		\delta_s(\Pi_{2,1}u)(s)
		=[u(t_1)-u(a)]\delta_s\ell_1(s)
		+[u(t_2)-u(a)]\delta_s\ell_2(s).
		\]
		Differentiating the basis functions with respect to \(\log s\) gives
		\[
		\delta_s\ell_1(s)=\frac{34\tau_1-18\log(s/a)}{25\tau_1^2},
		\quad
		\delta_s\ell_2(s)=\frac{81[2\log(s/a)-\tau_1]}{850\tau_1^2}.
		\]
		On \([a,t_1]\), both basis derivatives are bounded by \(C/\tau_1\).
		Together with \eqref{Equation:3.14}, this gives
		\(|\delta_s(\Pi_{2,1}u)(s)|\le C\tau_1^{\alpha-1}\).
		The same integral estimate in \eqref{Equation:3.14} with
		\(s=t_1\) bounds the integral of \(|\delta_su(s)|\) by \(C\tau_1^\alpha\).
		Using \(\log(t_n/s)\ge\log(t_n/t_1)\) in \eqref{Equation:3.13}, we get
		\[
		|R_{\mathrm{st}}^n|
		\le C\tau_1^\alpha\left(\log\frac{t_n}{t_1}\right)^{-\alpha}.
		\]
		By \eqref{Equation:3.12}, \(\tau_1\le CN^{-3}\) and
		\[
		\log\frac{t_n}{t_1}
		=\sum_{k=2}^n\tau_k
		\ge\frac{4\log(T/a)}{9N^3}\int_1^n x^2\,\mathrm{d}x
		=\frac{4\log(T/a)}{27N^3}(n^3-1).
		\]
		Since \(n^3-1\ge(26/27)n^3\), it follows that
		\begin{equation}\label{Equation:3.15}
			|R_{\mathrm{st}}^n|\le Cn^{-3\alpha}.
		\end{equation}
		
		Next, we estimate the history contribution. Since \(\chi_j\)
		vanishes at both endpoints of \([t_{j-1},t_j]\), integration by
		parts using \(\delta_s=s\partial_s\) gives
		\begin{equation}\label{Equation:3.16}
			\int_{t_{j-1}}^{t_j}\left(\log\frac{t_n}{s}\right)^{-\alpha}
			\delta_s\chi_j(s)\,\frac{\mathrm{d}s}{s}
			=-\alpha\int_{t_{j-1}}^{t_j}
			\left(\log\frac{t_n}{s}\right)^{-\alpha-1}
			\chi_j(s)\,\frac{\mathrm{d}s}{s}.
		\end{equation}
		On \([t_{j-1},t_j]\), the quadratic interpolation remainder satisfies
		\[
		|\chi_j(s)|
		\le
		\frac{\tau_j^2(\tau_j+\tau_{j+1})}{24}
		\max_{t_{j-1}\le \xi\le t_{j+1}}|\delta_\xi^3 u(\xi)|.
		\]
		Here \(\log(s/t_{j-1})\log(t_j/s)\le\tau_j^2/4\) and
		\(\log(t_{j+1}/s)\le\tau_j+\tau_{j+1}\).
		By \eqref{Equation:2.4} with \(\ell=3\), and since
		\([\log(\xi/a)]^{\alpha-3}\) is decreasing and bounded away from zero
		on \((a,T]\), we have
		\[
		\max_{t_{j-1}\le\xi\le t_{j+1}}|\delta_\xi^3u(\xi)|
		\le C\left(\log\frac{t_{j-1}}{a}\right)^{\alpha-3}.
		\]
		For \(s\in[t_{j-1},t_j]\), we have
		\((\log(t_n/s))^{-\alpha-1}\le(\log(t_n/t_j))^{-\alpha-1}\).
		Combining these bounds in \eqref{Equation:3.16} and using
		\(\tau_j+\tau_{j+1}\le(34/9)\tau_j\), we obtain
		\begin{equation}\label{Equation:3.17}
			|R_{\mathrm{his}}^n|
			\le C\sum_{j=2}^{n-2}\tau_j^4
			\left(\log\frac{t_n}{t_j}\right)^{-\alpha-1}
			\left(\log\frac{t_{j-1}}{a}\right)^{\alpha-3}.
		\end{equation}
		
		To control the history sum, we begin with the range
		\(2\le j\le \lfloor n/2\rfloor\). For this range, the sum
		\(\log(t_n/t_j)=\sum_{k=j+1}^{n}\tau_k\) includes all steps with \(k>n/2\).
		By \eqref{Equation:3.12}, \(\tau_k\ge C^{-1}n^2/N^3\) for these steps.
		There are at least \(n/2\) such steps, so
		\(\log(t_n/t_j)\ge C^{-1}(n/N)^3\).
		Also, \(j-1\ge j/2\), so \eqref{Equation:3.12} gives
		\(\log(t_{j-1}/a)\ge C^{-1}(j/N)^3\).
		For this range of \(j\), each summand on the
		right-hand side of \eqref{Equation:3.17}
		is bounded above by
		\[
		C\frac{j^8}{N^{12}}\left(\frac{n}{N}\right)^{-3\alpha-3}
		\left(\frac{j}{N}\right)^{3\alpha-9}
		=Cn^{-3\alpha-3}j^{3\alpha-1}.
		\]
		If \(3\alpha<1\), the function \(x^{3\alpha-1}\) is decreasing,
		so each term \(j^{3\alpha-1}\) is at most the integral of
		\(x^{3\alpha-1}\) over \([j-1,j]\). If \(3\alpha\ge 1\),
		the function is nondecreasing, and the same bound holds using
		\([j,j+1]\). Adding these integrals gives
		\[
		\sum_{j=2}^{\lfloor n/2\rfloor} j^{3\alpha-1}
		\le \int_0^n x^{3\alpha-1}\,\mathrm{d}x
		= \frac{n^{3\alpha}}{3\alpha}.
		\]
		Thus the first part of the history sum is at most \(Cn^{-3}\).
		
		On the remaining range \(\lfloor n/2\rfloor<j\le n-2\), we have
		\(j-1\ge n/3\).
		By \eqref{Equation:3.12},
		\(\log(t_{j-1}/a)\ge C^{-1}(n/N)^3\) and
		\(\log(t_n/t_j)=\sum_{k=j+1}^n\tau_k
		\ge C^{-1}(n-j)n^2/N^3\).
		The corresponding terms in \eqref{Equation:3.17} are bounded by
		\[
		C\left(\frac{n^2}{N^3}\right)^{3-\alpha}
		\left(\frac{n}{N}\right)^{3\alpha-9}
		(n-j)^{-\alpha-1}
		=Cn^{-(3-\alpha)}(n-j)^{-\alpha-1}.
		\]
		Since \(\sum_{m=2}^\infty m^{-\alpha-1}\le 1/\alpha\) and
		\(n^{-3}\le n^{-(3-\alpha)}\), the two ranges give
		\begin{equation}\label{Equation:3.18}
			|R_{\mathrm{his}}^n|\le Cn^{-(3-\alpha)}.
		\end{equation}
		
		It remains to estimate the local contribution. For this term, the
		interpolation remainder satisfies
		\begin{equation}\label{Equation:3.19}
			|\chi_{n-1}(s)|
			\le \frac{(\tau_{n-1}+\tau_n)^2}{6}
			\log\frac{t_n}{s}
			\max_{t_{n-2}\le\xi\le t_n}|\delta_\xi^3u(\xi)|,
			\quad t_{n-2}\le s\le t_n.
		\end{equation}
		The node \(t_n\) gives the logarithmic difference \(\log(t_n/s)\).
		The other two differences are each at most \(\tau_{n-1}+\tau_n\)
		in absolute value. The boundary term at \(t_{n-2}\) is zero because
		\(\chi_{n-1}(t_{n-2})=0\). By \eqref{Equation:3.19}, since \(1-\alpha>0\), the expression
		\((\log(t_n/s))^{-\alpha}\chi_{n-1}(s)\)
		tends to zero as \(s\) approaches \(t_n\) from below. The same bound shows that the integral after
		integration by parts is finite. Hence
		\[
		R_{\mathrm{loc}}^n
		=-\frac{\alpha}{\Gamma(1-\alpha)}
		\int_{t_{n-2}}^{t_n}\left(\log\frac{t_n}{s}\right)^{-\alpha-1}
		\chi_{n-1}(s)\,\frac{\mathrm{d}s}{s}.
		\]
		Applying \eqref{Equation:3.19} and making the
		change of variable \(y=\log(t_n/s)\), we evaluate
		the remaining integral as
		\((\tau_{n-1}+\tau_n)^{1-\alpha}/(1-\alpha)\).
		It follows that
		\begin{equation}\label{Equation:3.20}
			|R_{\mathrm{loc}}^n|
			\le \frac{\alpha}{6\Gamma(2-\alpha)}
			(\tau_{n-1}+\tau_n)^{3-\alpha}
			\max_{t_{n-2}\le\xi\le t_n}|\delta_\xi^3u(\xi)|.
		\end{equation}
		Since \(n-2\ge n/3\), \eqref{Equation:3.12} and
		\eqref{Equation:2.4} give
		\(\tau_{n-1}+\tau_n\le Cn^2/N^3\) and
		\(\max_{t_{n-2}\le\xi\le t_n}|\delta_\xi^3u(\xi)|
		\le C(n/N)^{3\alpha-9}\).
		It follows from \eqref{Equation:3.20} that
		\begin{equation}\label{Equation:3.21}
			|R_{\mathrm{loc}}^n|
			\le C\left(\frac{n^2}{N^3}\right)^{3-\alpha}
			\left(\frac{n}{N}\right)^{3\alpha-9}
			=Cn^{-(3-\alpha)}.
		\end{equation}
		Combining \eqref{Equation:3.15}, \eqref{Equation:3.18}, and
		\eqref{Equation:3.21} gives
		\begin{equation*}
			|R^n|\le C\bigl(n^{-3\alpha}+n^{-(3-\alpha)}\bigr)
			\le C_*n^{-\min\{3\alpha,\,3-\alpha\}},
		\end{equation*}
		with \(C_*\) independent of \(n\) and \(N\).
		This completes the proof.
	\end{proof}
	
	The initial-layer dependence made explicit in
	Theorem~\ref{Theorem:3.1} also motivates the separate treatment of
	starting errors and accumulated history in Section~\ref{sec5.4}.
	
	\subsection{Temporal convergence of the logarithmic L2 scheme}
	To verify the accuracy of the logarithmic \(L2\) temporal
discretization, we test the formula on the following known function
	\[
	u(t)=
	\left(\log\frac{t}{a}\right)^{\alpha}
	+
	\left(\log\frac{t}{a}\right)^{\alpha+1}
	+
	\left(\log\frac{t}{a}\right)^3 .
	\]
	This function satisfies the logarithmic regularity assumptions of
	Theorem~\ref{Theorem:3.1} and has an initial weak singularity. Its
	exact Caputo--Hadamard derivative is
	\[
	{}_{\mathrm{CH}}D_{a,t}^{\alpha}u(t)
	=
	\Gamma(\alpha+1)
	+
	\Gamma(\alpha+2)\left(\log\frac{t}{a}\right)
	+
	\frac{6}{\Gamma(4-\alpha)}
	\left(\log\frac{t}{a}\right)^{3-\alpha}.
	\]
	The logarithmic interval has length \(\log(T/a)=1\). On the prescribed
	logarithmic mesh, approximations \(U^n\) are generated by
	applying the \(L1\) formula at \(n=1\) and the \(L2\) formula at
	subsequent levels to
	\[
	{}_{\mathrm{CH}}D_{a,t}^{\alpha}U(t)+U(t)
	={}_{\mathrm{CH}}D_{a,t}^{\alpha}u(t)+u(t),
	\quad t\in(a,T],\qquad U(a)=0.
	\]
	The difference \(U^n-u(t_n)\) therefore measures the error of the
temporal approximation.
	
	The maximum error and the observed convergence order are
	\[
	\mathrm{Error}(N)=\max_{1\le n\le N}\left|u(t_n)-U^n\right|,
	\quad
	\mathrm{Order}=
	\log_2\frac{\mathrm{Error}(N/2)}{\mathrm{Error}(N)}.
	\]
	
	Table~\ref{Table:1} reports the maximum errors and observed
	orders. The observed orders approach the reference order
	\(\min\{3\alpha,3-\alpha\}\) from Theorem~\ref{Theorem:3.1}.
	At \(\alpha=3/4\), for example, the finest-mesh order is
	\(2.248883\), close to the common reference value \(2.25\).

	\begin{table}[!htbp]
		\centering
		\caption{Temporal errors and convergence orders for the known function with different values of $\alpha$.}
		\label{Table:1}
		\renewcommand{\arraystretch}{1.12}
		\small
		
		\begin{tabular}{ccccccc}
			\toprule
			$N$
			& \multicolumn{2}{c}{$\alpha=0.20$}
			& \multicolumn{2}{c}{$\alpha=0.40$}
			& \multicolumn{2}{c}{$\alpha=0.60$}
			\\
			\cmidrule(lr){2-3}
			\cmidrule(lr){4-5}
			\cmidrule(lr){6-7}
			&
			\(\mathrm{Error}(N)\) & \(\mathrm{Order}\)
			&
			\(\mathrm{Error}(N)\) & \(\mathrm{Order}\)
			&
			\(\mathrm{Error}(N)\) & \(\mathrm{Order}\)
			\\
			\midrule
			$80$   & $1.38405706\mathrm{e}{-02}$ & $-$        & $2.25796838\mathrm{e}{-03}$ & $-$        & $2.94146400\mathrm{e}{-04}$ & $-$        \\
			$160$  & $9.44942561\mathrm{e}{-03}$ & $0.550605$ & $9.95604735\mathrm{e}{-04}$ & $1.181380$ & $8.58848782\mathrm{e}{-05}$ & $1.776058$ \\
			$320$  & $6.37731241\mathrm{e}{-03}$ & $0.567278$ & $4.36035800\mathrm{e}{-04}$ & $1.191127$ & $2.48414681\mathrm{e}{-05}$ & $1.789654$ \\
			$640$  & $4.27087981\mathrm{e}{-03}$ & $0.578415$ & $1.90352673\mathrm{e}{-04}$ & $1.195772$ & $7.15712497\mathrm{e}{-06}$ & $1.795298$ \\
			$1280$ & $2.84561693\mathrm{e}{-03}$ & $0.585792$ & $8.29718539\mathrm{e}{-05}$ & $1.197981$ & $2.05850166\mathrm{e}{-06}$ & $1.797786$ \\
			$2560$ & $1.88960677\mathrm{e}{-03}$ & $0.590655$ & $3.61398179\mathrm{e}{-05}$ & $1.199033$ & $5.91587088\mathrm{e}{-07}$ & $1.798932$ \\
			\midrule
			\multicolumn{2}{c}{Reference order}
			& $0.60$
			& & $1.20$
			& & $1.80$ \\
			\bottomrule
		\end{tabular}
		
		\vspace{0.8em}
		
		\begin{tabular}{ccccccc}
			\toprule
			$N$
			& \multicolumn{2}{c}{$\alpha=0.75$}
			& \multicolumn{2}{c}{$\alpha=0.80$}
			& \multicolumn{2}{c}{$\alpha=0.90$}
			\\
			\cmidrule(lr){2-3}
			\cmidrule(lr){4-5}
			\cmidrule(lr){6-7}
			&
			\(\mathrm{Error}(N)\) & \(\mathrm{Order}\)
			&
			\(\mathrm{Error}(N)\) & \(\mathrm{Order}\)
			&
			\(\mathrm{Error}(N)\) & \(\mathrm{Order}\)
			\\
			\midrule
			$80$   & $2.69853909\mathrm{e}{-04}$ & $-$        & $3.44119717\mathrm{e}{-04}$ & $-$        & $5.47810293\mathrm{e}{-04}$ & $-$        \\
			$160$  & $5.83489619\mathrm{e}{-05}$ & $2.209400$ & $7.71408318\mathrm{e}{-05}$ & $2.157344$ & $1.31904337\mathrm{e}{-04}$ & $2.054184$ \\
			$320$  & $1.24235691\mathrm{e}{-05}$ & $2.231627$ & $1.70235038\mathrm{e}{-05}$ & $2.179967$ & $3.12512113\mathrm{e}{-05}$ & $2.077508$ \\
			$640$  & $2.62612480\mathrm{e}{-06}$ & $2.242072$ & $3.72860993\mathrm{e}{-06}$ & $2.190818$ & $7.34520741\mathrm{e}{-06}$ & $2.089037$ \\
			$1280$ & $5.53293800\mathrm{e}{-07}$ & $2.246818$ & $8.13787008\mathrm{e}{-07}$ & $2.195915$ & $1.71965248\mathrm{e}{-06}$ & $2.094686$ \\
			$2560$ & $1.16405748\mathrm{e}{-07}$ & $2.248883$ & $1.77325024\mathrm{e}{-07}$ & $2.198255$ & $4.01836304\mathrm{e}{-07}$ & $2.097437$ \\
			\midrule
			\multicolumn{2}{c}{Reference order}
			& $2.25$
			& & $2.20$
			& & $2.10$ \\
			\bottomrule
		\end{tabular}
	\end{table}
	
	\section{Construction of the numerical scheme}
	\label{sec4}
	
	This section combines the temporal operator constructed in
	Section~\ref{sec3} with a fourth-order compact spatial approximation and
	hence derives a fully discrete scheme for problem
	\eqref{Equation:1.1}--\eqref{Equation:1.3}. The temporal
	discretization uses the nonuniform logarithmic mesh of
	Section~\ref{sec3.1}. For the spatial discretization, we restore the
	separate spatial variable \(x\) and introduce the uniform mesh
	\(x_i=ih\) for \(0\leq i\leq M\), where \(h=L/M\).
	
	To describe the discrete spatial structure, let \(V_h\) be the
	space of grid functions
	\(v=(v_0,\ldots,v_{M-1})^T\) extended periodically by
	\(v_{i+M}=v_i\) for \(i\in\mathbb Z\).
	For \(v\in V_h\) and \(0\le i\le M-1\), set
	\[
	\delta_x^+v_i:=\frac{v_{i+1}-v_i}{h},
	\quad
	\delta_x^2v_i:=
	\frac{v_{i+1}-2v_i+v_{i-1}}{h^2},
	\quad
	\mathcal Av_i:=
	v_i+\frac{h^2}{12}\delta_x^2v_i.
	\]
	Here \(\delta_x^+v_i\), \(\delta_x^2v_i\),
	\(\mathcal Av_i\), and \(\mathcal A^2v_i\)
	denote the \(i\)th components of the corresponding
	grid functions.
	For \(v,w\in V_h\), define
	\((v,w)_h:=h\sum_{i=0}^{M-1}v_iw_i\)
	and \(\|v\|_h^2:=(v,v)_h\).
	For a function \(f=f(x,t)\) used at the time level \(t_n\), we write
	\(f^n=(f(x_i,t_n))_{i=0}^{M-1}\) for the vector of samples
	whenever it is defined. In particular,
	\(u_i^n=u(x_i,t_n)\) and \(u^n=(u_i^n)\). For example,
	\(\mathcal A u_{xx}(x_i,t_n)\) and \(\mathcal A^2u_{xxxx}(x_i,t_n)\)
	denote the \(i\)th components of \(\mathcal A(u_{xx})^n\) and
	\(\mathcal A^2(u_{xxxx})^n\), respectively.
	
	On the periodic discrete Fourier modes, \(\delta_x^2\) has eigenvalues
	\(-4h^{-2}\sin^2(\pi j/M)\). Consequently, \(\mathcal A\) is
	diagonal in the same basis and has eigenvalues
	\(1-\frac13\sin^2(\pi j/M)\in[2/3,1]\) for \(0\le j<M\).
	Thus \(\mathcal A\) is positive definite and invertible on \(V_h\).
	We write \(\mathcal A^{-1/2}\) for its positive self-adjoint inverse
	square root, defined by the reciprocal square roots of its
	eigenvalues. It follows that \(\|\mathcal A v\|_h\le\|v\|_h\) and
	\(\|\mathcal A^{-2}v\|_h\le(9/4)\|v\|_h\) for \(v\in V_h\).
	
	Next, we recall the compact difference identities that
	replace the second and fourth spatial derivatives on the
	periodic grid. The first identity is the standard
	three-point compact approximation of the second derivative.

	\begin{lemma}\cite{QiaoLiuCheng2020}\label{Lemma:4.1}
		Suppose that \(u(\cdot,t_n)\) has an \(L\)-periodic
		\(C^6\) extension to \(\mathbb R\).
		Applying the three-point identity
		to this extension gives
		\begin{equation}\label{Equation:4.1}
			\mathcal A u_{xx}(x_i,t_n)
			=
			\delta_x^2u(x_i,t_n)+O(h^4),
			\quad 0\le i\le M-1.
		\end{equation}
	\end{lemma}
	
	 To extend the representation in \eqref{Equation:4.1} to
	the fourth-order term and to the averaged second derivative, we
	apply the averaging operator twice. The next lemma records the
	resulting identities together with their discrete \(L^2\) forms,
	which are needed for the spatial consistency estimates below.

	\begin{lemma}\label{Lemma:4.2}
		If \(u(\cdot,t_n)\) is \(L\)-periodic and
		belongs to \(C^8(\mathbb R)\), then
		\begin{align}
			&\mathcal A^2u_{xxxx}(x_i,t_n)
			=
			\delta_x^2\bigl(\delta_x^2u(x_i,t_n)\bigr)
			+O(h^4),
			\label{Equation:4.2}\\
			&\mathcal A^2u_{xx}(x_i,t_n)
			=
			\mathcal A\delta_x^2u(x_i,t_n)
			+O(h^4).
			\label{Equation:4.3}
		\end{align}
	\end{lemma}
	
	\begin{proof}
		
		Fix \(t_n\) and write \(f=u(\cdot,t_n)\).
		Applying the centered second difference twice gives the five-point formula
		\[
		\left(\delta_x^2\delta_x^2 f\right)_i
		=
		\frac{f(x_{i-2})-4f(x_{i-1})+6f(x_i)
			-4f(x_{i+1})+f(x_{i+2})}{h^4}.
		\]
		Since \(f\in C^8(\mathbb R)\), Taylor expansion about \(x_i\) gives
		\[
		f(x_i+s)+f(x_i-s)
		=
		2f(x_i)+s^2f''(x_i)
		+\frac{s^4}{12}f^{(4)}(x_i)
		+\frac{s^6}{360}f^{(6)}(x_i)
		+O(s^8).
		\]
		Substituting the expansions for \(s=h\) and \(s=2h\) into the
		five-point formula cancels the constant and second derivative terms.
		Thus
		\[
		\left(\delta_x^2\delta_x^2 f\right)_i
		=
		f^{(4)}(x_i)+\frac{h^2}{6}f^{(6)}(x_i)+O(h^4).
		\]
		Applying \(\mathcal A=I+\frac{h^2}{12}\delta_x^2\) twice to
		\(f^{(4)}\) yields
		\[
		\begin{aligned}
			\left(\mathcal A^2 f^{(4)}\right)_i
			=\frac{1}{144}\bigl[
			f^{(4)}(x_{i-2})+20f^{(4)}(x_{i-1})
			+102f^{(4)}(x_i)
			{}+20f^{(4)}(x_{i+1})+f^{(4)}(x_{i+2})
			\bigr].
		\end{aligned}
		\]
		By Taylor's theorem applied to \(f^{(4)}\) about \(x_i\), we obtain
		\(f^{(4)}(x_i+s)+f^{(4)}(x_i-s)
		=2f^{(4)}(x_i)+s^2f^{(6)}(x_i)+O(s^4)\).
		Consequently,
		\[
		\begin{aligned}
			\left(\mathcal A^2 f^{(4)}\right)_i
			&=
			\frac{102+2\cdot20+2}{144}f^{(4)}(x_i)
			+\frac{20+2^2}{144}h^2f^{(6)}(x_i)
			+O(h^4)=
			f^{(4)}(x_i)+\frac{h^2}{6}f^{(6)}(x_i)+O(h^4).
		\end{aligned}
		\]
		Subtracting the two expansions proves \eqref{Equation:4.2}.
		
		The second identity follows from the sign-preserving property of
		the averaging operator. Let \(r_i=(\mathcal A f''-\delta_x^2f)_i\).
		By \eqref{Equation:4.1}, \(\max_i|r_i|\le Ch^4\).
		The weights of \(\mathcal A\) are nonnegative and sum to one, hence
		\[
		\left|\left(\mathcal A^2 f''
		-\mathcal A\delta_x^2 f\right)_i\right|
		=
		\left|\left(\mathcal A r\right)_i\right|
		\le \max_j |r_j|
		\le Ch^4 .
		\]
		This proves \eqref{Equation:4.3}.
		
		To derive the discrete \(L^2\) estimates, first assume that \(f\) is
		smooth and extend it periodically.
		Let \(P_i\) be the Taylor polynomial of \(f\) about \(x_i\),
		given by
		\[
		P_i(x_i+s)=\sum_{k=0}^{7}\frac{f^{(k)}(x_i)}{k!}s^k,
		\quad s=x-x_i.
		\]
		Set \(I_i=(x_i-2h,x_i+2h)\).
		For \(|s|\le 2h\), Taylor's formula with integral remainder gives
		\[
		\begin{aligned}
			f(x_i+s)-P_i(x_i+s)
			=\frac{1}{7!}\int_0^s
			(s-\xi)^7 f^{(8)}(x_i+\xi)\,\mathrm{d}\xi,\quad
			f^{(4)}(x_i+s)-P_i^{(4)}(x_i+s)
			=\frac{1}{3!}\int_0^s
			(s-\xi)^3 f^{(8)}(x_i+\xi)\,\mathrm{d}\xi.
		\end{aligned}
		\]
		By the Cauchy--Schwarz inequality,
		\[
		\begin{aligned}
			|f(x_i+s)-P_i(x_i+s)|
			\le C|s|^{15/2}\|f^{(8)}\|_{L^2(I_i)},\quad
			|f^{(4)}(x_i+s)-P_i^{(4)}(x_i+s)|
			\le C|s|^{7/2}\|f^{(8)}\|_{L^2(I_i)}.
		\end{aligned}
		\]
		The polynomial contributions cancel because
		\[
		(\mathcal A^2 P_i^{(4)})(x_i)
		=(\delta_x^2\delta_x^2 P_i)(x_i)
		=P_i^{(4)}(x_i)+\frac{h^2}{6}P_i^{(6)}(x_i).
		\]
		The coefficients of \(\mathcal A^2\) are bounded independently
		of \(h\), while those of \(\delta_x^2\delta_x^2\) are bounded
		by \(Ch^{-4}\). Hence
		\[
		\begin{aligned}
			\left|
			\left(
			\mathcal A^2(u_{xxxx})^n
			-\delta_x^2(\delta_x^2u^n)
			\right)_i
			\right|
			\le C\left(h^{7/2}+h^{-4}h^{15/2}\right)
			\|f^{(8)}\|_{L^2(I_i)}
			\le Ch^{7/2}\|f^{(8)}\|_{L^2(I_i)}.
		\end{aligned}
		\]
		Since the intervals \(I_i\) have bounded overlap on the periodic
		domain, summation over the spatial grid gives
		\[
		\begin{aligned}
			\left\|
			\mathcal A^2(u_{xxxx})^n-\delta_x^2(\delta_x^2u^n)
			\right\|_h^2
			\le Ch^8\sum_i\|f^{(8)}\|_{L^2(I_i)}^2
			\le Ch^8\|f^{(8)}\|_{L^2(\Omega)}^2.
		\end{aligned}
		\]
		
		Returning to \eqref{Equation:4.3}, Taylor's formula in
		\eqref{Equation:4.1} yields
		\[
		\max_i\left|
		\left(\mathcal A(u_{xx})^n-\delta_x^2u^n\right)_i
		\right|
		\le Ch^4\|f^{(6)}\|_{L^\infty(\Omega)}.
		\]
		Using \(\|\mathcal Av\|_h\leq\|v\|_h\) and the
		one-dimensional Sobolev embedding
		\(H^2(\Omega)\hookrightarrow L^\infty(\Omega)\),
		we obtain
		\[
		\begin{aligned}
			\left\|\mathcal A^2(u_{xx})^n-\mathcal A\delta_x^2u^n\right\|_h
			\le \left\|\mathcal A(u_{xx})^n-\delta_x^2u^n\right\|_h
			\le Ch^4\|f^{(6)}\|_{L^\infty(\Omega)}
			\le Ch^4\|f\|_{H^8(\Omega)}.
		\end{aligned}
		\]
	\end{proof}
	
	Equipped with the compact identities of
	Lemma~\ref{Lemma:4.2}, we apply \(\mathcal A^2\) to
	\eqref{Equation:1.1} and obtain
	\begin{equation*}
		\left\|
		\begin{aligned}
			\mathcal A^2\bigl({}_{\mathrm{CH}}D_{a,t}^{\alpha}u\bigr)^n
			+\gamma\delta_x^2\bigl(\delta_x^2u^n\bigr)
			-\mathcal A\delta_x^2u^n
			-\mathcal A^2u^n+\mathcal A^2\bigl((u^n)^3\bigr)
		\end{aligned}
		\right\|_h
		\le Ch^4\|u(\cdot,t_n)\|_{H^8(\Omega)}.
	\end{equation*}
	By \eqref{Equation:2.5}, the right-hand side is bounded
	by \(Ch^4\) uniformly in \(n\).
	
	To pass from the exact solution to its numerical approximation, let
	\(U_i^n\) be the approximation to \(u(x_i,t_n)\). For the temporal
	fractional derivative, we use the discrete convolution formula
	\eqref{Equation:3.9}, which reads
	\begin{equation}\label{Equation:4.4}
		{}_{\mathrm{CH}}D_{a,\tau}^{\alpha}U_i^n
		=
		\sum_{k=1}^{n}A_{n-k}^{(n)}\nabla_\tau U_i^k,
		\quad
		\nabla_\tau U_i^k:=U_i^k-U_i^{k-1},
		\quad 1\le n\le N.
	\end{equation}
	Since \(\mathcal A\) is independent of time, it commutes with the temporal
	discrete convolution operator. Hence
	\(\mathcal A^2\,{}_{\mathrm{CH}}D_{a,\tau}^{\alpha}U_i^n
	=\sum_{k=1}^{n}A_{n-k}^{(n)}
	\mathcal A^2\nabla_\tau U_i^k\) for \(1\le n\le N\).
	
	The fully discrete compact difference scheme is defined as follows. For
	\(1\le n\le N\), the numerical solution \(U^n\in V_h\) satisfies, for
	\(0\le i\le M-1\),
	\begin{equation}\label{Equation:4.5}
		\mathcal A^2\,{}_{\mathrm{CH}}D_{a,\tau}^{\alpha}U_i^n
		+\gamma\delta_x^2(\delta_x^2U_i^n)
		-\mathcal A\delta_x^2U_i^n
		-\mathcal A^2U_i^n
		+\mathcal A^2(U_i^n)^3
		=0.
	\end{equation}
	Here \(\mathcal A^2(U_i^n)^3\) means that \(\mathcal A^2\) is applied to the
	grid function with entries \((U_i^n)^3\). The initial value and periodic boundary
	condition are given by
	\begin{equation}\label{Equation:4.6}
		U_i^0=u_0(x_i),\quad 0\le i\le M-1;
		\quad
		U_{i+M}^n=U_i^n,\quad i\in\mathbb Z,\quad 0\le n\le N.
	\end{equation}
	For \(0\leq i\leq M-1\) and \(1\leq n\leq N\),
	substituting \eqref{Equation:4.4} into
	\eqref{Equation:4.5} gives
	\begin{equation}\label{Equation:4.7}
		\sum_{k=1}^{n}A_{n-k}^{(n)}
		\mathcal A^2\nabla_\tau U_i^k
		+\gamma\delta_x^2(\delta_x^2U_i^n)
		-\mathcal A\delta_x^2U_i^n
		-\mathcal A^2U_i^n
		+\mathcal A^2(U_i^n)^3
		=0.
	\end{equation}
	
	To separate the current unknown from the known
	history terms, we define
	\[
	H_i^n:=-A_0^{(n)}U_i^{n-1}
	+\sum_{k=1}^{n-1}A_{n-k}^{(n)}
	\nabla_\tau U_i^k,
	\quad 1\leq n\leq N,
	\]
	where the sum is understood to be zero for \(n=1\).
	It follows from \eqref{Equation:4.4} that
	\({}_{\mathrm{CH}}D_{a,\tau}^{\alpha}U_i^n
	=A_0^{(n)}U_i^n+H_i^n\).
	Substituting this identity into
	\eqref{Equation:4.5} gives, for
	\(0\leq i\leq M-1\) and \(1\leq n\leq N\),
	\begin{equation}\label{Equation:4.8}
		A_0^{(n)}\mathcal A^2U_i^n
		+\gamma\delta_x^2(\delta_x^2U_i^n)
		-\mathcal A\delta_x^2U_i^n
		-\mathcal A^2U_i^n
		+\mathcal A^2(U_i^n)^3
		=
		-\mathcal A^2H_i^n.
	\end{equation}
	Equation \eqref{Equation:4.8} separates the unknown at the current
	time level from the known history and will serve as the working
	form of the scheme in Section~\ref{sec5}.
	
	\section{Theoretical analysis of the numerical scheme}
	\label{sec5}
	
	This section analyzes the fully discrete scheme from three
	interrelated perspectives. It first establishes unique solvability
	at every time level, then derives modified energy stability from a
	discrete gradient structure, and finally obtains the global error
	estimate through weighted coercivity. This arrangement follows the
	logical dependence of the arguments and allows each estimate to be
	used where it is most natural.
	
	\subsection{Unique solvability}
	
	To establish unique solvability of the fully discrete scheme,
	consider first the periodic second difference operator, which satisfies
	\((\delta_x^2v,w)_h=(v,\delta_x^2w)_h\) and
	\(-(\delta_x^2v,v)_h\ge0\) for \(v,w\in V_h\).
	Since \(\mathcal A\) is a polynomial in \(\delta_x^2\), it is
	self-adjoint and commutes with \(\delta_x^2\).
	By the Fourier representation in Section~\ref{sec4},
	\((\mathcal A v,v)_h\ge \frac23\|v\|_h^2\) for every \(v\in V_h\).
	Thus \(\mathcal A\) is positive definite, and its inverse powers
	\(\mathcal A^{-1}\) and \(\mathcal A^{-2}\) are well defined
	and commute with \(\delta_x^2\).
	
	The next ingredient is a fixed-point principle that supplies
	existence for the nonlinear equation at each time level. It reduces
	existence to a sign condition on a sphere in a finite-dimensional
	Hilbert space.

	\begin{lemma}[\cite{LiuLu2024}]
		\label{Lemma:5.1}
		Let \(H\) be a finite-dimensional real Hilbert space
		with inner product \((\cdot,\cdot)\) and induced norm
		\(\|\cdot\|\). Suppose that \(\mathcal F:H\to H\)
		is continuous and that, for some \(\kappa_0>0\),
		\((\mathcal F(v),v)>0\) whenever \(\|v\|=\kappa_0\).
		Then there exists \(v^*\in H\) such that
		\(\mathcal F(v^*)=0\) and \(\|v^*\|\leq\kappa_0\).
	\end{lemma}
	
	This existence tool now allows us to examine the coefficient that
	multiplies the current-time unknown. The following lemma identifies
	a step-size condition that makes this coefficient at least one at
	every level.

	\begin{lemma}\label{Lemma:5.2}
		Let \(A_0^{(n)}\) be the current-level convolution coefficient
		defined in \eqref{Equation:3.10} and \eqref{Equation:3.11}. If
		\(\tau_N\le \Gamma(2-\alpha)^{-1/\alpha}\),
		then \(A_0^{(n)}\ge1\) for \(1\le n\le N\).
	\end{lemma}

	\begin{proof}
		For \(n=1\), the \(L1\) formula gives
		\(A_0^{(1)}=1/[\Gamma(2-\alpha)\tau_1^\alpha]\).
		Since \(\tau_1\leq\tau_N\), the assumed step-size
		condition implies \(A_0^{(1)}\geq1\).
		For \(2\leq n\leq N\), the definition of the
		convolution kernels gives
		\(A_0^{(n)}=(c_{n-1}^{(n)}+c_n^{(n)})/\Gamma(1-\alpha)\).
		Using the explicit expressions for \(c_{n-1}^{(n)}\)
		and \(c_n^{(n)}\) in \eqref{Equation:3.6}
		and \eqref{Equation:3.7}, we obtain
		\[
		A_0^{(n)}
		=
		\frac{2\tau_n+\alpha\tau_{n-1}}
		{(2-\alpha)\Gamma(2-\alpha)\tau_n(\tau_{n-1}+\tau_n)^\alpha}.
		\]
		Since the present mesh satisfies \(0<\tau_{n-1}\le\tau_n\) and
		\(0<\alpha<1\), the concavity of \(x^\alpha\) gives
		\[
		(\tau_{n-1}+\tau_n)^\alpha
		=
		\tau_n^\alpha
		\left(1+\frac{\tau_{n-1}}{\tau_n}\right)^\alpha
		\le
		\tau_n^\alpha
		\left(1+\alpha\frac{\tau_{n-1}}{\tau_n}\right).
		\]
		Thus
		\((\tau_{n-1}+\tau_n)^\alpha
		\le\tau_n^\alpha+\alpha\tau_{n-1}\tau_n^{\alpha-1}\).
		For \(2\le n\le N\), multiplying the preceding inequality by
		\((2-\alpha)\tau_n^{1-\alpha}\) gives
		\((2-\alpha)\tau_n^{1-\alpha}(\tau_{n-1}+\tau_n)^\alpha
		\le(2-\alpha)(\tau_n+\alpha\tau_{n-1})
		\le2\tau_n+\alpha\tau_{n-1}\).
		The second inequality follows from
		\(\alpha[\tau_n-(1-\alpha)\tau_{n-1}]\ge0\), since
		\(\tau_{n-1}\le\tau_n\).
		
		Together with the \(L1\) formula at the first
		time level, this estimate gives
		\(A_0^{(n)}\geq1/[\Gamma(2-\alpha)\tau_n^\alpha]\)
		for \(1\leq n\leq N\), with equality in this lower-bound formula
		for \(n=1\).
		Since \(\tau_N\) is the largest logarithmic time step, a sufficient condition
		for \(A_0^{(n)}\ge1\) for all \(1\le n\le N\) is
		\(\tau_N=3(2N+1)^2\log(T/a)/[N(4N^2+12N+11)]
		\le\Gamma(2-\alpha)^{-1/\alpha}\).
	\end{proof}
	
	The coefficient bounds in Lemma~\ref{Lemma:5.2} make the
	leading linear part of the discrete nonlinear system
	uniformly coercive. Combining this structure with the
	fixed-point principle of Lemma~\ref{Lemma:5.1} yields the
	following unique-solvability result. Since \(\tau_N=O(N^{-1})\),
	the required step-size condition is satisfied for all sufficiently
	large \(N\).

	\begin{theorem}\label{Theorem:5.3}
		Assume that the temporal mesh satisfies the sufficient condition in
		Lemma~\ref{Lemma:5.2}.
		Then, for the given initial value \(U^0\in V_h\), the fully discrete scheme
		\eqref{Equation:4.8} admits a unique solution \(U^n\in V_h\) at each time level
		\(1\le n\le N\).
	\end{theorem}
	
	\begin{proof}
		Fix \(1\le n\le N\) and suppose that \(U^0,\ldots,U^{n-1}\)
		have been determined. Then the history term
		\(H^n=-A_0^{(n)}U^{n-1}
		+\sum_{k=1}^{n-1}A_{n-k}^{(n)}\nabla_\tau U^k\) is known.
		Define \(\mathcal G_n\) on \(V_h\) by
		\[
		\mathcal G_n\left(v\right)
		=\left(A_0^{(n)}-1\right)v
		+\gamma\mathcal A^{-2}\delta_x^2\left(\delta_x^2v\right)
		-\mathcal A^{-1}\delta_x^2v+v^3+H^n.
		\]
		Here \(\left(v^3\right)_i=v_i^3\) for \(0\le i\le M-1\).
		Applying the invertible operator \(\mathcal A^{-2}\) to
		\eqref{Equation:4.8} at level \(n\) gives the equivalent equation
		\(\mathcal G_n\left(U^n\right)=0\).
		
		As noted above, \(\delta_x^2\) is self-adjoint and satisfies
		\(-\left(\delta_x^2v,v\right)_h\ge0\) for all \(v\in V_h\).
		The spectral definition of \(\mathcal A^{-1/2}\) makes it commute
		with \(\delta_x^2\). Thus
		\[
		\begin{aligned}
			\left(\mathcal A^{-2}\delta_x^2\left(\delta_x^2v\right),v\right)_h
			=\left\|\mathcal A^{-1}\delta_x^2v\right\|_h^2\ge0,\quad
			-\left(\mathcal A^{-1}\delta_x^2v,v\right)_h
			=-\left(\delta_x^2\mathcal A^{-1/2}v,
			\mathcal A^{-1/2}v\right)_h\ge0.
		\end{aligned}
		\]
		
		To apply Lemma~\ref{Lemma:5.1}, it suffices to show that
		\(\left(\mathcal G_n\left(v\right),v\right)_h\) is positive on a
		sphere of sufficiently large radius. The Cauchy--Schwarz inequality
		gives \(\left\|v\right\|_h^4\le Lh\sum_{i=0}^{M-1}v_i^4\), where
		\(L=Mh\). Using this estimate, the nonnegativity of the spatial
		terms, and \(A_0^{(n)}\ge1\) from Lemma~\ref{Lemma:5.2}, one obtains
		\begin{equation*}
			\left(\mathcal G_n\left(v\right),v\right)_h
			\ge h\sum_{i=0}^{M-1}v_i^4+\left(H^n,v\right)_h
			\ge L^{-1}\left\|v\right\|_h^4
			-\left\|H^n\right\|_h\left\|v\right\|_h.
		\end{equation*}
		For \(\left\|v\right\|_h=\kappa_0\) with
		\(\kappa_0>\left(L\left\|H^n\right\|_h\right)^{1/3}\), the last
		expression is strictly positive. Since \(\mathcal G_n\) is continuous,
		Lemma~\ref{Lemma:5.1} yields \(U^n\in V_h\) such that
		\(\mathcal G_n\left(U^n\right)=0\).
		
		For uniqueness, let \(U^n\) and \(\widetilde U^n\) be two solutions
		at level \(n\), and set \(W^n=U^n-\widetilde U^n\). The history term
		cancels upon subtraction. Since \(A_0^{(n)}\ge1\) and the spatial
		terms are nonnegative, the difference of the two equations gives
		\[
		0=\left(\mathcal G_n\left(U^n\right)
		-\mathcal G_n\left(\widetilde U^n\right),W^n\right)_h
		\ge
		\left(\left(U^n\right)^3-\left(\widetilde U^n\right)^3,
		W^n\right)_h.
		\]
		By the strict monotonicity of \(s\mapsto s^3\), the last inner
		product is positive whenever \(W^n\ne0\). The preceding inequality
		therefore forces \(W^n=0\), so \(U^n=\widetilde U^n\).
		
	\end{proof}

	With unique solvability established, we now analyze the energy structure of the temporal operator.

	\subsection{DGS estimate for the logarithmic L2 time operator}
	
	To derive a discrete gradient structure (DGS)
	estimate for the logarithmic \(L2\) operator, we
	first recall the corresponding result for the
	variable-step fractional backward differentiation
	formula of order two (FBDF2). We then show that
	the logarithmic time transformation allows this
	result to be applied to the present discretization.
	
	\begin{lemma}[{\cite[]{LiaoLiuZhao2025}}]
		\label{Lemma:5.4}
		Let \(\{v^k\}_{k=0}^N\) be a scalar sequence, and let
		\((\partial_\tau^\alpha v)^n\) denote the variable-step
		FBDF2 approximation of the Caputo derivative.
		For \(2\leq k\leq N\), let \(r_k=\tau_k/\tau_{k-1}\),
		and introduce an auxiliary ratio \(r_{N+1}\) for the
		estimate at the final time level.
		Assume that \(R_*\leq r_k<r_*(\alpha)\)
		for \(2\leq k\leq N+1\), where
		\(R_*\approx0.3960\) and \(r_*(\alpha)\geq4.660\)
		for \(0<\alpha<1\).
		Then there exists a nonnegative memory functional
		\(\mathcal G\) such that
		\begin{equation*}
			\nabla_\tau v^n(\partial_\tau^\alpha v)^n
			\ge
			\mathcal G[\nabla_\tau v^n]
			-
			\mathcal G[\nabla_\tau v^{n-1}]
			+
			\frac{g(r_n,r_{n+1},\alpha)}
			{2\Gamma(3-\alpha)\tau_n^\alpha}
			|\nabla_\tau v^n|^2,
			\quad 2\leq n\leq N,
		\end{equation*}
		where
		\begin{equation*}
			g(x,y,\alpha)
			:=
			\frac{2+2(1+\alpha)x-\alpha x^{2-\alpha/2}}{1+x}
			-
			\frac{\alpha y^{2-\alpha/2}}{1+y}.
		\end{equation*}
		
	\end{lemma}

	The scalar DGS estimate can now be transferred to the original
	logarithmic \(L2\) operator on the periodic spatial grid. The next
	lemma establishes the corresponding vector-valued energy inequality
	and thereby links the time discretization to the modified energy
	used in the stability proof.

	\begin{lemma}
		\label{Lemma:5.5}
		Let
		\[
		(L_\tau^\alpha v)^n
		:=
		\left({}^{CH}D_{a,\tau}^{\alpha}v\right)^n
		=
		\sum_{k=1}^{n}A_{n-k}^{(n)}\nabla_\tau v^k,
		\quad
		\nabla_\tau v^k:=v^k-v^{k-1}.
		\]
		Under the present logarithmic time mesh, for any grid function sequence
		\(\{v^n\}_{n=0}^{N}\subset V_h\), there exists a nonnegative memory
		functional \(\mathcal G_h\) such that
		\begin{equation}\label{Equation:5.1}
			\bigl((L_\tau^\alpha v)^n,\nabla_\tau v^n\bigr)_h
			\ge
			\mathcal G_h[\nabla_\tau v^n]
			-
			\mathcal G_h[\nabla_\tau v^{n-1}]
			+
			\frac{g(r_n,r_{n+1},\alpha)}
			{2\Gamma(3-\alpha)\tau_n^\alpha}
			\|\nabla_\tau v^n\|_h^2,
			\quad 2\leq n\leq N.
		\end{equation}
	\end{lemma}
	
	\begin{proof}
		Introduce the logarithmic variable \(\xi=\log(t/a)\)
		and set \(\xi_n=\log(t_n/a)\), so that
		\(\tau_n=\xi_n-\xi_{n-1}=\log(t_n/t_{n-1})\).
		For a scalar function \(v\), define
		\(\widetilde v(\xi)=v(ae^\xi)\), with
		\(\widetilde v(\xi_n)=v(t_n)=v^n\).
		By Lemma~\ref{Lemma:2.1}, the Caputo--Hadamard
		derivative is transformed into the Caputo derivative
		with respect to \(\xi\).
		
		Under this transformation, the quadratic interpolant
		in Section~\ref{sec3.2} becomes the standard quadratic
		interpolant through \(\xi_{j-1},\xi_j,\xi_{j+1}\),
		with the same interpolant through
		\(\xi_{n-2},\xi_{n-1},\xi_n\) used on the last
		two intervals.
		Since the substitution \(\eta=\log(s/a)\) gives
		\(\mathrm{d}s/s=\mathrm{d}\eta\) and \(\log(t_n/s)=\xi_n-\eta\),
		the resulting quadrature coincides with the
		variable-step FBDF2 formula in
		\cite{LiaoLiuZhao2025} for \(2\leq n\leq N\).
		Consequently,
		\begin{equation}\label{Equation:5.2}
			(L_\tau^\alpha v)^n
			=
			(\partial_\tau^\alpha\widetilde v)^n,
			\quad 2\leq n\leq N.
		\end{equation}
		
		Next, we verify the step-ratio condition in
	Lemma~\ref{Lemma:5.4}.
		The logarithmic mesh defined in Section~\ref{sec3.1} gives
		\(r_k=\tau_k/\tau_{k-1}
		=\left((2k+1)/(2k-1)\right)^2\) for \(2\le k\le N\).
		For the DGS estimate and the memory functional at
		the final time level, we set
		\(r_{N+1}=((2N+3)/(2N+1))^2\).
		The extended sequence \(\{r_k\}_{k=2}^{N+1}\)
		is decreasing and satisfies \(1<r_k\leq25/9\).
		Since \(R_*\approx0.3960\) and
		\(r_*(\alpha)\geq4.660\) for \(0<\alpha<1\),
		we have
		\(R_*<1<r_k\le25/9<4.660\le r_*(\alpha)\)
		for \(2\le k\le N+1\).
		Thus Lemma~\ref{Lemma:5.4} applies to
		\eqref{Equation:5.2}. For each fixed spatial component \(v_i^n\),
		the scalar inequality gives
		\(\nabla_\tau v_i^n(L_\tau^\alpha v_i)^n
		\ge\mathcal G[\nabla_\tau v_i^n]
		-\mathcal G[\nabla_\tau v_i^{n-1}]
		+g(r_n,r_{n+1},\alpha)|\nabla_\tau v_i^n|^2/
		[2\Gamma(3-\alpha)\tau_n^\alpha]\).
		Multiplying by \(h\), summing over \(i\), and setting
		\(\mathcal G_h[\nabla_\tau v^n]
		:=h\sum_{i=0}^{M-1}\mathcal G[\nabla_\tau v_i^n]\)
		therefore yields \eqref{Equation:5.1}. The functional
		\(\mathcal G_h\) is nonnegative as a positive weighted sum of
		nonnegative scalar functionals.
	\end{proof}
	
	To make the memory contribution fully explicit for the
	construction and numerical evaluation of the modified discrete
	energy, we use the auxiliary kernels from the variable-step FBDF2
	splitting in \cite{LiaoLiuZhao2025}. Applying the scalar
	representation of Lemma~\ref{Lemma:5.4} to each spatial component and
	summing as in the proof of Lemma~\ref{Lemma:5.5} gives the following
	explicit form of the grid functional introduced there. On the
	logarithmic time mesh, the
	first level uses
	\(\mathbb A_0^{(1)}=\frac{2(1-\alpha)}{2-\alpha}A_0^{(1)}\).
	For \(0<\alpha<1\), this first-level value is strictly positive and
	corresponds to the reduced admissible kernel used in the modified
	FBDF2 splitting. For all later levels the auxiliary kernels coincide
	with those of the standard splitting.
	For \(2\le n\le N\),
	\[
	\mathbb A_0^{(n)}
	=2\left(
	\frac{1-\alpha}{\Gamma(3-\alpha)\tau_n^\alpha}
	+\frac{c_{n-1}^{(n)}}{\Gamma(1-\alpha)}
	\right),
	\quad
	\mathbb A_1^{(n)}
	=A_1^{(n)}+\frac{a_n^{(n)}}{\Gamma(1-\alpha)}.
	\]
	The remaining coefficients satisfy
	\(\mathbb A_k^{(n)}=A_k^{(n)}\) for \(2\le k\le n-1\).
	
	In terms of these auxiliary coefficients, the discrete memory
	functional takes the form
	\[
	\mathcal G_h[\nabla_\tau v^n]
	=
	\frac{\alpha r_{n+1}^{2-\alpha/2}}
	{2(1+r_{n+1})\Gamma(3-\alpha)\tau_n^\alpha}
	\|\nabla_\tau v^n\|_h^2
	+
	\frac12\sum_{j=1}^{n-1}
	\left(\mathbb A_{n-j-1}^{(n)}-\mathbb A_{n-j}^{(n)}\right)
	\left\|\sum_{\ell=j+1}^{n}\nabla_\tau v^\ell\right\|_h^2
	+
	\frac12\mathbb A_{n-1}^{(n)}
	\left\|\sum_{\ell=1}^{n}\nabla_\tau v^\ell\right\|_h^2 .
	\]
	At \(n=1\), the sum over \(j\) is empty, and the last term uses
	\(\mathbb A_0^{(1)}\). These formulas supply the computable
	form of the memory contribution and coincide with the functional
	\(\mathcal G_h[\nabla_\tau v^n]=h\sum_{i=0}^{M-1}
	\mathcal G[\nabla_\tau v_i^n]\) defined in the proof of
	Lemma~\ref{Lemma:5.5}. The scalar functional \(\mathcal G\) is
	obtained from the same formula by omitting the sum over \(i\) and
	replacing the norms by absolute values. With this representation in
	hand, we turn to the modified-energy stability of the fully
	discrete scheme.

	\subsection{Stability}
	
	In this subsection, we prove the modified energy stability of the fully
	discrete scheme. Before giving the main stability theorem, we first present
	several auxiliary estimates for the spatial terms and the nonlinear potential
	term. These estimates will be used to transform the inner-product identity of
	the fully discrete scheme into a discrete energy inequality.

	Our first estimate concerns the fourth-order spatial
	operator. It shows that, after multiplication by the test
	function \(\nabla_\tau v^n\), this term produces a
	difference of nonnegative quadratic forms.

	\begin{lemma}
		\label{Lemma:5.6}
		For any grid function sequence \(\{v^n\}\subset V_h\), it holds that
		\begin{equation}\label{Equation:5.3}
			\gamma
			\bigl(
			\mathcal A^{-2}\delta_x^2(\delta_x^2v^n),
			\nabla_\tau v^n
			\bigr)_h
			\ge
			\frac{\gamma}{2}
			\left(
			\|\mathcal A^{-1}\delta_x^2v^n\|_h^2
			-
			\|\mathcal A^{-1}\delta_x^2v^{n-1}\|_h^2
			\right).
		\end{equation}
	\end{lemma}
	
	\begin{proof}
		Since \(\mathcal A\) and \(\delta_x^2\) are self-adjoint and commute under
		the periodic boundary condition, we have
		\[
		\begin{aligned}
			\bigl(
			\mathcal A^{-2}\delta_x^2(\delta_x^2v^n),
			\nabla_\tau v^n
			\bigr)_h
			=
			\bigl(
			\mathcal A^{-1}\delta_x^2v^n,
			\mathcal A^{-1}\delta_x^2\nabla_\tau v^n
			\bigr)_h .
		\end{aligned}
		\]
		Applying the elementary identity
		\[
		2(a,a-b)_h
		=\|a\|_h^2-\|b\|_h^2+\|a-b\|_h^2
		\geq\|a\|_h^2-\|b\|_h^2
		\]
		with \(a=\mathcal A^{-1}\delta_x^2v^n\) and
		\(b=\mathcal A^{-1}\delta_x^2v^{n-1}\),
		we obtain
		\[
		\bigl(
		\mathcal A^{-1}\delta_x^2v^n,
		\mathcal A^{-1}\delta_x^2\nabla_\tau v^n
		\bigr)_h
		\ge
		\frac12
		\left(
		\|\mathcal A^{-1}\delta_x^2v^n\|_h^2
		-
		\|\mathcal A^{-1}\delta_x^2v^{n-1}\|_h^2
		\right).
		\]
		Multiplying both sides by \(\gamma\) gives
		\eqref{Equation:5.3}.	
	\end{proof}

	Now that the fourth-order contribution is controlled, we treat the
	second-order spatial term in the same energy form. The next
	inequality shows that its contribution is also monotone with
	respect to the time increment.

	\begin{lemma}
		\label{Lemma:5.7}
		For any grid function sequence \(\{v^n\}\subset V_h\), it holds that
		\begin{equation}\label{Equation:5.4}
			-
			\bigl(
			\mathcal A^{-1}\delta_x^2v^n,
			\nabla_\tau v^n
			\bigr)_h
			\ge
			\frac12
			\left[
			\bigl(-\mathcal A^{-1}\delta_x^2v^n,v^n\bigr)_h
			-
			\bigl(-\mathcal A^{-1}\delta_x^2v^{n-1},v^{n-1}\bigr)_h
			\right].
		\end{equation}
	\end{lemma}
	
	\begin{proof}
		Set \(\mathcal B:=-\mathcal A^{-1}\delta_x^2\).
		Under the periodic boundary condition,
		\(\mathcal B\) is self-adjoint and nonnegative.
		Hence, for any \(a,b\in V_h\),
		\[
		\begin{aligned}
			2(\mathcal Ba,a-b)_h
			=(\mathcal Ba,a)_h-(\mathcal Bb,b)_h
			+(\mathcal B(a-b),a-b)_h
			\geq(\mathcal Ba,a)_h-(\mathcal Bb,b)_h.
		\end{aligned}
		\]
		Taking \(a=v^n\) and \(b=v^{n-1}\) and recalling
		the definition of \(\mathcal B\) yields
		\eqref{Equation:5.4}.
	\end{proof}

	The two spatial estimates provide the dissipative part of
	the energy identity. It remains to show that the nonlinear
	potential term admits a matching discrete energy
	description.

	\begin{lemma}
		\label{Lemma:5.8}
		Define the discrete potential energy by
		\(E_{\rm pot}(v):=h\sum_{i=0}^{M-1}
		(v_i^2-1)^2/4\).
		Then, for any grid function sequence \(\{v^n\}\subset V_h\), it holds that
		\begin{equation}\label{Equation:5.5}
			\bigl((v^n)^3-v^n,\nabla_\tau v^n\bigr)_h
			\ge
			E_{\rm pot}(v^n)-E_{\rm pot}(v^{n-1})
			-
			\frac12\|\nabla_\tau v^n\|_h^2 .
		\end{equation}
	\end{lemma}
	
	\begin{proof}
		For any real numbers \(a\) and \(b\), a direct calculation gives
		\[
		(a^3-a)(a-b)
		-
		\left[
		\frac14(a^2-1)^2
		-
		\frac14(b^2-1)^2
		\right]
		+
		\frac12(a-b)^2
		=
		\frac14(a-b)^2\left[2a^2+(a+b)^2\right]
		\ge0 .
		\]
		Therefore,
		\[
		(a^3-a)(a-b)
		\ge
		\frac14(a^2-1)^2
		-
		\frac14(b^2-1)^2
		-
		\frac12(a-b)^2 .
		\]
		Taking \(a=v_i^n\) and \(b=v_i^{n-1}\), multiplying by \(h\), and summing
		over all spatial grid points, we obtain
		\[
		\bigl((v^n)^3-v^n,v^n-v^{n-1}\bigr)_h
		\ge
		E_{\rm pot}(v^n)-E_{\rm pot}(v^{n-1})
		-
		\frac12\|v^n-v^{n-1}\|_h^2 .
		\]
		Since \(\nabla_\tau v^n=v^n-v^{n-1}\), this proves
		\eqref{Equation:5.5}.
	\end{proof}

	\begin{theorem}
		\label{Theorem:5.9}
		Let \(\{U^n\}_{n=0}^{N}\subset V_h\) be the solution of the fully discrete
		scheme
		\begin{equation}\label{Equation:5.6}
			\mathcal A^2(L_\tau^\alpha U)^n
			+
			\gamma\delta_x^2(\delta_x^2U^n)
			-
			\mathcal A\delta_x^2U^n
			-
			\mathcal A^2U^n
			+
			\mathcal A^2(U^n)^3
			=
			0.
		\end{equation}
		On the prescribed logarithmic time mesh, the DGS
		estimate in Lemma~\ref{Lemma:5.5} holds.
		We define the modified discrete energy by
		\begin{equation}\label{Equation:5.7}
			\mathcal E_h^n
			:=
			\mathcal G_h[\nabla_\tau U^n]
			+
			\frac{\gamma}{2}\|\mathcal A^{-1}\delta_x^2U^n\|_h^2
			+
			\frac12
			\bigl(-\mathcal A^{-1}\delta_x^2U^n,U^n\bigr)_h
			+
			E_{\rm pot}(U^n).
		\end{equation}
		At the initial level, we use the convention
		\(\mathcal E_h^0:=\frac{\gamma}{2}\|\mathcal A^{-1}\delta_x^2U^0\|_h^2
		+\frac12(-\mathcal A^{-1}\delta_x^2U^0,U^0)_h+E_{\rm pot}(U^0)\),
		with the memory contribution omitted.
		Then, for \(2\le n\le N\), the following modified energy
		estimate holds.
		\begin{equation*}
			\mathcal E_h^n
			+
			\left[
			\frac{g(r_n,r_{n+1},\alpha)}
			{2\Gamma(3-\alpha)\tau_n^\alpha}
			-
			\frac12
			\right]
			\|\nabla_\tau U^n\|_h^2
			\le
			\mathcal E_h^{n-1}.
		\end{equation*}
		Consequently, if the logarithmic time step satisfies
		\begin{equation}\label{Equation:5.8}
			\tau_n
			\le
			\sqrt[\alpha]{
				\frac{g(r_n,r_{n+1},\alpha)}
				{\Gamma(3-\alpha)}
			},
			\quad 2\le n\le N,
		\end{equation}
		then
		\(\mathcal E_h^n\le \mathcal E_h^{n-1}\)
		for \(2\le n\le N\).
	\end{theorem}

	\begin{proof}
		For \(2\le n\le N\), taking the discrete inner product of
		\eqref{Equation:5.6} with
		\(\mathcal A^{-2}\nabla_\tau U^n\) gives
		\[
		\begin{aligned}
			0={}
			\left(\left(L_\tau^\alpha U\right)^n,\nabla_\tau U^n\right)_h
			+\gamma\left(
			\mathcal A^{-2}\delta_x^2\left(\delta_x^2U^n\right),
			\nabla_\tau U^n
			\right)_h
			-\left(\mathcal A^{-1}\delta_x^2U^n,\nabla_\tau U^n\right)_h
			+\left(\left(U^n\right)^3-U^n,\nabla_\tau U^n\right)_h.
		\end{aligned}
		\]	
		By Lemmas~\ref{Lemma:5.5} and~\ref{Lemma:5.8}, the time and nonlinear terms in the inner-product identity are bounded below by the right-hand sides of \eqref{Equation:5.1} and \eqref{Equation:5.5}, respectively.	
	Combining the estimates in Lemmas~\ref{Lemma:5.6}
	and~\ref{Lemma:5.7} gives
		\[
		\left(
		\left(\gamma\mathcal A^{-2}\delta_x^2-\mathcal A^{-1}\right)
		\delta_x^2U^n,\nabla_\tau U^n
		\right)_h
		\ge \frac12\Bigl(
		\gamma\left\|\mathcal A^{-1}\delta_x^2U^n\right\|_h^2
		-\gamma\left\|\mathcal A^{-1}\delta_x^2U^{n-1}\right\|_h^2
		-\left(\mathcal A^{-1}\delta_x^2U^n,U^n\right)_h
		+\left(\mathcal A^{-1}\delta_x^2U^{n-1},U^{n-1}\right)_h
		\Bigr).
		\]
		Substituting these lower bounds into the inner product identity
		and collecting the energy differences according to
		\eqref{Equation:5.7} gives
		\[
		\mathcal E_h^n
		+\frac12\left[
		\frac{g\left(r_n,r_{n+1},\alpha\right)}
		{\Gamma\left(3-\alpha\right)\tau_n^\alpha}
		-1
		\right]\left\|\nabla_\tau U^n\right\|_h^2
		\le \mathcal E_h^{n-1}.
		\]
		
		Under the step-size condition \eqref{Equation:5.8},
		\(g\left(r_n,r_{n+1},\alpha\right)
		\ge \Gamma\left(3-\alpha\right)\tau_n^\alpha\).
		Thus the coefficient of \(\left\|\nabla_\tau U^n\right\|_h^2\)
		is nonnegative, and \(\mathcal E_h^n\le\mathcal E_h^{n-1}\)
		for \(2\le n\le N\).
	\end{proof}
	
	Theorem~\ref{Theorem:5.9} shows that, under the stated
	step-size condition, the modified discrete energy is
	nonincreasing from the second time level onward. This
	conclusion holds for every \(0<\alpha<1\), independently
	of the threshold \(\alpha_{\mathrm c}\) that enters the
	global error estimate. The modified-energy computation in
	Section~\ref{sec6} confirms this energetic guarantee numerically.

	\subsection{Convergence}
	\label{sec5.4}
	We first establish several properties of the original
	\(L2\) convolution kernels and estimate the errors
	at the first five time levels.
	We then construct positive complementary weights
	and use quantitative comparisons between adjacent
	weights to control the negative contributions arising
	from local kernel nonmonotonicity.
	Finally, weighted residual estimates and an absorption
	argument on successive logarithmic time intervals
	yield the global error bound.
	
	For the kernel estimates, we recall that the
	logarithmic mesh satisfies
	\(\tau_j=3(2j+1)^2\log(T/a)/[N(4N^2+12N+11)]\)
	and \(r_j=\tau_j/\tau_{j-1}=((2j+1)/(2j-1))^2\).
	Here the first formula holds for $1\le j\le N$,
	and the second for $2\le j\le N$.
	Thus the steps increase and the ratios decrease. Define
	\[
	L_{n-j}^{(n)}
	=\frac{1}{\Gamma(1-\alpha)\tau_j}
	\int_{t_{j-1}}^{t_j}
	\left(\log\frac{t_n}{s}\right)^{-\alpha}\frac{\mathrm{d}s}{s},
	\quad 1\le j\le n.
	\]
	For later comparisons, integration by parts in the original coefficient
	formulas gives
	\begin{equation}\label{Equation:5.9}
		A_{n-j}^{(n)}=L_{n-j}^{(n)}-P_j^{(n)}+Q_{j-1}^{(n)},
		\quad 1\le j\le n-2,
	\end{equation}
	where $Q_0^{(n)}=0$ and
	\begin{align*}
		P_j^{(n)}
		&=\frac{\alpha}{\Gamma(1-\alpha)\tau_j(\tau_j+\tau_{j+1})}
		\int_{t_{j-1}}^{t_j}
		\log\frac{s}{t_{j-1}}\log\frac{t_j}{s}
		\left(\log\frac{t_n}{s}\right)^{-\alpha-1}\frac{\mathrm{d}s}{s},\\
		Q_{j-1}^{(n)}
		&=\frac{\alpha}{\Gamma(1-\alpha)\tau_j(\tau_{j-1}+\tau_j)}
		\int_{t_{j-2}}^{t_{j-1}}
		\log\frac{s}{t_{j-2}}\log\frac{t_{j-1}}s
		\left(\log\frac{t_n}s\right)^{-\alpha-1}\frac{\mathrm{d}s}{s}.
	\end{align*}
	The first formula is defined for $1\le j\le n-1$, and the second for
	$2\le j\le n-1$. These correction terms are nonnegative and are distinct
	from the complementary weights $P_{m,n}$ introduced below.
	
	Using the decomposition \eqref{Equation:5.9}, we compare the
	original \(L2\) coefficients with the
	corresponding \(L1\)-type averages. The first comparison
	controls the historical kernels beyond the two most recent
	increments.

	\begin{lemma}\label{Lemma:5.10}
		For $n\ge3$ and $0<\alpha<1$, the original logarithmic L2 kernels satisfy
		\begin{equation}\label{Equation:5.10}
			\begin{aligned}
				\frac{25}{34}L_{n-1}^{(n)}
				< A_{n-1}^{(n)} < L_{n-1}^{(n)},\quad
				\frac{25}{34}L_{n-j}^{(n)}
				\le A_{n-j}^{(n)} \le \frac{9}{8}L_{n-j}^{(n)},
				\quad 2\le j\le n-2.
			\end{aligned}
		\end{equation}
	\end{lemma}
	\begin{proof}
		The coefficient $A_{n-1}^{(n)}$ is given by
		\[
		A_{n-1}^{(n)}
		=\frac1{\Gamma(1-\alpha)\tau_1(\tau_1+\tau_2)}
		\int_{t_0}^{t_1}(\log t_1+\log t_2-2\log s)
		\left(\log\frac{t_n}s\right)^{-\alpha}\frac{\mathrm{d}s}{s}.
		\]
		Its polynomial weight is positive and integrates to
		$\tau_1(\tau_1+\tau_2)$. Comparing the kernel values with those in
		$L_{n-1}^{(n)}$ therefore yields
		\[
		\frac{A_{n-1}^{(n)}}{L_{n-1}^{(n)}}
		\ge\left(\frac{\log(t_n/t_1)}{\log(t_n/t_0)}\right)^\alpha
		\ge\left(\frac{25}{34}\right)^\alpha>\frac{25}{34},
		\]
		where $\tau_1/\tau_2=9/25$ was used.
		The upper bound follows from \eqref{Equation:5.9} with $j=1$.
		
		For $2\le j\le n-2$, the elementary logarithmic integrals in the
		definitions of $P_j^{(n)}$ and $Q_{j-1}^{(n)}$ equal $\tau_j^3/6$
		and $\tau_{j-1}^3/6$, respectively.
		Since $\log(t_n/t_j)\ge2\tau_j$,
		$\log(t_n/t_{j-1})\le(3/2)\log(t_n/t_j)$, and the steps increase,
		\[
		0\le\frac{P_j^{(n)}}{L_{n-j}^{(n)}}
		\le\frac{\alpha}{24}\left(\frac32\right)^\alpha
		\le\frac1{16},\quad
		0\le\frac{Q_{j-1}^{(n)}}{L_{n-j}^{(n)}}
		\le\frac{\alpha}{12}\le\frac1{12}.
		\]
		Consequently,
		$(15/16)L_{n-j}^{(n)}\le A_{n-j}^{(n)}
		\le(13/12)L_{n-j}^{(n)}$, which implies \eqref{Equation:5.10}.
	\end{proof}
	
	Lemma~\ref{Lemma:5.10} controls the historical part of the
	convolution. At the current step and the immediately
	preceding step, the coefficients have a different structure
	and require separate formulas. These are the subject of the
	next lemma.

	\begin{lemma}\label{Lemma:5.11}
		Let $n\ge3$ and $0<\alpha<1$. Then
		\begin{align}
			&L_0^{(n)}=\frac1{\Gamma(2-\alpha)\tau_n^\alpha},\quad
			\frac{A_0^{(n)}}{L_0^{(n)}}
			=\left(\frac{r_n}{1+r_n}\right)^\alpha
			\frac{2r_n+\alpha}{r_n(2-\alpha)},\label{Equation:5.11}\\
			&\frac{A_1^{(n)}}{L_0^{(n)}}
			=\frac{c_{n-2}^{(n)}}{\Gamma(1-\alpha)L_0^{(n)}}
			+\left(\frac{r_n}{1+r_n}\right)^\alpha
			\frac{2(1-\alpha)-\alpha r_n}{2-\alpha},\label{Equation:5.12}\\
			&0\le
			\frac{c_{n-2}^{(n)}}{\Gamma(1-\alpha)L_0^{(n)}}
			\le\frac{\alpha(1-\alpha)}{12}
			\frac{r_n^\alpha}{(1+r_n)^{\alpha+1}}
			\le\frac{\alpha(1-\alpha)}{24}.\label{Equation:5.13}
		\end{align}
		In particular,
		\begin{equation}\label{Equation:5.14}
			L_0^{(n)}<A_0^{(n)}<\frac{123}{74}L_0^{(n)},\quad
			-\frac{2401}{1850}L_0^{(n)}
			<A_1^{(n)}<\frac{97}{96}L_0^{(n)}.
		\end{equation}
		The coefficient $A_1^{(n)}$ can be negative.
	\end{lemma}
	\begin{proof}
		The explicit original coefficients give
		\eqref{Equation:5.11}--\eqref{Equation:5.12}.
		Moreover, $c_{n-2}^{(n)}/\Gamma(1-\alpha)=Q_{n-2}^{(n)}$.
		Bounding its kernel by $(\tau_{n-1}+\tau_n)^{-\alpha-1}$ gives
		\[
		0\le c_{n-2}^{(n)}
		\le
		\frac{\alpha\tau_{n-2}^3}
		{6\tau_{n-1}(\tau_{n-2}+\tau_{n-1})
			(\tau_{n-1}+\tau_n)^{\alpha+1}}.
		\]
		Use $\tau_{n-2}^3/(\tau_{n-2}+\tau_{n-1})\le\tau_{n-1}^2/2$
		and $\Gamma(2-\alpha)=(1-\alpha)\Gamma(1-\alpha)$ to obtain
		\eqref{Equation:5.13}.
		
		Regarding the ratio
		\(A_0^{(n)}/L_0^{(n)}\) in \eqref{Equation:5.11}
		as a function of \(r=r_n\) and \(\alpha\),
		we obtain the logarithmic derivatives
		\[
		\frac{\alpha(\alpha+r-1)}{r(2r+\alpha)(1+r)}>0,\quad
		\log\frac r{1+r}+\frac1{2r+\alpha}+\frac1{2-\alpha}>0
		\]
	on $1\le r\le49/25$ and $0<\alpha<1$. The second expression
	exceeds $-\log2+25/123+1/2>0$.
		For each fixed \(r\), the diagonal ratio tends to \(1\) as
		\(\alpha\to0^+\). At \(r=49/25\), it tends to \(123/74\)
		as \(\alpha\to1^-\).
		
		Differentiating the second term on the right-hand
		side of \eqref{Equation:5.12} with respect to
		\(\alpha\) gives
		\[
		\left(\frac r{1+r}\right)^\alpha
		\left[
		\log\frac r{1+r}\frac{2(1-\alpha)-\alpha r}{2-\alpha}
		-\frac{2(1+r)}{(2-\alpha)^2}
		\right]<0.
		\]
		If the numerator $2(1-\alpha)-\alpha r$ is negative, this sign follows
		from $\log(1+1/r)<1/r$ and
	$[\alpha(2+r)-2](2-\alpha)\le r$. Otherwise it is immediate.
		For fixed \(r\), the non-correction term tends to \(1\) as
		\(\alpha\to0^+\) and to \(-r^2/(1+r)\) as \(\alpha\to1^-\).
		Since $r^2/(1+r)$ increases with $r$ and $r_n\le49/25$,
		\eqref{Equation:5.13} proves the remaining bounds in \eqref{Equation:5.14}.
		Finally, \eqref{Equation:5.13} and \eqref{Equation:5.12} give
		$A_1^{(n)}/L_0^{(n)}\to-r_n^2/(1+r_n)<0$ as $\alpha\to1^-$.
	\end{proof}
	
	The formulas of Lemma~\ref{Lemma:5.11} capture an important
	feature of the original \(L2\) method. The coefficient
	\(A_1^{(n)}\) can take negative values even though the
	current-level coefficient \(A_0^{(n)}\) remains positive.
	This sign pattern is handled naturally by the adjacent-level
	comparison of complementary weights established below. Indeed, combining
	\eqref{Equation:5.11}--\eqref{Equation:5.14} gives
	\(A_1^{(n)}/A_0^{(n)}
	\le r_n[2(1-\alpha)-\alpha r_n]/(2r_n+\alpha)
	+\alpha(1-\alpha)/24\).
	For example, taking \(\alpha=0.63\) and
	\(r_7=225/169\) gives
	\(A_1^{(7)}/A_0^{(7)}<-0.03\).
	The remaining historical coefficients, by contrast, are positive and
	strictly decreasing in the history index. Since this monotonicity
	and its quantitative rate are needed for the summation-by-parts
	argument below, the next lemma states both properties together.

	\begin{lemma}\label{Lemma:5.12}
		Let \(n\geq3\) and \(0<\alpha<1\). Then
		\(A_k^{(n)}>0\) for \(2\leq k\leq n-1\).
		Moreover, for \(n\geq4\),
		\begin{equation}\label{Equation:5.15}
			A_k^{(n)}-A_{k+1}^{(n)}
			\ge\frac34\bigl(L_k^{(n)}-L_{k+1}^{(n)}\bigr)>0,
			\quad 2\le k\le n-2.
		\end{equation}
	\end{lemma}
	\begin{proof}
		Set $j=n-k$, so $2\le j\le n-2$.
		By \eqref{Equation:5.9}, with $Q_0^{(n)}=0$,
		\begin{equation}\label{Equation:5.16}
			A_{n-j}^{(n)}-A_{n-j+1}^{(n)}
			\ge L_{n-j}^{(n)}-L_{n-j+1}^{(n)}
			-P_j^{(n)}-Q_{j-2}^{(n)}.
		\end{equation}
		The L1 difference is positive, and integration by parts gives
		\begin{align}
			\Gamma(1-\alpha)\bigl(L_{n-j}^{(n)}-L_{n-j+1}^{(n)}\bigr)
			={}\frac{\alpha}{\tau_j}
			\int_{t_{j-1}}^{t_j}\log\frac{t_j}s
			\left(\log\frac{t_n}s\right)^{-\alpha-1}\frac{\mathrm{d}s}{s}
			+\frac{\alpha}{\tau_{j-1}}
			\int_{t_{j-2}}^{t_{j-1}}\log\frac{s}{t_{j-2}}
			\left(\log\frac{t_n}s\right)^{-\alpha-1}\frac{\mathrm{d}s}{s}.
			\label{Equation:5.17}
		\end{align}
		Put $x=\log(s/t_{j-1})/\tau_j$ and
		$g(x)=\alpha[\log(t_n/t_{j-1})-\tau_jx]^{-\alpha-1}$.
		Then $1\le g(x)/g(0)\le9/4$.
		For $c=5/12$,
		\[
		\int_0^1(x-c)(1-x)g(x)\,\mathrm{d}x
		\le\frac{g(0)}6\left[-c^2(3-c)+\frac94(1-c)^3\right]<0,
		\]
		since
		\(4c^2(3-c)-9(1-c)^3=13/1728>0\).
		It follows that
		\(\int_0^1 x(1-x)g(x)\,\mathrm{d}x
		<\frac{5}{12}\int_0^1(1-x)g(x)\,\mathrm{d}x\).
		To compare the two integrals in
		\eqref{Equation:5.17}, use
		\(x=\log(s/t_{j-1})/\tau_j\) in the first
		and \(x=\log(t_{j-1}/s)/\tau_{j-1}\)
		in the second. Since \(j\leq n-2\) and the time steps
		are increasing, \(\log(t_n/t_{j-1})\geq3\tau_j\).
		Consequently, for \(0\leq x\leq1\),
		\(\bigl[\log(t_n/t_{j-1})+\tau_{j-1}x\bigr]/
		\bigl[\log(t_n/t_{j-1})-\tau_jx\bigr]\le2\).
		The ratio of the corresponding kernel factors is
		therefore bounded below by
		\(2^{-\alpha-1}>1/4\), so that the second integral
		in \eqref{Equation:5.17} is at least
		\(\tau_{j-1}/(4\tau_j)\) times the first.
		It follows that
		\[
		P_j^{(n)}
		<
		\frac{5\tau_j^2}
		{3(\tau_j+\tau_{j+1})(4\tau_j+\tau_{j-1})}
		\bigl(L_{n-j}^{(n)}-L_{n-j+1}^{(n)}\bigr)
		<
		\frac16\bigl(L_{n-j}^{(n)}-L_{n-j+1}^{(n)}\bigr).
		\]
		For the last inequality, direct substitution of
		$\tau_\ell=C_N(2\ell+1)^2$, $C_N>0$, gives
		\((\tau_j+\tau_{j+1})(4\tau_j+\tau_{j-1})-10\tau_j^2
		=4C_N^2[3(2j+1)^3+3(2j+1)^2+4]>0\).
		For $j\ge3$, bound the kernel of $Q_{j-2}^{(n)}$ from above at
		$t_{j-2}$, and both integrals in \eqref{Equation:5.17} from below there.
		Integrating the polynomial factors gives
		\[
		Q_{j-2}^{(n)}
		\le
		\frac{\tau_{j-2}^3}
		{3\tau_{j-1}(\tau_{j-2}+\tau_{j-1})(\tau_j+\tau_{j-1})}
		\bigl(L_{n-j}^{(n)}-L_{n-j+1}^{(n)}\bigr)
		\le\frac1{12}\bigl(L_{n-j}^{(n)}-L_{n-j+1}^{(n)}\bigr).
		\]
		For $j=2$, this estimate holds because $Q_0^{(n)}=0$.
		Combining these bounds with \eqref{Equation:5.16} proves
		\eqref{Equation:5.15}. The last historical coefficient is positive by
		Lemma~\ref{Lemma:5.10}. For $n=3$, only this positivity assertion remains.
	\end{proof}
	
	Equipped with this kernel structure, we now derive the error equation and estimate the starting errors.

	\subsubsection{Error equation and starting error estimates}
	To compare the fully discrete solution with the exact solution,
	let $u_i^n=u(x_i,t_n)$ and $e_i^n=U_i^n-u_i^n$.
	The initial value is imposed exactly, so $e^0=0$.
	We define the temporal and spatial residuals by
	\[
	R_t^n
	= \left(L_\tau^\alpha u\right)^n
	- \left({}_{\mathrm{CH}}D_{a,t}^{\alpha}u\right)^n,
	\quad
	R_x^n=\mathcal A^{-2}
	[\gamma\delta_x^2(\delta_x^2u^n)-\mathcal A\delta_x^2u^n]
	-(\gamma u_{xxxx}-u_{xx})^n.
	\]
	With this convention, the temporal residual at each
	spatial node is the negative of the consistency
	error defined in Theorem~\ref{Theorem:3.1}.
	Subtracting the exact compact consistency relation
	from the fully discrete scheme then gives,
	for \(1\leq n\leq N\),
	\begin{equation*}
		(L_\tau^\alpha e)^n+\gamma\mathcal A^{-2}\delta_x^2(\delta_x^2e^n)
		-\mathcal A^{-1}\delta_x^2e^n+(U^n)^3-(u^n)^3-e^n
		=-(R_t^n+R_x^n).
	\end{equation*}
	Under periodic boundary conditions,
	\begin{align*}
		\gamma(\mathcal A^{-2}\delta_x^2(\delta_x^2e^n),e^n)_h
		-(\mathcal A^{-1}\delta_x^2e^n,e^n)_h
		&=\gamma\|\mathcal A^{-1}\delta_x^2e^n\|_h^2
		+\|\delta_x^+\mathcal A^{-1/2}e^n\|_h^2\ge0,\\
		((U^n)^3-(u^n)^3,e^n)_h
		&=h\sum_i(e_i^n)^2[(U_i^n)^2+U_i^nu_i^n+(u_i^n)^2]\ge0.
	\end{align*}
	Hence the Cauchy--Schwarz inequality implies
	\begin{equation}\label{Equation:5.18}
		((L_\tau^\alpha e)^n,e^n)_h
		+\gamma\|\mathcal A^{-1}\delta_x^2e^n\|_h^2
		+\|\delta_x^+\mathcal A^{-1/2}e^n\|_h^2
		\le\|e^n\|_h^2+
		(\|R_t^n\|_h+\|R_x^n\|_h)\|e^n\|_h.
	\end{equation}
	By Lemma~\ref{Lemma:4.2} and the uniform boundedness
	of \(\mathcal{A}^{-2}\), the \(H^8(\Omega)\) bound in
	\eqref{Equation:2.5} gives \(\|R_x^n\|_h\le Ch^4\)
	for \(1\le n\le N\), where \(C\) is independent of \(N\), \(h\),
	and \(n\).
	
	The first five time levels require a separate direct estimate.
	This treatment dovetails with the local kernel
	comparisons established in the next subsection. When the
	weighted analysis starts at \(j=6\), the case \(n-j=2\)
	first occurs at \(n=8\), which is where the required local
	coefficient bounds become available. These five preliminary bounds therefore supply
	the initial data for the weighted argument, while the
	numerical scheme itself is applied exactly as defined
	above.
	
	\begin{lemma}\label{Lemma:5.13}
		Let \(0<\alpha<1\). Suppose that \(u\) satisfies the hypotheses
		of Theorem~\ref{Theorem:3.1}, with the bounds in
		\eqref{Equation:2.4} uniform in \(x\), and that
		\(\|R_x^n\|_h\le Ch^4\) for \(1\le n\le N\), where \(C\) is
		independent of the mesh parameters. Then, for sufficiently large
		\(N\),
		\begin{equation}\label{Equation:5.19}
			\max_{1\le n\le5}\|e^n\|_h\le C(N^{-3\alpha}+h^4),
		\end{equation}
		where $C$ is independent of $N$ and $h$.
	\end{lemma}
	\begin{proof}
		Integrating \eqref{Equation:2.4} with \(\ell=1\) and using the fixed
		starting step ratios gives
		\[
		\|u^j-u^0\|_h+\|u^j-u^{j-1}\|_h
		\le C\tau_1^\alpha,\quad 1\le j\le5.
		\]
		The coefficient formulas and the same step ratios give
		\(\lvert A_{n-j}^{(n)}\rvert\le C\tau_1^{-\alpha}\)
		for \(1\le j\le n\le5\).
		Thus \(\|(L_\tau^\alpha u)^n\|_h\le C\) for \(1\le n\le5\).
		The bound \eqref{Equation:2.4} with \(\ell=1\) also gives
		\[
		\bigl\|{}_{\mathrm{CH}}D_{a,t}^{\alpha}u(\cdot,t_n)\bigr\|_h
		\le C\int_0^{\log(t_n/a)}
		[\log(t_n/a)-s]^{-\alpha}(1+s^{\alpha-1})\,\mathrm{d}s
		\le C,\quad 1\le n\le5.
		\]
		Consequently $\|R_t^n\|_h+\|R_x^n\|_h\le C(1+h^4)$.
		Collecting the coefficients of the starting errors in
		\eqref{Equation:5.18} gives
		\[
		(A_0^{(n)}-1)\|e^n\|_h^2
		\le\left[
		\sum_{j=1}^{n-1}|A_{n-j}^{(n)}-A_{n-j-1}^{(n)}|\|e^j\|_h
		+\|R_t^n\|_h+\|R_x^n\|_h
		\right]\|e^n\|_h.
		\]
		The formulas \eqref{Equation:3.10}--\eqref{Equation:3.11} and
		\(YN^{-3}\le\tau_1\le(27/4)YN^{-3}\) give
		$(A_0^{(n)})^{-1}\le CN^{-3\alpha}$
		for $1\le n\le5$ and
		$|A_{n-j}^{(n)}-A_{n-j-1}^{(n)}|/A_0^{(n)}\le C$
		for $1\le j<n\le5$,
		where $C$ is independent of $N$ and $h$. For large \(N\), we have
		\(A_0^{(n)}\ge2\), hence \(A_0^{(n)}-1\ge A_0^{(n)}/2\). When
		\(\|e^n\|_h\ne0\), dividing both sides by \(A_0^{(n)}-1\) and
		using these bounds gives
		\(\|e^n\|_h\le C\sum_{j=1}^{n-1}\|e^j\|_h
		+C(N^{-3\alpha}+h^4)\).
		The case \(e^n=0\) is trivial.
		
	The historical sum is empty at $n=1$. Induction over the five fixed
	levels then proves \eqref{Equation:5.19}.
	\end{proof}

	Lemma~\ref{Lemma:5.13} shows that the first five levels
	already attain the target order \(O(N^{-3\alpha}+h^4)\).
	It remains to control how these errors and the local
	truncation errors propagate through the convolution
	history. This is accomplished by the complementary weights
	and weighted estimates developed next.

	\subsubsection{Complementary weights and weighted estimates}
	
	To prepare the coercivity argument, we establish the quantitative
	properties of the complementary weights that will serve as test
	weights. We begin by recording three local comparisons satisfied
	by the original convolution coefficients.

	\begin{lemma}\label{Lemma:5.14}
		For $0<\alpha<1$, the original kernels satisfy
		\begin{align}
			A_1^{(n)}&<(1-\alpha)A_0^{(n)}, &&4\le n\le N,\label{Equation:5.20}\\
			A_2^{(n)}&<(1-\alpha)A_1^{(n)}
			+\alpha(1-\alpha)A_0^{(n)}, &&8\le n\le N,\label{Equation:5.21}\\
			A_2^{(n)}&<\left(1-\frac\alpha2\right)A_1^{(n)}
			+\frac\alpha2\left(1-\frac\alpha2\right)A_0^{(n)},
			&&8\le n\le N.\label{Equation:5.22}
		\end{align}
	\end{lemma}
	\begin{proof}
		Subtracting \eqref{Equation:5.12} from $(1-\alpha)$ times
		\eqref{Equation:5.11} gives
		\[
		\frac{(1-\alpha)A_0^{(n)}-A_1^{(n)}}{L_0^{(n)}}
		=
		\frac{\alpha}{2-\alpha}
		\left(\frac{r_n}{1+r_n}\right)^\alpha
		\frac{r_n^2+1-\alpha}{r_n}
		-\frac{c_{n-2}^{(n)}}{\Gamma(1-\alpha)L_0^{(n)}}
		\ge\frac{\alpha(5+\alpha)}{24}>0.
		\]
		Here $(r_n/(1+r_n))^\alpha\ge1/2$,
		$(r_n^2+1-\alpha)/r_n\ge1$, $(2-\alpha)^{-1}\ge1/2$,
		and \eqref{Equation:5.13} were used.
		
		To prove \(A_2^{(n)}<L_2^{(n)}\), we compare
		\(Q_{j-1}^{(n)}\) and \(P_j^{(n)}\) for
		\(2\leq j\leq n-2\).
		Introducing
		\(\theta=\log(s/t_{j-2})/\tau_{j-1}\) in
		\(Q_{j-1}^{(n)}\) and
		\(\theta=\log(s/t_{j-1})/\tau_j\) in \(P_j^{(n)}\),
		we transform both integrals to \([0,1]\).
		The ratio of their prefactors is
		\(\tau_{j-1}^3(\tau_j+\tau_{j+1})/
		[\tau_j^3(\tau_{j-1}+\tau_j)]
		=(1+r_{j+1})/[r_j^2(1+r_j)]<1\).
		Moreover, for \(0\leq\theta\leq1\), the argument of
		the function \(x\mapsto x^{-\alpha-1}\) in the
		transformed integral for \(Q_{j-1}^{(n)}\) exceeds
		the corresponding argument for \(P_j^{(n)}\) by
		\(\tau_{j-1}+\theta(\tau_j-\tau_{j-1})>0\).
		Since this function is strictly decreasing, it follows
		that \(Q_{j-1}^{(n)}<P_j^{(n)}\).
		Taking \(j=n-2\) in \eqref{Equation:5.9} therefore
		gives \(A_2^{(n)}<L_2^{(n)}\).
		
		For \(n\geq8\), the mesh satisfies
		\(r_n\leq289/225\) and
		\(\tau_{n-2}/(\tau_{n-1}+\tau_n)\geq169/514\).
		Since the integrand is nonincreasing in
		\(\tau_{n-2}/(\tau_{n-1}+\tau_n)\)
		for \(0\leq\theta\leq1\), substituting this lower
		bound and applying the quadratic Taylor estimate
		yield
		\begin{equation}\label{Equation:5.23}
			\begin{aligned}
				\frac{L_2^{(n)}}{L_0^{(n)}}
				=(1-\alpha)\left(\frac{r_n}{1+r_n}\right)^\alpha
				\int_0^1\left(1+\frac{\tau_{n-2}}{\tau_{n-1}+\tau_n}\theta\right)^{-\alpha}\,\mathrm{d}\theta
				<(1-\alpha)\left(\frac{r_n}{1+r_n}\right)^\alpha
				\left[1-\frac{169\alpha}{1028}
				+\frac{\alpha(\alpha+1)}6\left(\frac{169}{514}\right)^2\right].
			\end{aligned}
		\end{equation}
		The local formulas and $c_{n-2}^{(n)}\ge0$ show that,
		after division by $(1-\alpha)L_0^{(n)}(r_n/(1+r_n))^\alpha$,
		the right-hand sides of \eqref{Equation:5.21} and \eqref{Equation:5.22}
		are bounded below by
		$\frac{2-\alpha r_n+\alpha^2/r_n}{2-\alpha}$ and
		$\frac{2-\alpha(1+r_n)+\alpha^2/(2r_n)}{2(1-\alpha)}$,
		respectively. Both decrease with $r_n$.
		Substitute $r_n=289/225$ and subtract the square bracket in
		\eqref{Equation:5.23}. The respective differences are
		\begin{align*}
			\frac{\alpha}{2-\alpha}\Bigg[
			\frac{169}{514}-\frac13\left(\frac{169}{514}\right)^2-\frac{64}{225}
			+\alpha\left(\frac{225}{289}-\frac{169}{1028}
			-\frac16\left(\frac{169}{514}\right)^2\right)
			+\frac{\alpha^2}{6}\left(\frac{169}{514}\right)^2\Bigg]>0
		\end{align*}
		and
		\[
		\frac{\alpha}{2(1-\alpha)}
		\left[
		\frac{169}{514}-\frac13\left(\frac{169}{514}\right)^2-\frac{64}{225}
		+\alpha\left(\frac{225}{578}-\frac{169}{514}\right)
		+\frac{\alpha^2}{3}\left(\frac{169}{514}\right)^2
		\right]>0.
		\]
		The common constant coefficient exceeds $19/5400$.
	The linear coefficient in the first difference exceeds $61/108$.
	In the second difference it is positive because $225/578>169/514$.
		All remaining coefficients are positive.
		Together with $A_2^{(n)}<L_2^{(n)}$, these comparisons prove
		\eqref{Equation:5.21}--\eqref{Equation:5.22}.
	\end{proof}
	
	The comparisons in Lemma~\ref{Lemma:5.14} describe the monotone
	part of the kernel history. They are precisely the sign conditions
	that ensure the positivity of the complementary weights and control
	the ratio of neighboring weights. We now introduce these weights
	and establish the two properties required in the weighted
	coercivity estimate.

	\begin{lemma}
		\label{Lemma:5.15}
		Let $0<\alpha<1$. Define the complementary weights by
		\begin{equation}\label{Equation:5.24}
			\sum_{n=j}^{m}P_{m,n}A_{n-j}^{(n)}=1,
			\quad1\le j\le m\le N.
		\end{equation}
		For \(6\leq j\leq m\leq N\), the complementary
		weights satisfy \(P_{m,j}>0\).
		Moreover, adjacent weights satisfy
		\begin{equation}\label{Equation:5.25}
			P_{m,n}A_0^{(n)}
			\ge P_{m,n+1}
			\left[\left(1-\frac\alpha2\right)A_0^{(n+1)}-A_1^{(n+1)}\right],
			\quad6\le n<m\le N.
		\end{equation}
	\end{lemma}
	\begin{proof}
		The positivity of the diagonal coefficients ensures
		that \eqref{Equation:5.24} uniquely determines the
		complementary weights.
		For a real sequence \(\{v^j\}_{j=5}^{m}\) with
		\(v^5=0\), set
		\(w^n=v^n-\alpha v^{n-1}\) for \(6\leq n\leq m\).
		Then $v^n=\sum_{j=6}^{n}\alpha^{n-j}w^j$, and coefficient collection gives
		\begin{equation}\label{Equation:5.26}
			\begin{aligned}
				\sum_{j=6}^{n}A_{n-j}^{(n)}(v^j-v^{j-1})
				={}A_0^{(n)}w^n
				+\sum_{j=6}^{n-1}
				\left[\alpha^{n-j}A_0^{(n)}
				+\sum_{\ell=1}^{n-j}\alpha^{n-j-\ell}
				(A_\ell^{(n)}-A_{\ell-1}^{(n)})\right]w^j.
			\end{aligned}
		\end{equation}
		The coefficient of each $w^j$ with $6\le j<n$ is negative.
		For $n-j=1$ and $n-j=2$, this follows from
		\eqref{Equation:5.20} and \eqref{Equation:5.21}, respectively.
		For $q:=n-j\ge3$, the coefficient of $w^j$ is
		\[
		\alpha^{q-2}
		\bigl[A_2^{(n)}-(1-\alpha)A_1^{(n)}
		-\alpha(1-\alpha)A_0^{(n)}\bigr]
		+\sum_{\ell=3}^{q}\alpha^{q-\ell}
		\bigl(A_\ell^{(n)}-A_{\ell-1}^{(n)}\bigr)<0
		\]
		by \eqref{Equation:5.21} and Lemma~\ref{Lemma:5.12}.
		Since $j\ge6$, the cases $n-j=1$ and $n-j=2$
		can occur only for $n\ge7$ and $n\ge8$, respectively.
		
		If $\sum_{j=6}^{n}A_{n-j}^{(n)}(v^j-v^{j-1})=f^n\ge0$,
		induction on $n$ in \eqref{Equation:5.26}, starting from $n=6$,
		gives $w^n\ge0$ and hence $v^n\ge0$.
		Complementarity also gives, without any prior sign assumption on $P$,
		\[
		\sum_{n=6}^{m}P_{m,n}f^n
		=\sum_{j=6}^{m}(v^j-v^{j-1})
		\sum_{n=j}^{m}P_{m,n}A_{n-j}^{(n)}=v^m.
		\]
		For $f^j=1$ and $f^n=0$ when $n\ne j$,
		solving \eqref{Equation:5.26} successively for $w^6,\ldots,w^m$
		yields $w^n=0$ for $n<j$, $w^j=1/A_0^{(j)}>0$,
		and $w^n\ge0$ for $n>j$.
		Thus
		\[
		P_{m,j}=v^m=\sum_{n=j}^{m}\alpha^{m-n}w^n
		\ge\frac{\alpha^{m-j}}{A_0^{(j)}}>0.
		\]
		
		To establish the adjacent-level comparison
		\eqref{Equation:5.25}, we use the same transformation
		with a different coefficient. Set
		\(\widetilde w^j=v^j-(\alpha/2)v^{j-1}\), so that
		\(v^k=\sum_{j=6}^{k}(\alpha/2)^{k-j}\widetilde w^j\).
		Substituting this representation into the original
		convolution operator, multiplying the resulting
		identity at level \(k\) by \(P_{m,k}\), and summing
		over \(6\leq k\leq m\), we obtain the following
		relation by comparing the coefficients of
		\(\widetilde w^n\).
		\[
		P_{m,n}A_0^{(n)}
		+\sum_{k=n+1}^{m}P_{m,k}
		\left[
		\left(\frac\alpha2\right)^{k-n}A_0^{(k)}
		+\sum_{\ell=1}^{k-n}
		\left(\frac\alpha2\right)^{k-n-\ell}
		(A_\ell^{(k)}-A_{\ell-1}^{(k)})
		\right]
		=\left(\frac\alpha2\right)^{m-n}.
		\]
		For \(k-n=1\) and \(k-n=2\), the coefficient of
		\(P_{m,k}\) is negative by
		\eqref{Equation:5.20} and
		\eqref{Equation:5.22}, respectively. For
		\(k-n\geq3\), the same conclusion follows from
		\eqref{Equation:5.22} and Lemma~\ref{Lemma:5.12}
		by the preceding argument. Moving the sum to the right-hand side and retaining
		only the term with \(k=n+1\) gives
		\eqref{Equation:5.25}, since \(P_{m,k}>0\).
	\end{proof}
	
	Lemma~\ref{Lemma:5.15} provides the positivity and the
	adjacent-level comparison of the complementary weights for
	all \(0<\alpha<1\). To pass from these weight properties to
	positivity of the weighted quadratic form, we also control
	the size of the possible negative contributions from the
	original kernels. The difference \(A_1^{(n)}-A_2^{(n)}\)
	can be negative, and the corresponding term involves
	\(\|v^n-v^{n-2}\|_h^2\). Since
	\(v^n-v^{n-2}=\nabla_\tau v^n+\nabla_\tau v^{n-1}\),
	its negative part can be absorbed by combining estimates at
	two consecutive time levels. To make this absorption quantitative,
	we need explicit lower bounds for the relevant combinations of
	original kernels. The following auxiliary lemma provides these
	bounds. Throughout the argument below,
	\(x_+:=\max\{x,0\}\) denotes the positive part of a real number
	\(x\).

		\begin{lemma}
		\label{Lemma:5.16}
		Let $0<\alpha\le\alpha_{\mathrm c}$ and $7\le m\le N$, where
		$\alpha_{\mathrm c}:=(35-\sqrt{1137})/2\approx0.6402846999$.
		On the logarithmic mesh under consideration, the original L2 kernels
		and their complementary weights satisfy
		\begin{align}
			&P_{m,n}\bigl[A_0^{(n)}-A_1^{(n)}-2(A_2^{(n)}-A_1^{(n)})_+\bigr]
			\ge 2P_{m,n+1}(A_2^{(n+1)}-A_1^{(n+1)})_+,
			\quad 8\le n<m.
			\label{Equation:5.27}\\
			&P_{m,m}\Bigl[A_0^{(m)}-A_1^{(m)}
			-2\bigl(A_2^{(m)}-A_1^{(m)}\bigr)_+\Bigr]\ge0,
			\quad m\ge8,
			\label{Equation:5.28}\\
			&P_{m,6}A_0^{(6)}
			\ge2P_{m,7}\bigl(-A_1^{(7)}\bigr)_+,
			\label{Equation:5.29}\\
			&P_{m,7}\bigl(A_0^{(7)}-A_1^{(7)}\bigr)
			-2P_{m,8}\bigl(A_2^{(8)}-A_1^{(8)}\bigr)_+
			\ge2P_{m,7}\bigl(-A_1^{(7)}\bigr)_+.
			\label{Equation:5.30}
		\end{align}
		The term involving $P_{m,8}$ is omitted when $m=7$.
	\end{lemma}

	The proof is given in the Appendix.

	Combining Lemma~\ref{Lemma:5.16} with the adjacent-level
	comparison \eqref{Equation:5.25} yields the following weighted
	coercivity inequality.
	
	\begin{lemma}\label{Lemma:5.17}
		Let $0<\alpha\le\alpha_{\mathrm c}:=(35-\sqrt{1137})/2$.
		For every real-valued grid sequence with $v^0=\cdots=v^5=0$,
		\begin{equation}\label{Equation:5.31}
			\sum_{n=6}^{m}P_{m,n}((L_\tau^\alpha v)^n,v^n)_h
			\ge\frac12\|v^m\|_h^2,\quad6\le m\le N.
		\end{equation}
	\end{lemma}
	\begin{proof}
		Using the identity
		\[
		2(v^j-v^{j-1},v^n)_h
		=\|v^j\|_h^2-\|v^{j-1}\|_h^2
		+\|v^n-v^{j-1}\|_h^2-\|v^n-v^j\|_h^2
		\]
		and summation by parts, together with \eqref{Equation:5.24},
		we obtain
		\begin{equation}\label{Equation:5.32}
			\begin{aligned}
				&2\sum_{n=6}^{m}P_{m,n}((L_\tau^\alpha v)^n,v^n)_h
				=\|v^m\|_h^2+Q_m(v),\\
				&Q_m(v)
				=\sum_{n=6}^{m}P_{m,n}A_{n-6}^{(n)}\|v^n\|_h^2
				+\sum_{n=7}^{m}\sum_{j=6}^{n-1}
				P_{m,n}(A_{n-j-1}^{(n)}-A_{n-j}^{(n)})
				\|v^n-v^j\|_h^2.
			\end{aligned}
		\end{equation}
		For $m=6$, $Q_6(v)=\|v^6\|_h^2\ge0$.
		For $m\ge8$, the terms
		$P_{m,n}A_{n-6}^{(n)}\|v^n\|_h^2$ with $n\ge8$
		and the differences $A_{n-j-1}^{(n)}-A_{n-j}^{(n)}$
		with $n-j\ge3$ are nonnegative by
		Lemmas~\ref{Lemma:5.10} and \ref{Lemma:5.12}.
		The terms with $j=n-2$ satisfy
		\[
		P_{m,n}(A_1^{(n)}-A_2^{(n)})\|v^n-v^{n-2}\|_h^2
		\ge-2P_{m,n}(A_2^{(n)}-A_1^{(n)})_+
		\bigl(\|\nabla_\tau v^n\|_h^2+\|\nabla_\tau v^{n-1}\|_h^2\bigr).
		\]
		After collecting the terms, the coefficient of
		$\|\nabla_\tau v^n\|_h^2$ for $8\le n<m$
		is bounded below by
		\[
		P_{m,n}[A_0^{(n)}-A_1^{(n)}-2(A_2^{(n)}-A_1^{(n)})_+]
		-2P_{m,n+1}(A_2^{(n+1)}-A_1^{(n+1)})_+\ge0
		\]
		by \eqref{Equation:5.27} in Lemma~\ref{Lemma:5.16}.
		The terminal coefficient is nonnegative by \eqref{Equation:5.28}.
		The remaining boundary terms satisfy
		\begin{align*}
			Q_m(v)\ge{}
			P_{m,6}A_0^{(6)}\|v^6\|_h^2
			-P_{m,7}(-A_1^{(7)})_+\|v^7\|_h^2
			+\left[P_{m,7}(A_0^{(7)}-A_1^{(7)})
			-2P_{m,8}(A_2^{(8)}-A_1^{(8)})_+\right]\|v^7-v^6\|_h^2\\
			\ge{}
			P_{m,7}(-A_1^{(7)})_+
			\bigl(2\|v^6\|_h^2+2\|v^7-v^6\|_h^2-\|v^7\|_h^2\bigr)
			={}P_{m,7}(-A_1^{(7)})_+\|2v^6-v^7\|_h^2\ge0,
		\end{align*}
		where \eqref{Equation:5.29}--\eqref{Equation:5.30} were used.
		For $m=7$, the same boundary argument applies after omitting
		the term containing $P_{m,8}$.
		Thus $Q_m(v)\ge0$ for all $m\ge6$, and
		\eqref{Equation:5.32} proves \eqref{Equation:5.31}.
	\end{proof}

	To apply the weighted coercivity estimate to the error equation, we
	need to account for the cumulative effect of the complementary
	weights over the full history. The next lemma provides the
	requisite bounds and thereby links the local kernel comparisons to
	the weighted residual estimates.
	
	\begin{lemma}\label{Lemma:5.18}
		Let $0<\alpha\le\alpha_{\mathrm c}$ and $N\ge6$.
		There exist constants $C,C_P>0$, independent of $N,h,j,m$, such that
		\begin{align}
			&0<P_{m,j}A_0^{(j)}\le\frac98,
			\quad6\le j\le m\le N,\label{Equation:5.33}\\
			&\sum_{n=j}^{m}P_{m,n}
			\le C_P\left[\log\frac{t_m}{t_{j-1}}\right]^\alpha,
			\quad6\le j\le m\le N,\label{Equation:5.34}\\
			&\sum_{n=6}^{m}P_{m,n}n^{-3\alpha}
			\le CN^{-3\alpha},
			\quad6\le m\le N.\label{Equation:5.35}
		\end{align}
	\end{lemma}
	\begin{proof}
		The local formulas give
		\[
		\frac{(-A_1^{(n)})_+}{A_0^{(n)}}
		\le\frac{r_n}{2r_n+\alpha}[\alpha(2+r_n)-2]_+
		\le\frac19,\quad n\ge7,
		\]
		since $r_n\le225/169<4/3$ and $\alpha\le\alpha_{\mathrm c}<2/3$.
		All longer historical terms in \eqref{Equation:5.24} are nonnegative.
		Hence
		\[
		P_{m,j}A_0^{(j)}
		\le1+P_{m,j+1}(-A_1^{(j+1)})_+
		\le1+\frac19P_{m,j+1}A_0^{(j+1)}.
		\]
		Starting from $P_{m,m}A_0^{(m)}=1$ and applying the above
		inequality successively for $j=m-1,m-2,\ldots,6$,
		we obtain \eqref{Equation:5.33}.
		By \eqref{Equation:5.14}, we also have
		$P_{m,j}\le(9/8)\Gamma(2-\alpha)\tau_j^\alpha$.
		
		For comparison with L1 kernels, \eqref{Equation:5.12} gives
		\[
		\frac{A_1^{(n)}}{L_0^{(n)}}
		\ge\left(\frac{r_n}{1+r_n}\right)^\alpha
		\frac{2-\alpha(2+r_n)}{2-\alpha}.
		\]
		Since \(\frac{2}{2+r_{17}}=\frac{2178}{3403}
		<\alpha_{\mathrm c}<\frac{2450}{3819}=\frac{2}{2+r_{18}}\),
		the right-hand side is uniformly positive for \(n\ge18\).
		More precisely, it is at least
		$\{2-\alpha_{\mathrm c}[2+(37/35)^2]\}/4>0$.
		Since \(L_1^{(n)}\leq L_0^{(n)}\), this bound
		implies \(A_1^{(n)}\geq C^{-1}L_1^{(n)}\)
		for \(n\geq18\). For \(j\geq17\), this covers
		the case \(n-j=1\), while the cases \(n-j=0\)
		and \(n-j\geq2\) follow from
		Lemmas~\ref{Lemma:5.11} and~\ref{Lemma:5.10},
		respectively. Hence,
		\begin{equation}\label{Equation:5.36}
			A_{n-j}^{(n)}\ge C^{-1}L_{n-j}^{(n)},
			\quad17\le j\le n\le N.
		\end{equation}
		For $17\le j\le m$, positivity and complementarity give
		$1\ge C^{-1}\sum_{n=j}^{m}P_{m,n}L_{n-j}^{(n)}$.
		The integral definition implies
		\[
		L_{n-j}^{(n)}
		\ge\frac1{\Gamma(1-\alpha)}
		\left[\log\frac{t_m}{t_{j-1}}\right]^{-\alpha},
		\quad j\le n\le m,
		\]
		so \eqref{Equation:5.34} holds for $j\ge17$.
		For \(6\leq j\leq16\), the sum over
		\(j\leq n\leq\min\{m,16\}\) contains at most
		eleven terms. Using \(P_{m,n}\leq C\tau_n^\alpha\)
		and \(\tau_n\leq\log(t_m/t_{j-1})\), we obtain
		the required bound for this part of the sum. If \(m\ge17\), the remaining sum is bounded by applying the preceding
		estimate with \(j=17\).
		This proves \eqref{Equation:5.34} in its full range.
		
		For $m\ge17$, use \eqref{Equation:5.36} with $j=17$ and
		$L_{n-17}^{(n)}\ge[\log(t_n/a)]^{-\alpha}/\Gamma(1-\alpha)$.
		Complementarity then gives
		$\sum_{n=17}^{m}P_{m,n}[\log(t_n/a)]^{-\alpha}\le C$.
		The contribution from \(6\leq n\leq\min\{m,16\}\)
		is bounded independently of \(m\) and \(N\), since
		\(P_{m,n}\leq C\tau_n^\alpha\),
		\(\tau_n\leq\log(t_n/a)\), and the sum contains
		at most eleven terms.
		Consequently, for all \(6\leq m\leq N\),
		\[
		\sum_{n=6}^{m}P_{m,n}[\log(t_n/a)]^{-\alpha}\le C.
		\]
		Finally,
		\[
		\log\frac{t_n}a
		=\frac{n(4n^2+12n+11)}{N(4N^2+12N+11)}\log\frac Ta
		\le\frac{27}{4}\log\frac Ta\left(\frac nN\right)^3.
		\]
		Therefore $n^{-3\alpha}\le
		[(27/4)\log(T/a)]^\alpha N^{-3\alpha}[\log(t_n/a)]^{-\alpha}$,
		which proves \eqref{Equation:5.35} after positive-weight summation.
	\end{proof}
	
	It remains to bound the accumulated residual and starting-error contributions.
	
	\begin{lemma}
		\label{Lemma:5.19}
		Let $0<\alpha\le\alpha_{\mathrm c}$.
		Suppose that the regularity and spatial-consistency hypotheses of
		Lemma~\ref{Lemma:5.13} hold. Then, for sufficiently large \(N\)
		and all $6\le m\le N$,
		\begin{align}
			&\sum_{n=6}^{m}P_{m,n}
			(\|R_t^n\|_h+\|R_x^n\|_h)
			\le C(N^{-3\alpha}+h^4),\label{Equation:5.37}\\
			&\sum_{n=6}^{m}P_{m,n}
			\left\|\sum_{j=1}^{5}
			(A_{n-j}^{(n)}-A_{n-j-1}^{(n)})e^j\right\|_h
			\le C(N^{-3\alpha}+h^4),\label{Equation:5.38}
		\end{align}
		where $C$ is independent of $N$, $h$, and $m$.
	\end{lemma}
	\begin{proof}
		Since $\alpha_{\mathrm c}<3/4$, Theorem~\ref{Theorem:3.1} and spatial consistency give
		$\|R_t^n\|_h+\|R_x^n\|_h\le C(n^{-3\alpha}+h^4)$.
		Equations \eqref{Equation:5.34} and \eqref{Equation:5.35} prove
		\eqref{Equation:5.37}.
		
		For $n=6,7$, Lemmas~\ref{Lemma:5.10} and \ref{Lemma:5.11} give
		$|A_k^{(n)}|\le CA_0^{(n)}$ for $0\le k\le n-1$.
		By \eqref{Equation:5.33}, the contribution of
		the levels \(6\leq n\leq\min\{7,m\}\) to the
		left-hand side of \eqref{Equation:5.38} is
		bounded by \(C\max_{1\leq j\leq5}\|e^j\|_h\).
		For $n\ge8$, Lemma~\ref{Lemma:5.12} gives
		\[
		\sum_{j=1}^{5}|A_{n-j}^{(n)}-A_{n-j-1}^{(n)}|
		=A_{n-6}^{(n)}-A_{n-1}^{(n)}\le A_{n-6}^{(n)}.
		\]
		When $m\ge8$, complementarity and the same local bounds imply
		\[
		\sum_{n=8}^{m}P_{m,n}A_{n-6}^{(n)}
		=1-P_{m,6}A_0^{(6)}-P_{m,7}A_1^{(7)}
		\le1+P_{m,7}(-A_1^{(7)})_+\le C.
		\]
		Thus the remaining contribution is also at most
	$C\max_{1\le j\le5}\|e^j\|_h$. This contribution is empty for $m=6,7$.
		Lemma~\ref{Lemma:5.13} proves \eqref{Equation:5.38}.
	\end{proof}

	\subsubsection{Global error estimate}
	
	We now combine the preceding estimates to obtain the global error bound.

	\begin{theorem}\label{Theorem:5.20}
		Let \(0<\alpha\leq\alpha_{\mathrm c}\).
		Suppose that \(u(x,\cdot)\) satisfies the temporal
		regularity assumptions of Theorem~\ref{Theorem:3.1}
		with a constant independent of \(x\), and that
		\(\|R_x^n\|_h\leq Ch^4\) for \(1\leq n\leq N\).
		Let $\{U^n\}_{n=0}^{N}$ be the real-valued solution of the original
		fully discrete scheme on the prescribed logarithmic mesh, with
		$U_i^0=u(x_i,a)$. Then, for sufficiently large~\(N\),
		\begin{equation}\label{Equation:5.39}
			\max_{1\le n\le N}\|e^n\|_h\le C(N^{-3\alpha}+h^4),
		\end{equation}
		where $e^n=U^n-u^n$ and $C$ is independent of $N,h,n$.
	\end{theorem}
	\begin{proof}
		Let \(N\geq6\) be sufficiently large for the
		solvability condition in Lemma~\ref{Lemma:5.2}
		and the estimates in Lemmas~\ref{Lemma:5.13}
		and~\ref{Lemma:5.19} to hold. To apply the weighted
		coercivity estimate in Lemma~\ref{Lemma:5.17},
		we introduce the truncated error sequence
		\(v^n=0\) for \(0\leq n\leq5\) and \(v^n=e^n\)
		for \(n\geq6\). The effect of the initial errors
		must then be retained in the convolution history.
		Using \(e^0=0\),
		\(\nabla_\tau e^j=\nabla_\tau v^j\) for \(j\geq7\)
		and \(\nabla_\tau e^6-\nabla_\tau v^6=-e^5\),
		we obtain
		\begin{equation}\label{Equation:5.40}
			\begin{aligned}
				(L_\tau^\alpha e)^n-(L_\tau^\alpha v)^n
				=\sum_{j=1}^{5}A_{n-j}^{(n)}(e^j-e^{j-1})-A_{n-6}^{(n)}e^5
				=\sum_{j=1}^{5}(A_{n-j}^{(n)}-A_{n-j-1}^{(n)})e^j.
			\end{aligned}
		\end{equation}
		Combining \eqref{Equation:5.18} with \eqref{Equation:5.40} and omitting
		the nonnegative spatial terms gives
		\[
		((L_\tau^\alpha v)^n,e^n)_h
		\le\|e^n\|_h^2+
		\left[
		\|R_t^n\|_h+\|R_x^n\|_h+
		\left\|\sum_{j=1}^{5}(A_{n-j}^{(n)}-A_{n-j-1}^{(n)})e^j\right\|_h
		\right]\|e^n\|_h.
		\]
		Since \(v^n=e^n\) for \(n\geq6\), we multiply
		by \(P_{m,n}\), sum over \(6\leq n\leq m\)
		and apply Lemmas~\ref{Lemma:5.17}
		and~\ref{Lemma:5.19} to obtain
		\begin{equation}\label{Equation:5.41}
			\frac12\|e^m\|_h^2
			\le\sum_{n=6}^{m}P_{m,n}\|e^n\|_h^2
			+C_0(N^{-3\alpha}+h^4)\max_{6\le j\le m}\|e^j\|_h.
		\end{equation}
		Here \(C_0>0\) is a constant independent of \(N,h,m\).
		
		Choose $\delta=\min\{\log(T/a),(8C_P)^{-1/\alpha}\}$ and further take
		$N\ge6\log(T/a)/\delta$, so $C_P\delta^\alpha\le1/8$ and
		\[
		\max_{1\le n\le N}\tau_n=\tau_N
		\le\frac{3\log(T/a)}N\le\frac\delta2.
		\]
		Starting with $m_0=5$, define
		\[
		m_k=\max\left\{
		r\in\{m_{k-1}+1,\ldots,N\}:
		\log\frac{t_r}{t_{m_{k-1}}}\le\delta
		\right\},
		\]
		and stop at the first $K$ with $m_K=N$.
		Since \(\tau_{m_{k-1}+1}\leq\delta/2\) whenever
		\(m_{k-1}<N\), the defining set is nonempty.
		Moreover, \(m_k>m_{k-1}\), so the construction
		terminates after finitely many steps. For $k<K$, maximality gives
		\[
		\log\frac{t_{m_k}}{t_{m_{k-1}}}
		=\log\frac{t_{m_k+1}}{t_{m_{k-1}}}-\tau_{m_k+1}
		>\delta-\tau_{m_k+1}\ge\frac\delta2.
		\]
		Summing the first $K-1$ lengths yields the uniform bound
		\begin{equation}\label{Equation:5.42}
			K\le1+\frac2\delta\log\frac Ta.
		\end{equation}
		This also holds for $K=1$.
		
		For $m_{k-1}<m\le m_k$, split the weighted error sum into the levels
		$n\le m_{k-1}$ and $n>m_{k-1}$, keeping the same weights $P_{m,n}$.
		By \eqref{Equation:5.34}, their weight sums are at most
		$C_P[\log(T/a)]^\alpha$ and $C_P\delta^\alpha\le1/8$.
		Consequently,
		\[
		\sum_{n=6}^{m}P_{m,n}\|e^n\|_h^2
		\le C_P[\log(T/a)]^\alpha
		\max_{1\le j\le m_{k-1}}\|e^j\|_h^2
		+\frac18\max_{1\le j\le m_k}\|e^j\|_h^2.
		\]
		The first sum is empty for $k=1$.
		Young's inequality bounds the last term in \eqref{Equation:5.41}
		by $\frac18\max_{1\le j\le m_k}\|e^j\|_h^2
		+2C_0^2(N^{-3\alpha}+h^4)^2$.
		Taking the maximum over the current interval therefore gives
		\[
		\frac12\max_{m_{k-1}<j\le m_k}\|e^j\|_h^2
		\le C_P[\log(T/a)]^\alpha
		\max_{1\le j\le m_{k-1}}\|e^j\|_h^2
		+\frac14\max_{1\le j\le m_k}\|e^j\|_h^2
		+2C_0^2(N^{-3\alpha}+h^4)^2.
		\]
		If the maximum up to $m_k$ exceeds that up to $m_{k-1}$, it is
		attained in the current interval, and the term with coefficient
		$1/4$ is absorbed. Otherwise the two maxima are equal.
		Thus, with $C_1=\max\{1,4C_P[\log(T/a)]^\alpha\}$ and $C_2=8C_0^2$,
		both cases give
		\begin{equation*}
			\max_{1\le j\le m_k}\|e^j\|_h^2
			\le C_1\max_{1\le j\le m_{k-1}}\|e^j\|_h^2
			+C_2(N^{-3\alpha}+h^4)^2.
		\end{equation*}
		Iteration from $m_0=5$ to $m_K=N$ yields
		\[
		\max_{1\le j\le N}\|e^j\|_h^2
		\le C_1^K\max_{1\le j\le5}\|e^j\|_h^2
		+C_2(N^{-3\alpha}+h^4)^2\sum_{r=0}^{K-1}C_1^r.
		\]
		By \eqref{Equation:5.42}, the factors $C_1^K$ and
		$\sum_{r=0}^{K-1}C_1^r\le KC_1^{K-1}$ are bounded independently
		of $N,h$, including the case $C_1=1$.
		Combining this estimate with Lemma~\ref{Lemma:5.13} and
		taking square roots yields \eqref{Equation:5.39}.
	\end{proof}

	The fractional-order threshold in Theorem~\ref{Theorem:5.20}
	is governed by explicit scalar criteria. The positivity and
	adjacent-level comparison of the complementary weights in
	Lemma~\ref{Lemma:5.15} hold for every \(0<\alpha<1\) on the
	prescribed logarithmic mesh, while the upper bound
	\(\alpha_{\mathrm c}\) in Theorem~\ref{Theorem:5.20}
	is determined explicitly by the
	local kernel comparisons in Lemma~\ref{Lemma:5.16}.
	Specifically, the first inequality in
	\eqref{Equation:8.3} follows from
	\(\alpha^2-35\alpha+22\geq0\), which yields
	\(\alpha_{\mathrm c}=(35-\sqrt{1137})/2\). The same numerical
	value of \(\alpha_{\mathrm c}\), inserted into the lower bound
	for \(A_1^{(n)}/L_0^{(n)}\) in \eqref{Equation:5.12}, ensures its
	positivity for \(n\ge18\) and thereby underpins
	\eqref{Equation:5.36}. Thus the
	threshold is transparent and computable. It reflects the
	quantitative balance between adjacent kernel levels and
	identifies the exact fractional-order range certified by
	these scalar estimates. This explicit characterization
	provides a useful benchmark for weighted coercivity
	analysis of other nonuniform logarithmic meshes.
	
	This completes the theoretical analysis of the scheme. The
	following section turns to numerical experiments, which
	examine the convergence orders and the modified energy
	dissipation predicted by the analysis.

	\section{Numerical examples}
	\label{sec6}
	
	The numerical experiments are organized in three parts. The first two
	assess temporal and spatial accuracy using a common analytical solution.
	The third returns to the source-free equation to examine long-time
	solution behavior and modified energy dissipation. For the first two
	parts, we consider
	\begin{equation}\label{Equation:6.1}
		{}_{\mathrm{CH}}D_{a,t}^{\alpha}u
		+\gamma u_{xxxx}-u_{xx}-u+u^3=F(x,t),
		\quad x\in\mathbb R,\quad t\in(a,T],
	\end{equation}
	with \(u(x+L,t)=u(x,t)\). Throughout these convergence tests we set
	\(a=1\), \(T=e\), \(\gamma=1\), and \(L=2\pi\), and prescribe
	\(u(x,a)=0.10\sin x\).
	
	For \(0<\alpha\le\alpha_{\mathrm c}\), the analytical solution is chosen as
	\begin{equation}\label{Equation:6.2}
		u(x,t)=
		\left[
		0.10+0.35\log\!\left(\frac{t}{a}\right)
		+10^{-5}\left[\log\!\left(\frac{t}{a}\right)\right]^{\alpha}
		\right]\sin x .
	\end{equation}
	This function is smooth and periodic in space. Its first logarithmic-time
	derivative has a weak singularity of order
	\([\log(t/a)]^{\alpha-1}\), consistent with the initial behavior
	analyzed in Section~\ref{sec2}. The temporal interpolation is exact for
	constants and linear functions of \(\log(t/a)\). Consequently, the
	temporal residual in both convergence tests comes entirely from the
	\(10^{-5}\) weakly singular term. This small amplitude keeps the temporal
	contribution observable without obscuring the spatial error in the same
	analytical-solution test.
	For \(p>0\),
	\begin{equation}\label{Equation:6.3}
		{}_{\mathrm{CH}}D_{a,t}^{\alpha}[\log(t/a)]^p
		=
		\frac{\Gamma(p+1)}{\Gamma(p+1-\alpha)}
		[\log(t/a)]^{p-\alpha}.
	\end{equation}
	Applying \eqref{Equation:6.3} with \(p=1\) and \(p=\alpha\) gives
	\begin{equation*}
		{}_{\mathrm{CH}}D_{a,t}^{\alpha}u(x,t)
		=
		\left[
		\frac{0.35}{\Gamma(2-\alpha)}[\log(t/a)]^{1-\alpha}
		+10^{-5}\Gamma(1+\alpha)
		\right]\sin x .
	\end{equation*}
	Because \(u\) is proportional to \(\sin x\), we have
	\(\partial_x^4u=u\) and \(-\partial_x^2u=u\). With \(\gamma=1\), the
	linear spatial contribution in \eqref{Equation:6.1} therefore equals
	\(u\), so the source term reduces to
	\(F={}_{\mathrm{CH}}D_{a,t}^{\alpha}u+u+u^3\). The corresponding
	right-hand side of the compact scheme is \(\mathcal A^2F^n\), where
	\(F^n\) denotes the continuous source evaluated at the grid points at
	\(t_n\). Since this source cancels in the error equation, the error
	bound in Theorem~\ref{Theorem:5.20} remains applicable under the same
	regularity and spatial consistency assumptions.

	To quantify the accuracy, we use the discrete \(L^2\) norm
	\(\|v\|_h=(h\sum_{i=0}^{M-1}|v_i|^2)^{1/2}\) and the
	maximum-in-time error
	\(\mathrm{Error}(M,N)=\max_{1\le n\le N}\|U^n-u^n\|_h\).
	The observed order is computed by
	\begin{equation*}
		\mathrm{Order}=
		\begin{cases}
			\displaystyle
			\log_2\frac{\mathrm{Error}(M,N/2)}{\mathrm{Error}(M,N)},
			& \text{in time},\\[3mm]
			\displaystyle
			\log_2\frac{\mathrm{Error}(M/2,N)}{\mathrm{Error}(M,N)},
			& \text{in space}.
		\end{cases}
	\end{equation*}
	
	The temporal accuracy is examined first. We fix \(M=2048\) and take
	\(N=80,160,320,640,1280,2560\). Tables~\ref{Table:2} and
	\ref{Table:3} report the resulting errors and observed orders for six
	fractional orders. For every \(\alpha\), the errors decrease
	monotonically, while the observed orders approach the theoretical value
	\(3\alpha\) from below. In particular, for \(\alpha\ge0.2\), the
	finest-mesh orders are already within \(0.01\) of \(3\alpha\). By
	contrast, for \(\alpha=0.1\), the approach to the theoretical value
	\(0.3\) is noticeably slower. Moreover, the maximum error occurs at
	\(n=1\) for \(\alpha=0.1,0.2,\ldots,0.5\) and at \(n=5\) for
	\(\alpha=0.6\) on all tested temporal meshes. This distribution is
	consistent with the separate treatment of the first five time levels in
	the convergence analysis.
	
	\begin{table}[!htbp]
		\centering
		\captionsetup{position=top,skip=6pt,hypcap=false}
		\renewcommand{\arraystretch}{1.12}
		\setlength{\tabcolsep}{4pt}
		\caption{Temporal errors and convergence orders for
			\(\alpha=0.1,0.2,0.3\) with \(M=2048\).}
		\label{Table:2}
		{\small
			\begin{tabular*}{0.94\linewidth}{@{\extracolsep{\fill}}c cc cc cc@{}}
				\toprule
				\(N\) & \multicolumn{2}{c}{\(\alpha=0.1\)} & \multicolumn{2}{c}{\(\alpha=0.2\)} & \multicolumn{2}{c}{\(\alpha=0.3\)} \\
				\cmidrule(lr){2-3}\cmidrule(lr){4-5}\cmidrule(lr){6-7}
				& Error & Order & Error & Order & Error & Order \\
				\midrule
				80 & 3.7018332e-07 & -- & 2.4482794e-07 & -- & 1.0771822e-07 & -- \\
				160 & 3.1543166e-07 & 0.230912 & 1.6725807e-07 & 0.549692 & 5.8877614e-08 & 0.871471 \\
				320 & 2.6671489e-07 & 0.242029 & 1.1293071e-07 & 0.566638 & 3.1886832e-08 & 0.884758 \\
				640 & 2.2404749e-07 & 0.251494 & 7.5652622e-08 & 0.577976 & 1.7183835e-08 & 0.891909 \\
				1280 & 1.8715789e-07 & 0.259549 & 5.0416487e-08 & 0.585494 & 9.2359649e-09 & 0.895717 \\
				2560 & 1.5560342e-07 & 0.266382 & 3.3483252e-08 & 0.590456 & 4.9572040e-09 & 0.897736 \\
				\midrule
				\shortstack{Theoretical order} & & \(0.30\) & & \(0.60\) & & \(0.90\) \\
				\bottomrule
			\end{tabular*}\par}
		
		\vspace{10pt}
		
		\caption{Temporal errors and convergence orders for
			\(\alpha=0.4,0.5,0.6\) with \(M=2048\).}
		\label{Table:3}
		{\small
			\begin{tabular*}{0.94\linewidth}{@{\extracolsep{\fill}}c cc cc cc@{}}
				\toprule
				\(N\) & \multicolumn{2}{c}{\(\alpha=0.4\)} & \multicolumn{2}{c}{\(\alpha=0.5\)} & \multicolumn{2}{c}{\(\alpha=0.6\)} \\
				\cmidrule(lr){2-3}\cmidrule(lr){4-5}\cmidrule(lr){6-7}
				& Error & Order & Error & Order & Error & Order \\
				\midrule
				80 & 4.0012950e-08 & -- & 1.3512664e-08 & -- & 5.2133124e-09 & -- \\
				160 & 1.7644945e-08 & 1.181212 & 4.8319602e-09 & 1.483632 & 1.5222168e-09 & 1.776026 \\
				320 & 7.7282070e-09 & 1.191049 & 1.7176137e-09 & 1.492203 & 4.4029816e-10 & 1.789621 \\
				640 & 3.3738509e-09 & 1.195738 & 6.0885003e-10 & 1.496247 & 1.2685632e-10 & 1.795285 \\
				1280 & 1.4706260e-09 & 1.197966 & 2.1553327e-10 & 1.498176 & 3.6486025e-11 & 1.797779 \\
				2560 & 6.4055933e-10 & 1.199026 & 7.6249664e-11 & 1.499108 & 1.0485667e-11 & 1.798925 \\
				\midrule
				\shortstack{Theoretical order} & & \(1.20\) & & \(1.50\) & & \(1.80\) \\
				\bottomrule
			\end{tabular*}\par}
	\end{table}
	
	The spatial accuracy is examined next with the same analytical solution,
	continuous source term, and maximum-in-time error measure. Keeping
	\(N=2560\) fixed, we take \(M=4,8,16,32,64\). As
	Table~\ref{Table:4} shows, doubling \(M\) reduces the error by roughly
	a factor of sixteen, while the observed orders remain close to the
	predicted value \(4\). This consistent pattern confirms the fourth-order
	spatial accuracy of the compact discretization.

	\begin{table}[!htbp]
		\centering
		\caption{Maximum-in-time errors and observed orders under spatial
			refinement with \(N=2560\).}
		\label{Table:4}
		\renewcommand{\arraystretch}{1.12}
		\setlength{\tabcolsep}{4pt}
		\small
		\begin{tabular*}{0.94\linewidth}{@{\extracolsep{\fill}}c cc cc cc@{}}
			\toprule
			\(M\) & \multicolumn{2}{c}{\(\alpha=0.1\)}
			& \multicolumn{2}{c}{\(\alpha=0.2\)}
			& \multicolumn{2}{c}{\(\alpha=0.3\)} \\
			\cmidrule(lr){2-3}\cmidrule(lr){4-5}\cmidrule(lr){6-7}
			& Error & Order & Error & Order & Error & Order \\
			\midrule
			4  & 2.546661585e-02 & --
			& 2.549729912e-02 & --
			& 2.552774393e-02 & -- \\
			8  & 1.580714830e-03 & 4.009958232
			& 1.578716695e-03 & 4.013520229
			& 1.576578381e-03 & 4.017197241 \\
			16 & 9.702161151e-05 & 4.026127168
			& 9.689788309e-05 & 4.026143341
			& 9.676619604e-05 & 4.026149936 \\
			32 & 6.036176795e-06 & 4.006599176
			& 6.028474777e-06 & 4.006600201
			& 6.020280071e-06 & 4.006600640 \\
			64 & 3.768287869e-07 & 4.001653977
			& 3.763479460e-07 & 4.001654039
			& 3.758363587e-07 & 4.001654059 \\
			\midrule
			\(M\) & \multicolumn{2}{c}{\(\alpha=0.4\)}
			& \multicolumn{2}{c}{\(\alpha=0.5\)}
			& \multicolumn{2}{c}{\(\alpha=0.6\)} \\
			\cmidrule(lr){2-3}\cmidrule(lr){4-5}\cmidrule(lr){6-7}
			& Error & Order & Error & Order & Error & Order \\
			\midrule
			4  & 2.555150122e-02 & --
			& 2.555998106e-02 & --
			& 2.554151570e-02 & -- \\
			8  & 1.573896095e-03 & 4.020995850
			& 1.570152186e-03 & 4.024910463
			& 1.564666562e-03 & 4.028916991 \\
			16 & 9.660188464e-05 & 4.026145155
			& 9.637333109e-05 & 4.026126616
			& 9.603897892e-05 & 4.026091370 \\
			32 & 6.010058559e-06 & 4.006600382
			& 5.995843749e-06 & 4.006599280
			& 5.975050940e-06 & 4.006597147 \\
			64 & 3.751982574e-07 & 4.001654015
			& 3.743108877e-07 & 4.001653869
			& 3.730129092e-07 & 4.001653548 \\
			\bottomrule
		\end{tabular*}
	\end{table}

\begin{figure}[!htbp]
		\centering
		\includegraphics[width=0.72\textwidth]{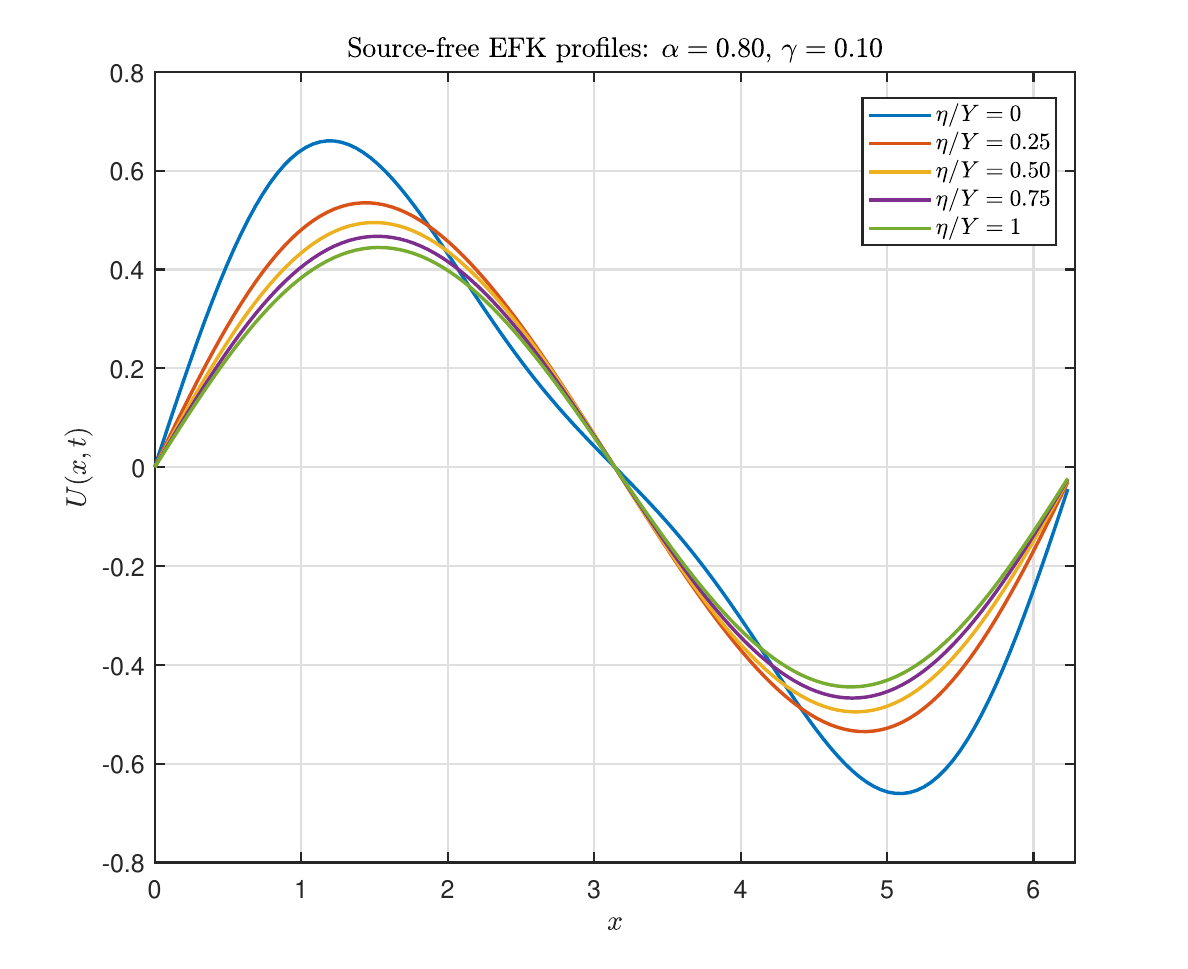}
		\caption{
			Solution profiles at different logarithmic-time levels for
			\(\alpha=0.8\) and \(\gamma=0.1\).
		}
		\label{Figure:1}
	\end{figure}

	To examine the long-time dynamics and energy dissipation, we now return
	to the source-free problem \eqref{Equation:1.1}--\eqref{Equation:1.3}.
	We take \(a=1\), \(T=e\), \(L=2\pi\), and \(\gamma=0.1\), and choose the
	smooth periodic initial value
	\(u_0(x)=0.6\sin x+0.15\sin(2x)\). The computations use \(M=128\) and
	\(N=500\), and we begin with \(\alpha=0.8\). Setting
	\(\eta=\log(t/a)\) and \(Y=\log(T/a)\), we sample the numerical
	solution at the time levels nearest to
	\(\eta/Y=0,0.25,0.50,0.75,1\). Figure~\ref{Figure:1} shows smooth,
	periodic profiles whose positive and negative extrema decrease in
	magnitude along logarithmic time.
	
\begin{figure}[!htbp]
		\centering
		\includegraphics[width=0.72\textwidth]{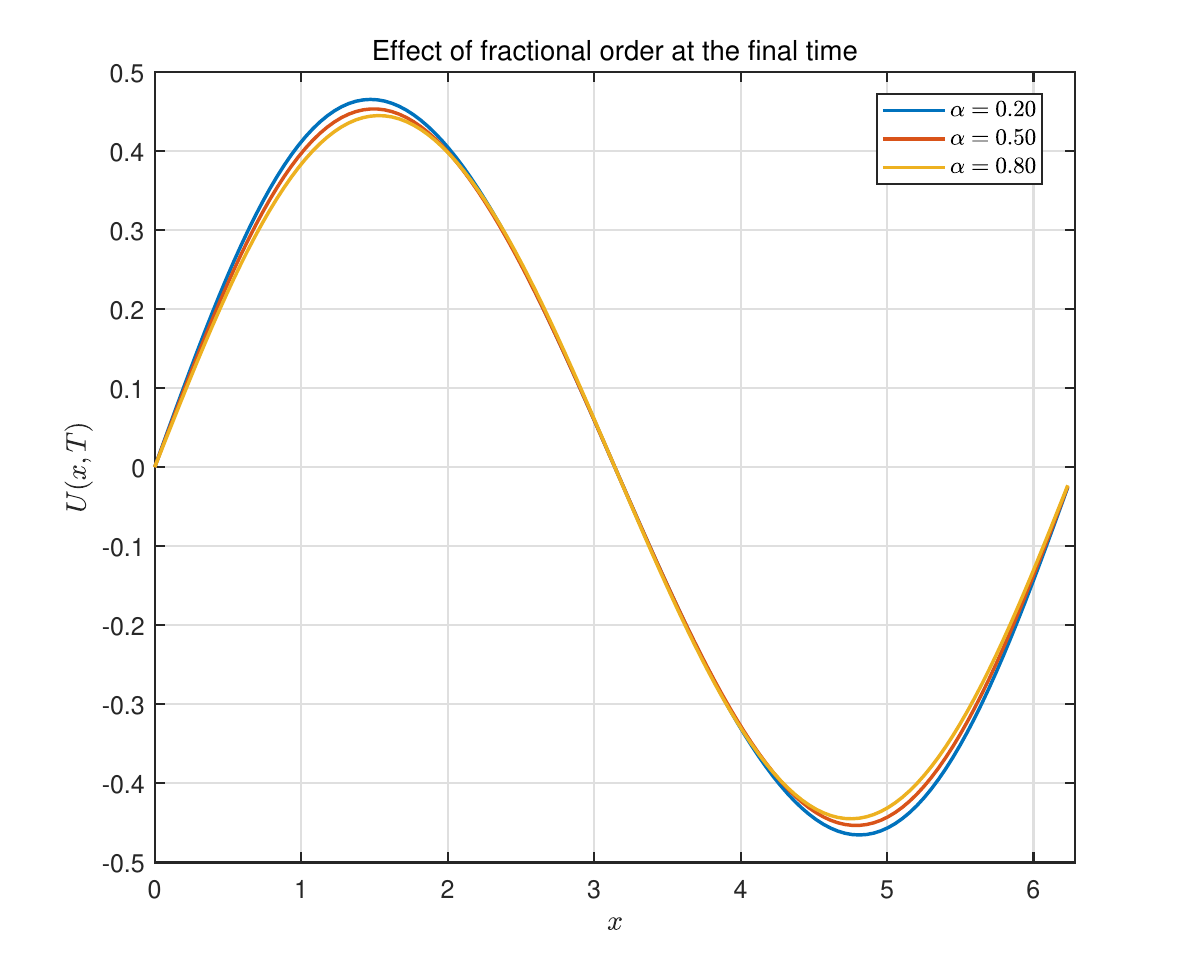}
		\caption{
			Solution profiles at \(t=T\) for different fractional orders
			with \(\gamma=0.1\).
		}
		\label{Figure:2}
	\end{figure}

	The effect of fractional order is examined next.
	Figure~\ref{Figure:2} compares the final-time profiles for
	\(\alpha=0.20,0.50,0.80\), with all other parameters fixed. As
	\(\alpha\) increases, the amplitude decreases mildly while the periodic
	structure remains intact.
	
	Finally, to assess the modified energy dissipation, we examine the
	modified discrete energy \(\mathcal E_h^n\) defined in
	\eqref{Equation:5.7}. The computation includes the complete DGS memory
	functional \(\mathcal G_h[\nabla_\tau U^n]\). We use
	\(\alpha=0.4,0.6,0.8\) with \(\gamma=0.1\) on the same spatial and
	temporal meshes as above.
	
	\begin{figure}[!htbp]
		\centering
		
		\includegraphics[width=0.74\textwidth]
		{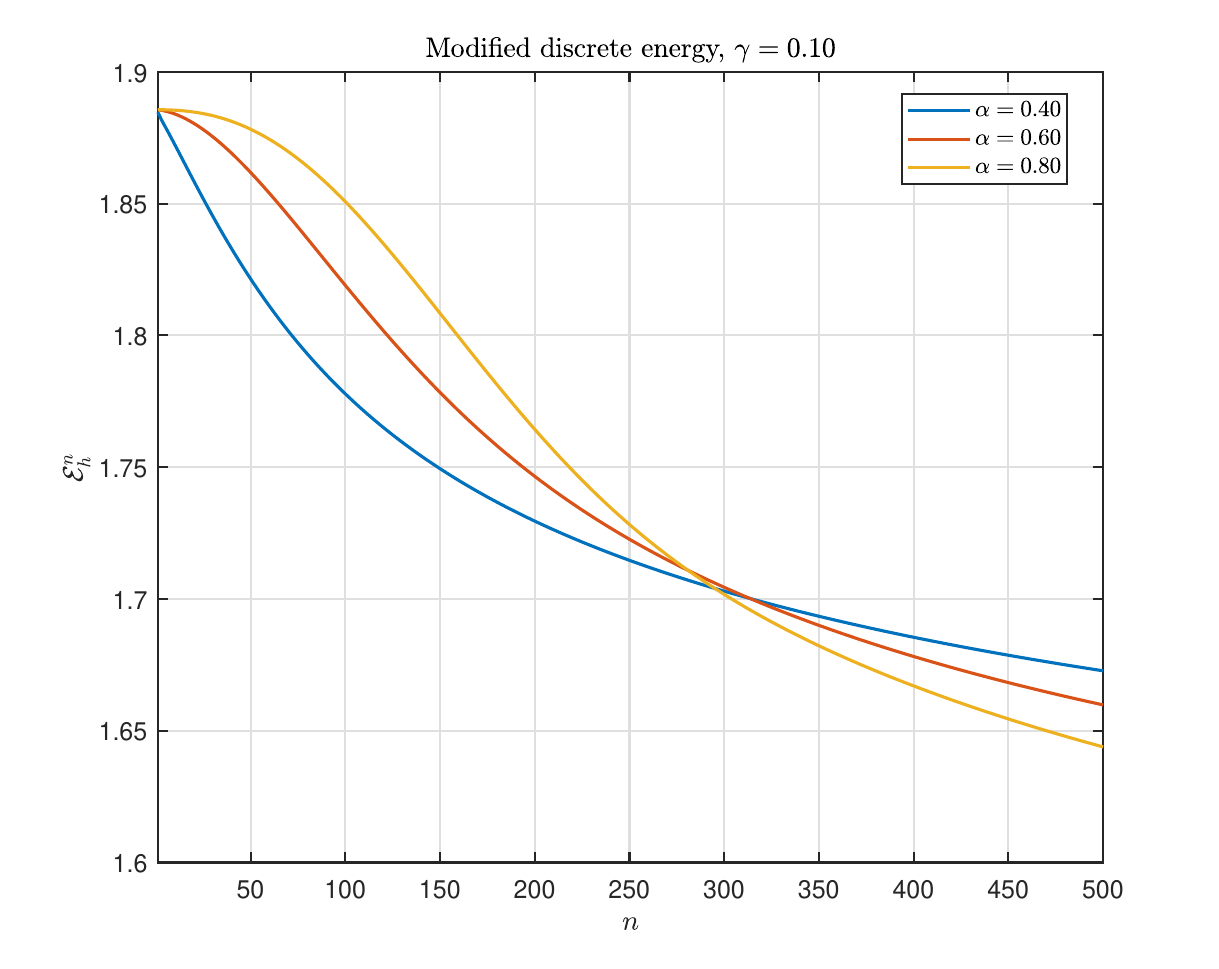}
		\caption{
			Modified discrete energy for different fractional orders with
			\(\gamma=0.1\).
		}
		\label{Figure:3}
	\end{figure}
	
	Consistent with Theorem~\ref{Theorem:5.9},
	Figure~\ref{Figure:3} shows that the modified discrete energy is
	nonincreasing at every recorded level for all three fractional orders.
	All cases start from the same initial energy, and the terminal energy
	decreases slightly as the fractional order increases. Moreover, the
	step-size condition~\eqref{Equation:5.8} holds at every level
	\(2\le n\le500\) in all cases, and the computed residual
	\(\mathcal E_h^n+[g(r_n,r_{n+1},\alpha)/(2\Gamma(3-\alpha)\tau_n^\alpha)-1/2]
	\|\nabla_\tau U^n\|_h^2-\mathcal E_h^{n-1}\)
	is nonpositive throughout. These results confirm the modified energy
	dissipation law and show that this energy analysis is independent of
	the fractional-order threshold used for the global error estimate in
	Theorem~\ref{Theorem:5.20}.

	\section{Conclusions}
	\label{sec7}

	This paper has developed a uniform-in-time error analysis for a
	nonuniform \(L2\) compact difference scheme applied to the
	Caputo--Hadamard extended Fisher--Kolmogorov equation. The central
	analytical ingredient is a weighted coercivity estimate for the
	original \(L2\) convolution operator on the prescribed
	logarithmic mesh. Quantitative comparisons between adjacent
	complementary weights, together with local kernel bounds, control
	the negative contributions arising from local nonmonotonicity
	without altering the original coefficients. Combined with separate
	estimates for the starting errors and their subsequent history
	contributions, this coercivity yields the discrete \(L^2\) error bound
	\(O(N^{-3\alpha}+h^4)\) for
	\(0<\alpha\leq\alpha_{\mathrm c}=(35-\sqrt{1137})/2\approx0.640285\)
	and sufficiently large \(N\), under the stated regularity and
	spatial consistency assumptions.

	The fully discrete scheme is uniquely solvable under an explicit
	sufficient step-size condition. For the source-free problem, the
	modified discrete energy is nonincreasing from the second time level
	onward under the prescribed mesh conditions. The numerical
	experiments corroborate both the predicted convergence rates and the
	modified energy dissipation. From the methodological viewpoint, the
	proof separates the positivity of the weights, the adjacent-level
	comparison, and the local scalar inequalities. These ingredients are
	stated through quantitative properties of the kernels and weights
	and therefore offer a systematic route to extending weighted
	coercivity analysis to broader classes of nonuniform meshes and
	fractional orders.

\section{Appendix}
	\label{sec8}
	
	This appendix supplies the proof of Lemma~\ref{Lemma:5.16},
	together with the exact rational certificates supporting it. The
	auxiliary comparisons verify that the complementary weights
	associated with neighboring time levels dominate the possible
	negative contributions of the original \(L2\) coefficients
	throughout the stated range of fractional orders.

	\begin{proof}[Proof of Lemma~\ref{Lemma:5.16}]
		The local formulas in Lemma~\ref{Lemma:5.11} give
		\begin{equation}\label{Equation:8.1}
			\frac{r_n[2(1-\alpha)-\alpha r_n]}{2r_n+\alpha}
			\le\frac{A_1^{(n)}}{A_0^{(n)}}
			\le\frac{r_n[2(1-\alpha)-\alpha r_n]}{2r_n+\alpha}
			+\frac{\alpha(1-\alpha)}{24},\quad n\ge7.
		\end{equation}
		Indeed, the correction divided by $A_0^{(n)}$ is at most
		$\alpha(1-\alpha)(2-\alpha)r_n/[12(1+r_n)(2r_n+\alpha)]
		\le\alpha(1-\alpha)/24$.
		Also, the bound $A_2^{(n)}<L_2^{(n)}$ established in the proof of
		Lemma~\ref{Lemma:5.14} and the Taylor estimate used in \eqref{Equation:5.23} imply
		\begin{equation}\label{Equation:8.2}
			\frac{A_2^{(n)}}{A_0^{(n)}}
			<\frac{(1-\alpha)r_n(2-\alpha)}{2r_n+\alpha}
			\left[1-\frac{\alpha\tau_{n-2}}{2(\tau_{n-1}+\tau_n)}
			+\frac{\alpha(\alpha+1)\tau_{n-2}^2}
			{6(\tau_{n-1}+\tau_n)^2}\right],\quad n\ge8.
		\end{equation}
		The mesh ratios $r_n$ decrease to $1$, while
		$\tau_{n-2}/(\tau_{n-1}+\tau_n)$ increases to $1/2$.
		The lower bound in \eqref{Equation:8.1} therefore increases with $n$,
		and the upper bound in \eqref{Equation:8.2} decreases.
		Consequently, levels $10$ and $11$ bound the current and next levels
		for all $n\ge10$. An upper bound for $A_1/A_0$ on this tail is
		obtained by setting $r=1$ in \eqref{Equation:8.1}.
		
		The following sign bounds will be used.
		\begin{equation}\label{Equation:8.3}
			1-\frac{A_1^{(n)}}{A_0^{(n)}}\ge\frac{3\alpha}{2},\quad
			1-\frac\alpha2-\frac{A_1^{(n)}}{A_0^{(n)}}\ge\alpha
			\quad(n\ge7),\quad
			\frac{A_1^{(7)}}{A_0^{(7)}}>-\frac1{10}.
		\end{equation}
		For the first bound, use \eqref{Equation:8.1} with $r=1$ and
		\[
		1-\frac{2-3\alpha}{2+\alpha}-\frac{\alpha(1-\alpha)}{24}
		-\frac{3\alpha}{2}
		=\frac{\alpha(\alpha^2-35\alpha+22)}{24(2+\alpha)}\ge0.
		\]
		The second follows by subtracting $\alpha/2$. The last follows from
		$r_7=225/169$, $\alpha\le\alpha_{\mathrm c}<641/1000$ and the decreasing
		dependence of the lower bound in \eqref{Equation:8.1} on $\alpha$.
		Its value at $641/1000$ is $-5148675/94357601>-1/10$.
		Combining \eqref{Equation:5.20} and
		\eqref{Equation:5.22}, we obtain
		\begin{equation*}
			\begin{aligned}
				A_0^{(n)}+A_1^{(n)}-2A_2^{(n)}
				>\left(1-\alpha+\frac{\alpha^2}{2}\right)A_0^{(n)}
				-(1-\alpha)A_1^{(n)}
				>\alpha\left(1-\frac\alpha2\right)A_0^{(n)}>0,
				\quad n\ge8.
			\end{aligned}
		\end{equation*}
		Thus both expressions obtained by expanding
		the positive-part term are strictly positive.
		
		By Lemma~\ref{Lemma:5.15},
		\begin{equation}\label{Equation:8.4}
			P_{m,n}A_0^{(n)}\ge P_{m,n+1}A_0^{(n+1)}
			\left(1-\frac\alpha2-\frac{A_1^{(n+1)}}{A_0^{(n+1)}}\right),
			\quad6\le n<m.
		\end{equation}
		For $n\ge8$, we have
		\begin{equation}\label{Equation:8.5}
			\frac{A_0^{(n)}-A_1^{(n)}-2(A_2^{(n)}-A_1^{(n)})_+}{A_0^{(n)}}
			=\min\left\{1-\frac{A_1^{(n)}}{A_0^{(n)}},\,
			1+\frac{A_1^{(n)}}{A_0^{(n)}}-2\frac{A_2^{(n)}}{A_0^{(n)}}\right\}>0.
		\end{equation}
		Therefore, to prove \eqref{Equation:5.27}, it suffices to verify
		\begin{equation}\label{Equation:8.6}
			\left(1-\frac\alpha2-\frac{A_1^{(n+1)}}{A_0^{(n+1)}}\right)
			\min\left\{1-\frac{A_1^{(n)}}{A_0^{(n)}},\,
			1+\frac{A_1^{(n)}}{A_0^{(n)}}-2\frac{A_2^{(n)}}{A_0^{(n)}}\right\}
			\ge2\left(\frac{A_2^{(n+1)}}{A_0^{(n+1)}}-
			\frac{A_1^{(n+1)}}{A_0^{(n+1)}}\right)_+.
		\end{equation}
		If \(A_2^{(n+1)}\le A_1^{(n+1)}\), the right-hand side of
		\eqref{Equation:8.6} is zero, and the left-hand side is positive by
		\eqref{Equation:8.3} and \eqref{Equation:8.5}.
		Otherwise, substitute \eqref{Equation:8.1}--\eqref{Equation:8.2}, using an upper
		bound for every subtracted ratio and a lower bound for every added
		ratio. For $n=8,9$ this gives \eqref{Equation:8.9}--\eqref{Equation:8.10}.
		For $n\ge10$, the tail bounds give \eqref{Equation:8.11}--\eqref{Equation:8.12}.
		The level-$7$ boundary is handled by
		$A_0^{(7)}-A_1^{(7)}-2(-A_1^{(7)})_+=A_0^{(7)}-|A_1^{(7)}|$.
		Its two branches give \eqref{Equation:8.7}--\eqref{Equation:8.8}.
		The required scalar inequalities are
		\begin{equation}\label{Equation:8.7}
			\begin{aligned}
				&\bigg(1-\frac\alpha2-\frac{r_{8}[2(1-\alpha)-\alpha r_{8}]}{2r_{8}+\alpha}-\frac{\alpha(1-\alpha)}{24}\bigg)\bigg(1-\frac{r_{7}[2(1-\alpha)-\alpha r_{7}]}{2r_{7}+\alpha}-\frac{\alpha(1-\alpha)}{24}\bigg)\\
				&\quad-2\bigg[\frac{(1-\alpha)r_{8}(2-\alpha)}{2r_{8}+\alpha}\bigg[1-\frac{\alpha}{2}\left(\frac{169}{514}\right)+\frac{\alpha(\alpha+1)}{6}\left(\frac{169}{514}\right)^2\bigg]-\frac{r_{8}[2(1-\alpha)-\alpha r_{8}]}{2r_{8}+\alpha}\bigg]>0.
			\end{aligned}
		\end{equation}
		
		\begin{equation}\label{Equation:8.8}
			\begin{aligned}
				&\bigg(1-\frac\alpha2-\frac{r_{8}[2(1-\alpha)-\alpha r_{8}]}{2r_{8}+\alpha}-\frac{\alpha(1-\alpha)}{24}\bigg)\bigg(1+\frac{r_{7}[2(1-\alpha)-\alpha r_{7}]}{2r_{7}+\alpha}\bigg)\\
				&\quad-2\bigg[\frac{(1-\alpha)r_{8}(2-\alpha)}{2r_{8}+\alpha}\bigg[1-\frac{\alpha}{2}\left(\frac{169}{514}\right)+\frac{\alpha(\alpha+1)}{6}\left(\frac{169}{514}\right)^2\bigg]-\frac{r_{8}[2(1-\alpha)-\alpha r_{8}]}{2r_{8}+\alpha}\bigg]>0.
			\end{aligned}
		\end{equation}
		For $n=8,9$, the two branch comparisons are
		
		\begin{equation}\label{Equation:8.9}
			\begin{aligned}
				&\bigg(1-\frac\alpha2-\frac{r_{n+1}[2(1-\alpha)-\alpha r_{n+1}]}{2r_{n+1}+\alpha}-\frac{\alpha(1-\alpha)}{24}\bigg)\bigg(1-\frac{r_{n}[2(1-\alpha)-\alpha r_{n}]}{2r_{n}+\alpha}-\frac{\alpha(1-\alpha)}{24}\bigg)\\
				&\quad-2\frac{(1-\alpha)r_{n+1}(2-\alpha)}{2r_{n+1}+\alpha}\bigg[1-\frac{\alpha}{2}\left(\frac{\tau_{n-1}}{\tau_n+\tau_{n+1}}\right)+\frac{\alpha(\alpha+1)}{6}\left(\frac{\tau_{n-1}}{\tau_n+\tau_{n+1}}\right)^2\bigg]\\
				&\quad+2\frac{r_{n+1}[2(1-\alpha)-\alpha r_{n+1}]}{2r_{n+1}+\alpha}>0.
			\end{aligned}
		\end{equation}
		
		\begin{equation}\label{Equation:8.10}
			\begin{aligned}
				&\bigg(1-\frac\alpha2-\frac{r_{n+1}[2(1-\alpha)-\alpha r_{n+1}]}{2r_{n+1}+\alpha}-\frac{\alpha(1-\alpha)}{24}\bigg)\Bigg[1+\frac{r_{n}[2(1-\alpha)-\alpha r_{n}]}{2r_{n}+\alpha}\\
				&\hspace{4em}-2\frac{(1-\alpha)r_{n}(2-\alpha)}{2r_{n}+\alpha}\bigg[1-\frac{\alpha}{2}\left(\frac{\tau_{n-2}}{\tau_{n-1}+\tau_n}\right)+\frac{\alpha(\alpha+1)}{6}\left(\frac{\tau_{n-2}}{\tau_{n-1}+\tau_n}\right)^2\bigg]\Bigg]\\
				&\quad-2\frac{(1-\alpha)r_{n+1}(2-\alpha)}{2r_{n+1}+\alpha}\bigg[1-\frac{\alpha}{2}\left(\frac{\tau_{n-1}}{\tau_n+\tau_{n+1}}\right)+\frac{\alpha(\alpha+1)}{6}\left(\frac{\tau_{n-1}}{\tau_n+\tau_{n+1}}\right)^2\bigg]\\
				&\quad+2\frac{r_{n+1}[2(1-\alpha)-\alpha r_{n+1}]}{2r_{n+1}+\alpha}>0.
			\end{aligned}
		\end{equation}
		For $n\ge10$, use the uniform comparisons
		
		\begin{equation}\label{Equation:8.11}
			\begin{aligned}
				&\bigg(1-\frac\alpha2-\frac{2-3\alpha}{2+\alpha}-\frac{\alpha(1-\alpha)}{24}\bigg)\bigg(1-\frac{2-3\alpha}{2+\alpha}-\frac{\alpha(1-\alpha)}{24}\bigg)\\
				&\quad-2\bigg[\frac{(1-\alpha)r_{11}(2-\alpha)}{2r_{11}+\alpha}\bigg[1-\frac{\alpha}{2}\left(\frac{361}{970}\right)+\frac{\alpha(\alpha+1)}{6}\left(\frac{361}{970}\right)^2\bigg]-\frac{r_{11}[2(1-\alpha)-\alpha r_{11}]}{2r_{11}+\alpha}\bigg]>0.
			\end{aligned}
		\end{equation}
		
		\begin{equation}\label{Equation:8.12}
			\begin{aligned}
				&\bigg(1-\frac\alpha2-\frac{2-3\alpha}{2+\alpha}-\frac{\alpha(1-\alpha)}{24}\bigg)\Bigg[1+\frac{r_{10}[2(1-\alpha)-\alpha r_{10}]}{2r_{10}+\alpha}\\
				&\hspace{4em}-2\frac{(1-\alpha)r_{10}(2-\alpha)}{2r_{10}+\alpha}\bigg[1-\frac{\alpha}{2}\left(\frac{289}{802}\right)+\frac{\alpha(\alpha+1)}{6}\left(\frac{289}{802}\right)^2\bigg]\Bigg]\\
				&\quad-2\bigg[\frac{(1-\alpha)r_{11}(2-\alpha)}{2r_{11}+\alpha}\bigg[1-\frac{\alpha}{2}\left(\frac{361}{970}\right)+\frac{\alpha(\alpha+1)}{6}\left(\frac{361}{970}\right)^2\bigg]-\frac{r_{11}[2(1-\alpha)-\alpha r_{11}]}{2r_{11}+\alpha}\bigg]>0.
			\end{aligned}
		\end{equation}

		Each rational expression on the left-hand side of
		\eqref{Equation:8.7}--\eqref{Equation:8.12},
		when multiplied by the corresponding positive
		factor in Table~\ref{Table:5} for
		\(\alpha>0\), reduces to a polynomial that
		extends continuously to \(\alpha=0\) with
		a positive value there.
		Dividing each polynomial by this value yields
		a normalized polynomial whose Bernstein
		coefficients on \([0,641/1000]\) admit the
		positive lower bounds listed in
		Table~\ref{Table:5}.
		\begin{table}[!htbp]
			\centering
			\caption{Positive multipliers and lower bounds
				for the normalized Bernstein coefficients
				on \([0,641/1000]\).}
			\label{Table:5}
			\begin{center}
				\small
				\setlength{\tabcolsep}{4pt}
				\renewcommand{\arraystretch}{1.35}
				\begin{tabular}{cclc}
					\hline
					Expression & Positive multiplier & Degree & Coefficient lower bound\\
					\hline
					\eqref{Equation:8.7}
					&$576(2r_8+\alpha)(2r_7+\alpha)/\alpha$&5&$1$\\
					\eqref{Equation:8.8}
					&$24(2r_8+\alpha)(2r_7+\alpha)/\alpha$&4&$187/1000$\\
					\eqref{Equation:8.9}, $n=8$
					&$576(2r_9+\alpha)(2r_8+\alpha)/\alpha$&5&$1$\\
					\eqref{Equation:8.10}, $n=8$
					&$24(2r_9+\alpha)(2r_8+\alpha)/\alpha$&6&$143/1000$\\
					\eqref{Equation:8.9}, $n=9$
					&$576(2r_{10}+\alpha)(2r_9+\alpha)/\alpha$&5&$1$\\
					\eqref{Equation:8.10}, $n=9$
					&$24(2r_{10}+\alpha)(2r_9+\alpha)/\alpha$&6&$642/1000$\\
					\eqref{Equation:8.11}
					&$576(2+\alpha)^2(2r_{11}+\alpha)/\alpha$&6&$1$\\
					\eqref{Equation:8.12}
					&$24(2+\alpha)(2r_{10}+\alpha)(2r_{11}+\alpha)/\alpha$&7&$285/1000$\\
					\hline
				\end{tabular}
			\end{center}
		\end{table}
		
		The lower bounds in Table~\ref{Table:5}
		are obtained using exact rational arithmetic. For a
		normalized polynomial $\sum_{i=0}^d c_i\alpha^i$, its $k$th Bernstein
		coefficient on this interval is
		$\sum_{i=0}^k c_i(641/1000)^i\binom{k}{i}/\binom{d}{i}$.
		Since the Bernstein basis is nonnegative and sums to one, the table
		proves all eight comparisons throughout $0<\alpha\le\alpha_{\mathrm c}$.
		Here $r_j=((2j+1)/(2j-1))^2$,
		$\tau_6/(\tau_7+\tau_8)=169/514$,
		$\tau_8/(\tau_9+\tau_{10})=289/802$, and
		$\tau_9/(\tau_{10}+\tau_{11})=361/970$.
		Thus \eqref{Equation:8.6} and then \eqref{Equation:5.27} follow.
		The positivity in \eqref{Equation:8.5} also proves
		\eqref{Equation:5.28} directly.

		For \eqref{Equation:5.29}, the case $A_1^{(7)}\ge0$ is immediate.
		Otherwise, \eqref{Equation:8.4} with $n=6$ and \eqref{Equation:8.3} give
		\[
		P_{m,6}A_0^{(6)}-2P_{m,7}(-A_1^{(7)})
		\ge P_{m,7}A_0^{(7)}
		\left(1-\frac\alpha2+\frac{A_1^{(7)}}{A_0^{(7)}}\right)>0.
		\]
		Finally, for $m\ge8$, multiply \eqref{Equation:8.4} with $n=7$ by
		$1-|A_1^{(7)}|/A_0^{(7)}>0$, whose positivity follows from
		\eqref{Equation:8.3}. If $A_2^{(8)}\le A_1^{(8)}$, this proves
		\eqref{Equation:5.30} immediately. Otherwise,
		\eqref{Equation:8.7} and \eqref{Equation:8.8} bound the two branches of this
		product from below by
		$2P_{m,8}(A_2^{(8)}-A_1^{(8)})$.
		For $m=7$, only $A_0^{(7)}-|A_1^{(7)}|>0$ is needed.
		This proves \eqref{Equation:5.30} and completes the proof.
	\end{proof}

	\section*{Declaration of generative AI and AI-assisted technologies in the manuscript preparation process}

	Generative AI-assisted technologies were employed in preparing this
	work to improve its language and readability and to assist in checking
	existing numerical code. The authors subsequently reviewed and edited
	the content as needed, and they take full responsibility for the
	content of the publication.

	\section*{Declaration of competing interest}

	The authors declare that they are not aware of any competing financial
	interests or personal relationships that could have appeared to
	influence the work reported in this paper.

\end{document}